\documentclass[11pt]{amsart}
\usepackage[margin=1in]{geometry}
\usepackage[T1]{fontenc}
\usepackage{lmodern,mathtools,amssymb,amsthm,microtype,longtable,booktabs,array,mathrsfs}
\usepackage{tikz}
\definecolor{ink}{HTML}{173655}
\definecolor{teal}{HTML}{006F70}
\definecolor{pale}{HTML}{EDF6F5}
\newcommand{\treepair}[2]{\langle #1,#2\rangle}
\newcommand{\treenorm}[1]{\lVert #1\rVert}
\usepackage[hidelinks]{hyperref}
\newtheorem{theorem}{Theorem}[section]
\newtheorem{proposition}[theorem]{Proposition}
\newtheorem{lemma}[theorem]{Lemma}
\newtheorem{corollary}[theorem]{Corollary}
\theoremstyle{definition}

\newtheorem{remark}[theorem]{Remark}
\newtheorem*{remark*}{Remark}

\newcommand{\bZ}{\mathbb Z}
\newcommand{\bN}{\mathbb N}
\newcommand{\bR}{\mathbb R}
\newcommand{\bC}{\mathbb C}
\newcommand{\bE}{\mathbb E}

\newcommand{\tr}{\operatorname{tr}}

\newcommand{\U}{\mathcal U}
\newcommand{\cR}{\mathcal R}
\newcommand{\cN}{\mathcal N}

\newcommand{\cM}{\mathcal M}
\newcommand{\cA}{\mathcal A}
\newcommand{\cB}{\mathcal B}
\newcommand{\cP}{\mathcal P}
\newcommand{\cQ}{\mathcal Q}
\newcommand{\cS}{\mathcal S}
\newcommand{\KNM}[2]{\mathbf K^{ #1 \subset #2}}
\newcommand{\KI}{\mathbf K^{ \mathscr I}}
\newcommand{\KIf}{\mathbf K^{ \mathscr I_f}}

\newcommand{\sgn}{\operatorname{sgn}}
\newcommand{\id}{\operatorname{id}}

\newcommand{\GNS}{\mathrm{GNS}}
\newcommand{\KMS}{\mathrm{KMS}}
\newcommand{\jp}{\mathbf j_{\varphi}}
\newtheorem*{ac}{Acknowledgements}

\title{Bimodule Grothendieck constants for fusion categories and Type III factors}

\author{Jincheng Wan}
\address{Jincheng Wan, Tsinghua University, Beijing}
\email{wanjc23@mails.tsinghua.edu.cn }

\author{Jinsong Wu}
\address{Jinsong Wu, Beijing Institute of Mathematical Sciences and Applications, Beijing, 101408, China}
\email{wjs@bimsa.cn}

\date{}

\begin{document}

\begin{abstract}
We study how the Grothendieck constant of an irreducible inclusion
depends on the choice of a connected $Q$-system in a unitary fusion
category. The canonical diagonal Longo--Rehren inclusion has constant
one. The supremum for its dual orientation is the matrix Grothendieck
constant, which we separate from the classical complex constant.
Generating $Q$-systems in the same category $\mathrm{Rep}(S_n)$ can
have constant one and constants tending to $\pi/2$ as $n$ grows.
For irreducible expected inclusions of type III factors the GNS
constant is one. For the symmetric KMS test we prove a strict
finite-index bound at common subtype $\mathrm{III}_\lambda$,
$0<\lambda\le1$. At common subtype $\mathrm{III}_0$ we compute
the full and positive KMS constants at index two for a family of
compatible states.
At type $\mathrm{III}_1$ we construct pairwise nonisomorphic
infinite-index inclusions realizing every finite KMS constant
above $\pi/2$, and a further inclusion with infinite positive
KMS constant.
\end{abstract}

\maketitle

\section{Introduction}

Grothendieck's inequalities \cite{Gro53} have influenced many areas of mathematics and computer science.
Our interest focuses on the \(C^*\)-algebraic version of the Grothendieck inequalities.
The Grothendieck inequalities for \(C^*\)-algebras were studied by Pisier \cite{Pisier78} and Haagerup \cite{HaagerupG}.
The Grothendieck inequalities for operator spaces were studied by Pisier--Shlyakhtenko \cite{PS}, Xu \cite{Xu06}, among others.
We refer to \cite{Pis12} for the development of the noncommutative Grothendieck inequalities.

The modern subfactor theory initiated by Jones \cite{Jones1983} is an important branch of operator algebras that has wide connections with low-dimensional topology, category theory, mathematical physics, biology, and other areas.
An important phenomenon in subfactor theory is that Fourier transforms naturally appear in the topological interpretation of finite-index inclusions.
Subfactor theory naturally generalizes finite quantum group symmetries and their duals.
The Fourier transform is therefore viewed as a quantum version of the classical Fourier transform.
In 2020, Jaffe, Jiang, Liu, Ren, and Wu \cite{JJL20} initiated the program of quantum Fourier analysis based on this observation.
Recently, the authors \cite{WanWu} developed the noncommutative Grothendieck inequalities in the framework of quantum Fourier analysis, which are called bimodule Grothendieck inequalities.

The tracial results of \cite{WanWu} give the sharp constants
$\pi/2$ for arbitrary bimodule operators and $9\pi^2/64$ for
positive ones. The same suprema hold at finite index, although
each fixed finite index admits a strictly better bound than $\pi/2$.
A natural question is which values remain possible when the
inclusion comes from a prescribed tensor category.

Longo and Rehren \cite{LR} associate an inclusion to the canonical
diagonal $Q$-system. We distinguish this inclusion from its Jones
dual. The former has constant one. For the latter, taking the supremum
over unitary fusion categories gives the matrix Grothendieck
constant $\mathbf K^G$. We show
\[
 1.2363<\mathbf K^G\le 1.39921778<1.4<K_G^{\bC}.
\]
Allowing other connected $Q$-systems changes the answer.
Theorem~\ref{thm:signed} gives, in each sufficiently large
$\mathrm{Rep}(S_n)$, two generating $Q$-systems. One has constant
one and the other can be chosen with constant arbitrarily close
to $\pi/2$ as $n$ grows. We also give criteria for the dual
canonical constant to equal one.

For type III factors we fix a faithful normal conditional
expectation $\bE_{\cN}\colon\cM\to\cN$ and call a faithful normal
state $\varphi=\psi\circ\bE_{\cN}$ compatible.
For the GNS embedding $x\mapsto x\Omega_\varphi$ the unitary test
recovers the norm of every bounded $\cN$--$\cN$ bimodule operator
at arbitrary index. For the symmetric embedding the outcome also
depends on the modular data. If the inclusion is irreducible,
the preduals are separable, the index is $\delta^2<\infty$, and the
common subtype is $\mathrm{III}_\lambda$ with $0<\lambda\le1$,
Theorem~\ref{thm:same_lambda} gives
\[
 \mathbf K_{\KMS}^{\cN\subset\cM}(\varphi)\le C(\delta)<\frac{\pi}{2},
 \qquad
 \mathbf K_{\KMS,+}^{\cN\subset\cM}(\varphi)\le\frac{9\pi^2}{64},
\]
where $C(\delta)$ is given in \eqref{eq:fixed-index-cap}.

For each $0<a<1$ our two index-two constructions have subtypes
$\mathrm{III}_{a^2}\subset\mathrm{III}_a$ and
$\mathrm{III}_0\subset\mathrm{III}_0$, respectively.
Proposition~\ref{prop:index-two-exact} computes the constants for
their specified compatible states and gives
\[
 \mathbf K_{\KMS}^{\cN\subset\cM}(\varphi_a)
 =\mathbf K_{\KMS,+}^{\cN\subset\cM}(\varphi_a)
 =\frac{1+a}{2\sqrt a}.
\]
Thus every finite value greater than one already occurs at index
two and common subtype $\mathrm{III}_0$.

At common subtype $\mathrm{III}_1$ the KMS test is independent of
the compatible state. Theorem~\ref{thm:III1-infinite-index} gives
one infinite-index inclusion with infinite positive constant.
Theorem~\ref{thm:tree-main} constructs a family for which the full
constant takes every finite value above $\pi/2$. The action of
the modular group on the two-box algebra distinguishes all
parameters of this family.

Sections~2 and~3 develop the tracial tests and the two orientations
of the Longo--Rehren inclusion. Sections~4 and~5 treat the matrix
constant and the constant-one question. Section~6 varies the
$Q$-system. Sections~7 and~8 establish the GNS and KMS results,
respectively. Section~9 returns to fusion-category inclusions
and estimates the KMS constants after type III stabilization.

\begin{ac}
J. Wu was supported by grants from Beijing Institute of Mathematical Sciences and Applications.
J. Wu was supported by NSFC (Grant no. 12371124).
\end{ac}

\section{Preliminaries}

\subsection{Expected inclusions and their two-box spaces}
Let $\cN\subset\cM$ be an inclusion of $\sigma$-finite factors with a faithful normal conditional expectation $\bE_{\cN}\colon\cM\to\cN$.
Fix a faithful normal state $\psi$ on $\cN$ and put
$\varphi=\psi\circ \bE_{\cN}$.
We call $\varphi$ a \emph{compatible state}.
Irreducibility means $\cN'\cap\cM=\bC1$.
At finite index an irreducible inclusion has a unique expectation.

In standard form, the left and right actions on $L^2(\cM)$ commute.
The vector $\Omega_\varphi=h_\varphi^{1/2}$ represents the state,
where $h_\varphi$ is its Haagerup $L^1$ density. Our Hilbert space
inner product is linear in the first argument, so
$\langle x\Omega_\varphi,y\Omega_\varphi\rangle=\varphi(y^*x)$.
We write $J_\varphi$ and $\Delta_\varphi$ for the modular
conjugation and modular operator. The projection $e_{\cN}$ onto the
closure of $\cN\Omega_\varphi$ satisfies
\[
 e_{\cN}x e_{\cN}=\bE_{\cN}(x)e_{\cN},\qquad
 \cM_1=\langle\cM,e_{\cN}\rangle=(J_\varphi\cN J_\varphi)',
 \qquad e_{\cN}\cM_1e_{\cN}=\cN e_{\cN}.
\]
Consequently a bounded operator commutes with both $\cN$-actions
precisely when it belongs to $\cN'\cap\cM_1$. This algebra is the
two-box space of the inclusion. At finite index it is finite
dimensional. Positivity of a two-box operator means positivity of its operator on $L^2(\cM)$.

In a type III factor every nonzero $\sigma$-finite projection is equivalent to every other such projection.
This comparison is used in Section \ref{sec:gns}.
The finer types $\mathrm{III}_\lambda$ are distinguished by the flow of weights.
In the separable case it is trivial for $\lambda=1$, periodic of period $-\log\lambda$ for
$0<\lambda<1$, and properly ergodic for type $\mathrm{III}_0$.
The crossed-product examples below specify the flow, or compute the subtype from a discrete decomposition \cite{ConnesType,CT,Takesaki}.

\subsection{Q-systems and the Longo--Rehren inclusion}
A unitary fusion category $\mathcal C$ is a rigid semisimple
$C^*$-tensor category with simple unit, finite-dimensional morphism
spaces and finitely many simple objects up to isomorphism. Write
$\operatorname{Irr}(\mathcal C)$ for representatives of the simple objects, $d_X$ for the positive categorical dimension of $X$, and
$\displaystyle \dim(\mathcal C)=\sum_X d_X^2$ for the global
dimension.
A $Q$-system is a special symmetric $C^*$-Frobenius
algebra object, specified by its unit and multiplication with the standard normalization.
Connectedness means that the space of maps from the tensor unit to the algebra is one-dimensional.
In a realization by finite-index bimodules, a connected Q-system gives an irreducible finite-index inclusion, and its categorical dimension gives the Jones index \cite{LR}.

The canonical Longo--Rehren Q-system pairs every simple object with
its copy on the opposite tensor leg. Its object and its dimension are
\[
 \bigoplus_{X\in\operatorname{Irr}(\mathcal C)}
        X\boxtimes X^{\mathrm{op}},
 \qquad [\cM:\cN]=\sum_X d_X^2.
\]
Here $X^{\mathrm{op}}$ denotes the corresponding opposite leg in
the bimodule convention. In the convention identifying this leg by
categorical duality it is written $\overline{X}$. The multiplication
pairs fusion intertwiners on one leg with their conjugates on the
other. The resulting inclusion $\cN\subset\cM$ and its dual
$\cM\subset\cM_1$ have the same index. Their two-boxes act on
different Hilbert spaces. We specify the orientation whenever we
assign a constant. A tracial realization uses finite factors with
their normalized traces. The hyperfinite standard model is the
realization by hyperfinite $\mathrm{II}_1$ factors. Individual
Q-systems inside $\mathcal C$ need not be the canonical diagonal
Q-system in the product category \cite{LR,Izumi}.

In this paper,  a full tensor subcategory is understood to be closed under finite direct sums, subobjects and duals.

Suppose that $\mathcal{C}$ is a unitary fusion category and $\cN \subset^{\mathcal{C}}\cM$ is the tracial Longo--Rehren inclusion constructed from a realization of $\mathcal C$ with respect to the canonical diagonal  Longo-Rehren $Q$-system.
We denote the inclusion $\cN \subset^{\mathcal{C}}\cM$ by $\mathcal I_{\mathcal{C}}$ and its dual inclusion $\cM \subset \cM_1$ by $\mathcal{I}^\vee_{\mathcal{C}}$.

Suppose that $\cQ$ is the hyperfinite factor of type $\mathrm{II}_1$ with normalized trace in the fixed-point construction.
Let a finite group \(G\) act outerly on \(\cQ\).
Suppose that $A$ is a connected $Q$-system in $\mathrm{Rep}(G)$.
We denote by $A$ again the finite-dimensional \(G\)-invariant \(C^*\)-algebra \(A\) with \(A^G=\bC1\) if there is no confusion.
Write the inclusion
\[
 \mathcal I_G(A)=\bigl(\cQ^G\subset (\cQ\bar\otimes A)^G\bigr).
\]
The trace on \(A\) averages the normalized matrix traces on its simple
summands, on which \(G\) acts transitively.
The fixed-point realization of \(\mathrm{Rep}(G)\) sends a representation \(V\) to the bimodule
\((L^2(\cQ)\otimes V)^G\).
It is fully faithful.
Consequently the two-box for this connected Q-system is \(\operatorname{End}_G(L^2(A))\), acting on invariant vectors as \(\id_{\cQ}\otimes T\), with Hilbert norm
\(\|T\|_{B(L^2A)}\). See \cite{FBGISchaflitzel} for more details.

\subsection{Tracial bimodule Grothendieck inequalities}

For a finite complex matrix \(A=(a_{ij})\), let
\[
 \begin{split}
 \mathscr V(A) =\sup_{x_i,y_j}\left|\sum_{ij}a_{ij}\langle x_i, y_j\rangle\right|, \quad &
\mathscr  U(A)=\sup_{d,V_i,W_j}\left|\sum_{ij}a_{ij}\tr_d(V_i^*W_j)\right|,\\
\mathscr  S(A)=& \sup_{|s_i|=|t_j|=1}\left|\sum_{ij}a_{ij}\bar s_i t_j\right|.
 \end{split}
\]
Here \(x_i,y_j\) are complex Hilbert unit vectors, we use the second-variable-linear convention only for these matrix correlations, and \(V_i,W_j\) are \(d\times d\) unitaries with normalized trace \(\tr_d\).
Matrix contractions give the same supremum by convexity.
Set
\begin{align*}
\mathbf K^G=\sup_{A\ne0} \frac{\mathscr V(A)}{\mathscr U(A)}, \quad K_G^{\bC}=\sup_{A\ne0}\frac{\mathscr V(A)}{\mathscr S(A)}.
\end{align*}
Here $\mathscr S(A)\le\mathscr U(A)\le\mathscr V(A)$, by taking $d=1$ for the first comparison and using Hilbert--Schmidt unit vectors for the second.
The two universal ratios have different denominators.

For an irreducible inclusion $\cN\subset\cM$ of finite factors, take the
normalized trace. For a bounded bimodule operator $T$ on $L^2(\cM)$ put
\[
 \|T\|_{\infty\to1}=
 \sup_{u,v\in\U(\cM)}|\langle Tu,v\rangle|,\qquad
 \KNM{\cN}{\cM}=\sup_{T\ne0}
     \frac{\|T\|_{2\to2}}{\|T\|_{\infty\to1}}.
\]
Write $\mathscr I$ for this class of inclusions and
$\mathscr I_f$ for the finite-index subclass. Superscripts
$\mathscr I,\mathscr I_f$ indicate suprema over the respective
classes. A subscript $+$ restricts the test operators to positive
operators on the Hilbert space. By \cite[Theorems~3.1, 3.21, 3.27
and 3.28]{WanWu},
\begin{equation}\label{eq:tracial-sharp}
 \KIf=\KI=\frac{\pi}{2},\qquad
 \mathbf K_+^{\mathscr I_f}=\mathbf K_+^{\mathscr I}
 =\frac{9\pi^2}{64}.
\end{equation}
The first supremum is unchanged if one restricts to finite-depth
inclusions of hyperfinite $\mathrm{II}_1$ factors. The value $\pi/2$
is attained on a free product. For each fixed finite index
$\delta^2=[\cM:\cN]$, however, \cite[Theorem~3.15 and
Corollary~3.16]{WanWu} give
\begin{equation}\label{eq:fixed-index-cap}
 \KNM{\cN}{\cM}\le C(\delta)
 :=\left(\frac{2}{\pi}
   +\frac{1}{15\pi\delta(1+\delta^2)^{3/2}}\right)^{-1}
 <\frac{\pi}{2}.
\end{equation}
For an outer action of a finite group $G$ on a $\mathrm{II}_1$ factor
$\cQ$ and a subgroup $H\le G$, the more specific bounds are
\[
 \mathbf K^{\cQ^G\subset\cQ^H}\le \mathbf K^G,\qquad
 \mathbf K_+^{\cQ^G\subset\cQ^H}\le 4/\pi .
\]
The supremum of the first constants over all these data equals the
matrix constant $\mathbf K^G$ by \cite[Theorems~4.6 and 4.7]{WanWu}.

\begin{lemma}\label{lem:cb}
Suppose that $\mathcal I_G(A)$ is the inclusion arising from $\mathrm{Rep}(G)$ with respect to a connected $Q$-system $A$.
For \(T\in\mathrm{End}_G(L^2A)\),
\begin{align*}
\|T\|_{\infty\to 1}
 =\sup_{k\ge1}\ \sup_{U,V\in\U(M_k\otimes A)}
 \big|(\tr_k\otimes\tau)\big(V^*(\id_k\otimes T)U\big)\big| .
\end{align*}
If the two-box is commutative and each minimal range contains a unitary of \(A\), then \(\mathbf K^{\mathcal I_G(A)}=1\).
\end{lemma}
\begin{proof}
For a finite tracial algebra, maximizing the pairing over the second unitary gives the trace norm by polar decomposition.
For the upper bound on the inclusion's testing norm, approximate the two tests in \(\cQ\overline\otimes A\) in \(L^2\) by contractions over finite matrix subalgebras of the hyperfinite factor \(\cQ\) of type $\mathrm{II}_1$.
Contractions yield the same bilinear supremum as unitaries.
For the reverse bound work first with the regular product action on \(\cQ\), tensored with a trivially acted-on hyperfinite factor.
There is an equivariant copy of \(\ell^\infty(G)\otimes M_k\) with translation on the first factor.
Send a matrix unitary \(U\) to the invariant function \(g\mapsto(\id_k\otimes g)U\).
Each point gives the same pairing, since \(T\) is equivariant.
For an arbitrary outer action the same regular diagonal is available as follows.
Inside the factor \((\cQ\overline\otimes B(\ell^2G))^G\), for the action \(\alpha\otimes\operatorname{Ad}\lambda\), the projections \(1\otimes p_{\rm const}\) and \(p\otimes1\), \(p\in \cQ^G\) of trace \(1/|G|\), are equivalent.
A fixed partial isometry identifies their ambient corners equivariantly. The latter corner contains the regular diagonal and a commuting trivial \(M_k\subset p\cQ^Gp\).
The former is equivariantly isomorphic to \(\cQ\).
\end{proof}

\section{Tracial Grothendieck inequalities for fusion categories}


Write $\mathbf K^\vee(\mathcal C)$ for the Grothendieck constant of
the dual of the canonical hyperfinite tracial Longo--Rehren inclusion for $\mathcal C$.
For the dual shading put
\[
 F:Z(\mathcal C)\longrightarrow\mathcal C,
\]
where \(F\) forgets the half-braiding and \(I\) is its right adjoint.
The canonical algebra structure on \(I({\bf1})\) is induced by the lax monoidal structure of \(I\).
The equivalence \(Z(\mathcal C)_{I({\bf1})}\simeq\mathcal C\)
from right \(I({\bf1})\)-modules to \(\mathcal C\) takes the free-module
functor to \(F\).
These identifications are the center description of the Longo--Rehren Morita equivalence \cite{FBGIMuger,FBGIDMNO,Bischoff}.

\begin{theorem}\label{thm:forward-lr-exact}
Suppose that $\mathcal{C}$ is a unitary fusion category.
Then $\mathbf K^{\mathcal I_{\mathcal{C}}}=1$.
\end{theorem}

\begin{proof}
Use the $\cN$--$\cN$ bimodule realization of $\mathcal D=\mathcal C\boxtimes\mathcal C^{\mathrm{op}}$ and put $I={}_{\cN} L^2(\cM)_{\cM}$.
The Longo--Rehren decomposition is
\[
 I\otimes_{\cM}\overline I={}_{\cN} L^2(\cM)_{\cN}
    =\bigoplus_{Y\in\mathrm{Irr}(\mathcal C)} O_Y,
 \qquad O_Y\simeq Y\boxtimes Y^{\mathrm{op}}.
\]
Here $Y^{\mathrm{op}}$ denotes the second-leg label in the diagonal decomposition.
Fix $X$, let $\overline{X^{\mathrm{op}}}$ be the dual of $X^{\mathrm{op}}$ in the second leg, and put $\widetilde{X}=X\boxtimes\mathbf1$ and
$\widetilde{X^{\mathrm{op}}}=\mathbf1\boxtimes\overline{X^{\mathrm{op}}}$.
Induction and restriction give
\[
 \operatorname{Hom}_{\cN-\cM}(\widetilde{Z}_1\otimes_{\cN} I,\widetilde{Z}_2\otimes_{\cN} I)
  \simeq\bigoplus_Y\operatorname{Hom}_{\cN-\cN}(\widetilde{Z}_1,\widetilde{Z}_2\otimes_{\cN} O_Y).
\]
For $(\widetilde{Z}_1,\widetilde{Z}_2)=(\widetilde{X},\widetilde{X^{\mathrm{op}}})$ the $Y$th space is
\[
 \operatorname{Hom}(X,Y)\otimes
 \operatorname{Hom}(\mathbf1,\overline{X^{\mathrm{op}}}\otimes Y^{\mathrm{op}}).
\]
It is one-dimensional at $Y=X$ and vanishes elsewhere.
In the reverse direction $(\widetilde{Z}_1,\widetilde{Z}_2)=(\widetilde{X^{\mathrm{op}}},\widetilde{X})$ the spaces are $\operatorname{Hom}(\mathbf1,X\otimes Y)\otimes
 \operatorname{Hom}(\overline{X^{\mathrm{op}}},Y^{\mathrm{op}})$.
Only $Y=\overline{X}$ contributes, with multiplicity one.
For $(\widetilde{X},\widetilde{X})$ and $(\widetilde{X^{\mathrm{op}}},\widetilde{X^{\mathrm{op}}})$ the second and first legs respectively force
$Y=\mathbf1$, so both induced endomorphism algebras are scalar.
A nonzero induction intertwiner therefore normalizes to a unitary morphism $W:\widetilde{X}\otimes_{\cN} I\longrightarrow \widetilde{X^{\mathrm{op}}}\otimes_{\cN} I$.

For clarity, realize $\widetilde{X}$ and $\widetilde{X^{\mathrm{op}}}$ as right $\cN$-modules $p_+ L^2(\cN)^k$ and $p_- L^2(\cN)^\ell$, with left actions $\alpha_i:\cN\to p_iM_{k_i}(\cN)p_i$, $i=\pm$.
The induced modules replace $L^2(\cN)$ by $L^2(\cM)$, so right $\cM$-linearity implements the intertwiner by a rectangular matrix
\[
 W\in p_- M_{\ell,k}(\cM)p_+,\qquad W^*W=p_+,\quad WW^*=p_-,\quad
 W\alpha_+(x)=\alpha_-(x)W\quad(x\in \cN).
\]
Each entry of $W$ belongs to $O_X$ as an $L^2$-vector.
Indeed, restrict $W$ to $p_+L^2(\cN)^k$ and project the target coordinatewise onto $p_- O_Y^\ell\simeq \widetilde{X^{\mathrm{op}}} \otimes_{\cN} O_Y$.
This is an $\cN$--$\cN$ morphism, so it vanishes for $Y\ne X$ by the computation above.
Applying it to the $k$ columns of $p_+$ proves the claim since $Wp_+=W$.

Write $\kappa_X=(\mathrm{Tr}\otimes\tau)(p_+)=(\mathrm{Tr}\otimes\tau)(p_-)$,
using the ordinary, unnormalized matrix trace $\mathrm{Tr}$.
If $\kappa_X<1$, take a common finite direct sum of the two representations and of $W$ to arrange $\kappa_X\ge1$.
All of its entries still lie in $O_X$.
Choose a projection $q\in \cN$ of trace $1/\kappa_X$.
The normalized trace of either corner pulls back under its unital left action to $\tau$, hence $(\mathrm{Tr}\otimes\tau)(\alpha_i(q))=1$.
There exist $\cN$-valued columns $v_i$ with $v_i^*v_i=1$ and $v_iv_i^*=\alpha_i(q)$, by comparison of projections in the matrix amplification of the $\mathrm{II}_1$ factor.
Since $W\alpha_+(q)W^*=\alpha_-(q)$, the element $u_X=v_-^*Wv_+\in M$ satisfies $u_X^*u_X=u_Xu_X^*=1$.
It is a finite sum of $\cN$--$\cN$ multiples of entries of $W$, so $u_X\in O_X$.

Finally, each $\cN$-bimodule endomorphism $T$ of $L^2(\cM)$ acts by a scalar
$t_Y$ on $O_Y$.
For an $X$ maximizing $|t_X|$, $|\langle Tu_X,u_X\rangle|=|t_X|=\|T\|_{2\to2}$.
The upper bound on the tracial unitary test follows from the Cauchy--Schwarz inequality and the normalization of the trace.
\end{proof}

\begin{lemma}\label{lem:fbgi-lr-copies}
Suppose that $\mathcal C$ is a unitary fusion category with $\dim \mathcal{C}>1$ and \(\cP\subset \cQ\) is the hyperfinite dual inclusion.
It has increasing finite-dimensional
subalgebras \(\cA_n\subset \cP\), \(\cB_n\subset \cQ\), with weakly dense
unions in the respective factors and \(\cA_n\subset \cB_n\), given by
\[
 \cA_n=\operatorname{End}_{Z(\mathcal C)}(I({\bf1})^{\otimes n}),\qquad
 \cB_n=\operatorname{End}_{\mathcal C}(F(I({\bf1}))^{\otimes n}).
\]
The inclusions tensor on the left by the identity of one more leg.
Every \(\cP\)-bimodule endomorphism \(T\) of \(L^2(\cQ)\) preserves
\(\cB_n\).

A local element \(x\in \cB_n\) can be placed on any of \(r\) disjoint consecutive blocks of \(n\) legs in \(\cB_{rn}\).
The resulting embeddings \(i_j\) satisfy
\[
 T(i_j(x))=i_j(Tx),\qquad
 \tau\!\left(\prod_{j=1}^r i_j(x_j)\right)=\prod_{j=1}^r\tau(x_j).
\]
Elements on different blocks commute, including after taking adjoints.
\end{lemma}
\begin{proof}
Use the standard model of the finite-depth standard invariant.
If \(X\) is the inclusion bimodule, the even-step tunnel has lower and upper relative commutants \(\operatorname{End}((X\overline X)^n)\) and \(\operatorname{End}((X\overline X)^nX)\), respectively.
This follows by concatenating the alternating bimodules in the Jones tower.
The horizontal embedding adds the identity on the left.
Here \(X\overline X=I({\bf1})\), and tensoring by \(X\) is the free right
\(I({\bf1})\)-module functor, giving precisely the displayed algebras.
Their traces are the categorical traces divided by the corresponding
object dimensions.
The weak closures give the generating standard model, which realizes the given hyperfinite finite-depth inclusion by Popa's classification \cite{FBGIPopa}.
Only the objects occurring in these powers enter the argument.
In particular it does not require \(I(\bf 1)\) to generate \(Z(\mathcal C)\).

If \(\cP_{-2n}\) is the even tunnel term (with \(\cP_0=\cP\)), then
\(\cB_n=\cP_{-2n}'\cap \cQ\).
The \(\cP_{-2n}\)-central vectors in \(L^2(\cQ)\) are \(L^2(\cB_n)=\cB_n\), as follows by averaging the conjugation action
of its unitaries.
Hence \(T(\cB_n)\subset \cB_n\).
For a central tensor power \(Y\) the half-braiding \(c_{Y,F(I({\bf1}))^n}\) moves \(1_Y\otimes x\) to \(x\otimes 1_Y\).
It is natural for every \(x\in \cB_n\), and is a morphism in the center when both blocks are given their central structures.
Tensoring these movers by identities therefore gives conjugating unitaries in \(A_{rn}\).
Bimodularity of \(T\) gives the first equality.
Commutation and trace factorization follow from tensoring morphisms on disjoint legs and multiplicativity of categorical trace.
\end{proof}

\begin{theorem}\label{thm:fbgi-dual-upper}
For the canonical hyperfinite inclusions, we have that
\[
 \sup_{\mathcal C}\mathbf K^\vee(\mathcal C)
       \leq \mathbf K^G\leq K_G^{\bC}.
\]
\end{theorem}
\begin{proof}
For the trivial category the constant is one. Otherwise let \(T\)
be a nonzero two-box on \(\cP\subset \cQ\), normalize \(\|T\|_{2\to2}=1\).
If \(T\) attains its norm on the trivial bimodule, testing at \(1\) suffices: irreducibility makes its restriction there scalar.
Otherwise the orthogonal complement of the trivial bimodule is reducing and carries the norm.
For any \(\varepsilon>0\) use density in Lemma~\ref{lem:fbgi-lr-copies} to find centered \(x,y\in \cB_n\) of \(L^2\)-norm one with \(\operatorname{Re}\tau(y^*Tx)>1-\varepsilon\).
Centering is possible because the selected bimodule is orthogonal to \(1\).

We first replace the pair by local normal elements with nearly the
same normalized pairing. Form
\(\displaystyle X_k=k^{-1/2}\sum_{j=1}^k i_j(x)\) and
\(\displaystyle Y_k=k^{-1/2}\sum_{j=1}^k i_j(y)\).
Independence gives \(\|X_k\|_2=\|Y_k\|_2=1\) and \(\tau(Y_k^*TX_k)=\tau(y^*Tx)\).
Here \(Tx\) is centered since \(T^*1\) is scalar.
The independence and the zero trace of a commutator give
\[
 \|[\operatorname{Re}X_k,\operatorname{Im}X_k]\|_2=k^{-1/2}
       \|[\operatorname{Re}x,\operatorname{Im}x]\|_2 .
\]
For completeness, partition the spectrum of \(\operatorname{Re}X_k\) into intervals of length \(\epsilon\) with a uniformly random shift in \([0,\epsilon]\), and let \(p_t\) be their spectral projections.
An eigenvalue pair \(h,h'\) falls in different intervals with probability at most \(|h-h'|/\epsilon\).
In a matrix basis diagonalizing \(\operatorname{Re}X_k\), summation followed by the Cauchy--Schwarz inequality gives
\[
 \mathbb E\left\|\operatorname{Im}X_k- \sum_t p_t\operatorname{Im}X_kp_t\right\|_2^2
          \leq \epsilon^{-1}\|[\operatorname{Re}X_k,\operatorname{Im}X_k]\|_2\|\operatorname{Im}X_k\|_2 .
\]
The estimate holds block by block with the corresponding tracial weights.
Rounding \(\operatorname{Re}X_k\) to interval midpoints and pinching \(\operatorname{Im}X_k\) then produces a normal matrix.
Take \(\epsilon\to0\) sufficiently slowly as \(k\to\infty\), and apply the same construction to \(Y_k\).
After normalizing, we thus obtain normal \(a,b\) at a common finite stage, of \(L^2\)-norm one, with \(\operatorname{Re}\tau(b^*Ta)>1-2\varepsilon\).

Place \(r\) disjoint copies \(a_j,b_j\) at a larger stage.
The \(a_j\)'s generate a finite abelian algebra, and so do the
\(b_j\)'s, separately.
In the first algebra define \(\displaystyle w_r=(\sum_j|a_j|^2)^{1/2}\) and \(\tilde a_j=a_jw_r^{-1}\) where \(w_r>0\).
On its zero set put \((\tilde a_1,\ldots,\tilde a_r)=(1,0,\ldots,0)\).
Define \(\tilde b_j\) from the \(b_j\)'s in the same way.
Pointwise normalization and the elementary law of large numbers give
\[
 \sum_j\|\tilde a_j-a_j/\sqrt r\|_2^2
    =\tau((1-w_r/\sqrt r)^2)
    \leq \tau(|1-w_r^2/r|)\longrightarrow0 .
\]
Indeed the trace variance of \(w_r^2/r\) is \((\tau(|a|^4)-1)/r\).
The same holds for \(\tilde b_j\).
The Cauchy--Schwarz inequality in the Hilbert direct sum now gives
\[
 \sum_j\tau(\tilde b_j^*T\tilde a_j)\longrightarrow\tau(b^*Ta).
\]

Let \(p_s\) and \(q_t\) be the minimal projections of these two abelian algebras at their common finite stage \(\cB_m\).
Set \(C_{ts}=\tau(q_tTp_s)\).
The vectors
\((\tilde a_j(s))_{j=1}^r\) and \((\tilde b_j(t))_{j=1}^r\) have pointwise norm one.
Hence \(\displaystyle |\sum_j\tau(\tilde b_j^*T\tilde a_j)|\leq\mathscr V(C)\).

Finally fix a matrix size \(d\) and matrices \(V_t,W_s\in\U(M_d)\).
Embed \(M_d\) trace-preservingly into the lower \({\rm II}_1\)
factor \(\cP\).
Let \(V_{t,\ell},W_{s,\ell}\in A_\ell\) be the trace-preserving conditional expectations of these unitaries.
They are contractions converging in \(L^2\) to the original matrices.
Place this \(\cA_\ell\) to the left of the \(\cB_m\)-block.
The two block-diagonal contractions
\[
 u=\sum_s W_{s,\ell}\otimes p_s,\qquad
 v=\sum_t V_{t,\ell}\otimes q_t
\]
belong to \(\cQ\).
By \(\cP\)-bimodularity, preservation of \(\cB_m\) and trace factorization,
\[
 \tau(v^*Tu)=
 \sum_{t,s} C_{ts}\,\tau(V_{t,\ell}^*W_{s,\ell}).
\]
Let \(\ell\to\infty\). Contracting tests have the same supremum as
unitary tests by the Russo--Dye theorem. It follows that
\(\mathscr U(C)\leq\|T\|_{\infty\to1}\). Consequently
\(1-2\varepsilon\leq\mathbf K^G\|T\|_{\infty\to1}\) after taking the limit
in \(r\). Let \(\varepsilon\) decrease to zero.
Scalar phases are among the matrix unitaries, giving the second
inequality.
\end{proof}

\begin{remark}
We shall call $\mathbf K^\vee (\mathcal C)$ the categorical Grothendieck constant.
In Section \ref{sec:one}, we shall show that the supremum of the categorical Grothendieck constant is $\mathbf K^G$ in Corollary \ref{cor:dual-sharp}.
We shall call the constant $\mathbf K^G$ as the matrix Grothendieck constant.
In Section \ref{sec:matrices}, we shall show that the matrix Grothendieck constant is bounded by $1.39921778$, which is strictly less than the classical Grothendieck constant $K_G^{\bC}$.
\end{remark}

\begin{proposition}\label{prop:fbgi-lr-sub}
For a full unitary fusion subcategory \(\mathcal D\subset\mathcal C\), we have that
\[
 \mathbf K^\vee(\mathcal D)\leq\mathbf K^\vee(\mathcal C).
\]
\end{proposition}
\begin{proof}
Use the same hyperfinite realization of the objects of \(\mathcal C\) and its restriction to \(\mathcal D\) in forming the forward Longo--Rehren extensions.
This gives a tower \(\cB\subset \cS\subset \cR\):
\(\cB\subset \cR\) is the extension for \(\mathcal C\), while \(\cB\subset \cS\) is the extension for \(\mathcal D\).
Indeed the sum of the
homogeneous spaces indexed by \(\operatorname{Irr}(\mathcal D)\)
contains \(\cB\) and is closed under adjoints and products by duality
and the fusion rules. In the unital algebra normalization the
multiplication is the restriction of the same intertwiner contraction
to these labels, which is exactly the diagonal algebra for \(\mathcal D\).

Take commutants on \(L^2(\cR)\). We obtain the common upper factor
in the chain \(\cR'\subset \cS'\subset \cB'\), with its normalized trace.
The inclusion \(\cR'\subset \cB'\) is the opposite of the Jones dual of
\(\cB\subset \cR\).
Passing to opposite algebras preserves the constant:
\(x\mapsto (x^*)^{\rm op}\) is an antiunitary between the tracial
\(L^2\)-spaces and carries the unitary tests and the two-boxes onto one another.
The orthogonal projection \(e_{\cS}\) from \(L^2(\cR)\)
onto \(L^2(\cS)\) belongs to \(\cS'\).
The corner of \(\cS'\subset \cB'\) by \(e_{\cS}\) is the corresponding commutant inclusion on \(L^2(\cS)\).
Thus \(\cS'\subset \cB'\) is an amplification of the opposite dual of
\(\cB\subset \cS\).
Common lower-algebra corners preserve the standard invariant, and Popa's finite-depth hyperfinite uniqueness \cite{FBGIPopa} identifies this amplification with that dual up to opposite.
For the identity inclusion the same conclusion is immediate.
Every \(\cS'\)-bimodular map on \(L^2(\cB')\) is \(\cR'\)-bimodular, with exactly the same operator norm and exactly the same testing unitaries in \(\cB'\).
Taking suprema proves the claim.
\end{proof}

\begin{remark}
Suppose that $\mathcal C$, $\mathcal D$ are unitary fusion categories and $\mathcal C\boxtimes \mathcal D$ is the Deligne product of the two categories.
Then Proposition \ref{prop:fbgi-lr-sub} and Theorem \ref{thm:fbgi-dual-upper} imply that
\begin{align*}
 \max\{\mathbf K^{\vee}(\mathcal C), \mathbf K^{\vee}(\mathcal D)\}  \leq  \mathbf K^{\vee}(\mathcal C\boxtimes \mathcal D) \leq \mathbf K^G.
\end{align*}
\end{remark}

\section{The bound for the matrix Grothendieck constant}\label{sec:matrices}

In this section, we shall show that $\mathbf K^G$ is strictly less than the complex Grothendieck constant $K_G^{\bC}$.

\begin{theorem}\label{th:bound}
Every finite complex coefficient matrix $A$ satisfies
\[
 \mathscr U(A)\ge 0.71468503372\,\mathscr V(A).
\]
In particular,
\begin{align*}
\mathbf K^G\le 1.39921778 <1.4<K_G^{\bC}
\end{align*}
\end{theorem}

\begin{proof}
We give the rounding argument and specify the finite arithmetic input.
The comparison on the classical side
uses the separate theorem of Heilman, Jones and Malavolta \cite{FBGIHJM}.

Assume \(A\ne0\), scale \(\mathscr V(A)=1\), and choose maximizing unit vectors with \(\displaystyle \sum_{ij}a_{ij}z_{ij}=1\), where \(z_{ij}=\langle
x_i,y_j\rangle\).
Such vectors exist in dimension at most the number of rows plus columns, and a common phase on one side fixes the argument. Write
\[
 L(f)=\operatorname{Re}\sum_{ij}a_{ij}f(z_{ij}),\qquad
 m_j=L(z|z|^{2j}) .
\]
Thus \(m_0=1\) and \(|m_j|\le1\) by testing the mixed tensor powers
\(x^{\otimes(j+1)}\otimes\bar x^{\otimes j}\). Call a kernel \(k\)
admissible when its values on every finite vector array are limits of convex
combinations of normalized tracial matrix-contraction correlations. Then
\(|L(k)|\le\mathscr U(A)\) by the unit-ball convex hull theorem. Products
of admissible kernels are admissible by tensoring their tests.

For \(z=re^{i\theta}\), integers \(\ell,n\ge0\) with
\(n\ge|1-\ell|\) and \(n+\ell\) odd, put
\[
 W_{\ell,n}=\sup_g L\big(r^ne^{i\theta}g(r)\big),
 \qquad e^{i\ell\theta}g(r)\ \text{admissible},\quad g\ \text{real}.
\]
Here \(W_{1,0}\le\mathscr U(A)\), and \(0\le W_{\ell,n}\le1\).
For the latter bound multiply the admissible correlation, which is also a
Hilbert-space contraction correlation, by the mixed tensor monomial
\(r^ne^{i(1-\ell)\theta}\). The product is a Hilbert-space contraction
correlation and is bounded by \(\mathscr V(A)=1\).
The elementary inequalities used below are
\begin{align*}
 W_{0,n}&\ge |m_j|\quad (2j+1\ge n),&
 W_{\ell,n}&\ge W_{\ell,n+2},\\
 W_{\ell,n}&\ge\tfrac12\big(W_{|\ell-d|,n+d}
                                +W_{\ell+d,n+d}\big) &&(d\ge1).
\end{align*}
Indeed \(|z|^2\) is the real Gram kernel of \(x\otimes\bar x\). The
Clifford matrices associated with real unit vectors are symmetries whose
trace pairings are those Gram entries. Multiplying by powers of this kernel
gives the first two inequalities, including the choice of either sign.
For the third, let \(C_x\) be exterior creation by \(x^{\otimes d}\).
For contraction fields \(D_x,E_x\) the sum
\(C_x\otimes D_x+C_x^*\otimes E_x\) is contractive because the two
initial projections and the two final projections are complementary.
Its correlation with an analogous field on the other side is
\((z^d k_1(z)+\bar z^d k_2(z))/2\) by the canonical anticommutation
relations and normalized trace. Choose the two fields independently with
angular exponents \(\ell-d,\ell+d\), using conjugation for a negative
exponent, then take suprema.

We describe the remaining, numerical inequalities precisely. For
\(b=1,2\), the certificate constructs admissible kernels
\[
 k(z)=e^{ib\theta}g(r),\qquad g(r)=\sum_{v\ge0}q_v r^{b+2v}.
\]
Complex conjugation of the input and the test matrices preserves
admissibility. We may therefore replace $k$ by
\[
 k_{\mathrm{sym}}(z)=\tfrac12\big(k(z)+\overline{k(\bar z)}\big)
     =e^{ib\theta}\operatorname{Re}g(r).
\]
Below $q_v$ denotes the resulting real coefficient.
Eight tests use pairs of \(2\times2\) matrix-valued fields on two complex
Gaussian coordinates of covariances \(z,z^2\).
The coordinates come from
independent Gaussian functionals on \(x,x^{\otimes2}\).
Two further tests
use scalar Gaussian phases, respectively the phase of one coordinate and the
phase of \(\displaystyle \sum_{\nu=1}^4G_\nu(x)H_\nu(x)\) for independent Gaussian
families.
In the matrix tests the matrices at grid nodes have dyadic real and imaginary parts.
Positivity of the two diagonal entries and determinant of \(I-B^*B\) (allowing zeros) certifies contractivity pointwise, which is preserved by interpolation.
The fields are inserted in the matrix algebra generated by one exterior creation operator, with scalar phases chosen for exponent \(b\).

Expand the two Gaussian fields in orthonormal complex Hermite functions.
In each of the four matrix channels the coefficient \(q_v\) is a sum of real parts of products \(\overline{f_\nu}g_\nu\) at total degree \(b+2v\).
If \(E_f,E_g\) are the squared \(L^2\) norms of the fields and \(R_f,R_g\) the retained energies, then Parseval identity and the Cauchy--Schwarz inequality bound the entire discarded coefficient mass by \(\sqrt{(E_f-R_f)(E_g-R_g)}\).
The verifier encloses
the retained coefficients by integrating the interpolation hats against
the Hermite functions, with directed error bounds. The analytic scalar
phase coefficients are bounded separately.

To see how these bounds yield a finite certificate, substitute
\(\rho(z)=z^{\ell/b}(1-|t|+t|z|^{2h})\), for \(b\mid\ell\),
\(\ell\ge b\), \(h\ge1\) and \(|t|\le1\). This is a vector correlation by
a direct sum of two tensor powers with a sign on one side. The binomial
expansion of \(k(\rho(z))\) in the definition of \(W_{\ell,n}\) has terms
\[
 q_v \binom{b+2v}{s}(1-|t|)^{b+2v-s}t^s
 m_{(\ell+n-1)/2+(\ell/b)v+hs},\qquad 0\le s\le b+2v .
\]
The absolute binomial weights sum to one. Thus substitution cannot magnify
the retained \(\ell^1\)-coefficient error. All terms discarded beyond
moment \(95\) can be charged to \(W_{0,25}\), which bounds \(|m_j|\)
for \(j\ge12\).

The certificate adds \(61\) exterior-creation inequalities, \(9\) shifts,
\(69\) signed bounds on moments, \(22\) substituted ordinary phase bounds,
and \(9\) other certified profile bounds, with nonnegative rational
weights. In the resulting inequality
\[
 B W_{1,0}+\sum_{(\ell,n)\ne(1,0)}d_{\ell,n}W_{\ell,n}
       \ \ge\ \sum_{j=0}^{95}p_jm_j-E
\]
the tails are included in \(d_{0,25}\).
\par\smallskip
\noindent\textit{Verification of the numerical certificate.}
Supplementary Material~S1, \emph{Certificate for Theorem~4.1}, contains the
eight dyadic contraction tables, the coefficient enclosures, the rational
weights, and the verification program. Starting from the eight tables,
\texttt{certificate/verify.py} checks the contraction inequalities and
recomputes enclosures for the retained coefficients and bounds for the
discarded tails. It also generates the analytic charge-two row. The program
compares the resulting nine profiles with the archived data and uses exact
rational arithmetic to combine the 170 weighted inequalities.
The resulting lower bound for \(W_{1,0}\), with the normalization of the proof, exceeds \(71468503372/10^{11}\), and its reciprocal is
strictly less than \(139921778/10^8\).
The full verification can be reproduced from the archive root by running
\texttt{python3 -B certificate/verify.py} with the dependencies listed in
\texttt{certificate/requirements.txt}.
\par\smallskip
The following are outward rational bounds from the data:
\begin{align*}
 B&=100000000000001/10^{14},&
 p_0&\ge714685034315098/10^{15},\\
 \sum_{j=1}^{95}|p_j|&<5.852\cdot10^{-10},&
 \sum_{(\ell,n)\ne(1,0)}(d_{\ell,n})_+&\le1.2\cdot10^{-13},\\
 E&<3.370\cdot10^{-12}.
\end{align*}
The displayed bounds, \(m_0=1\), \(|m_j|\le1\) and \(0\le W_{\ell,n}\le1\)
give
\[
 \mathscr U(A)\ \ge\ W_{1,0}\ \ge\
  \frac{p_0-\sum_{j\ge1}|p_j|-\sum_{(\ell,n)\ne(1,0)}(d_{\ell,n})_+-E}{B}
  >\frac{71468503372}{10^{11}} .
\]
Undoing the normalization proves the first assertion; \(A=0\) is immediate.
The reciprocal of the displayed rational lower bound is strictly less than
\(139921778/10^8\), hence the same strict upper bound holds for
\(\mathbf K^G\).
Finally,  Heilman, Jones and Malavolta \cite{FBGIHJM} give \(1.4<K_G^{\bC}\).
\end{proof}

\begin{remark}
Corollary~\ref{cor:dual-sharp} identifies the optimal coefficient in the
matrix inequality $\mathscr V(A)\le\mathbf K^G\mathscr U(A)$ with the
supremum for the dual canonical inclusions. Combining
Theorem~\ref{th:bound} with \cite[Theorem~4.7]{WanWu} gives
\begin{align*}
  1.2363 < \mathbf K^G\leq 1.39921778.
\end{align*}
The exact value remains open.
\end{remark}

\section{Categorical Grothendieck constant one}\label{sec:one}

In this section, we shall discuss the structure of unitary fusion category $\mathcal{C}$ whose Grothendieck constant $\mathbf K^\vee(\mathcal C)=1$.

\begin{proposition}\label{prop:fbgi-braided}
Suppose that the unitary fusion category \(\mathcal C\) admits a unitary braiding.
Then
\(\mathbf K^\vee(\mathcal C)=1\).
\end{proposition}
\begin{proof}
First suppose the unitary fusion category \(\mathcal E\) is modular.
The canonical braided equivalence \(\mathcal E\boxtimes\mathcal E^{\rm rev}\simeq Z(\mathcal E)\)
of M\"uger \cite{FBGIMuger} identifies the forgetful functor with \((X,Y)\mapsto X\otimes Y\), with its braiding tensorator.
The right adjoint applied to the unit, with its canonical algebra
structure, is the diagonal Longo--Rehren algebra \(\displaystyle \bigoplus_i X_i\boxtimes\overline X_i\).
One way to see the assertion about multiplication is to identify \(I({\bf1})\) with the internal end of \({\bf1}\) in the module category for this tensor functor.
The braiding identifies its action \((X,Y)\cdot Z=(X\otimes Y)\otimes Z\) with the regular bimodule action \(X\otimes Z\otimes Y\), with the right tensor factor given the corresponding reversed-tensor convention.
Internal-end multiplication is composition, the defining multiplication of the
diagonal algebra.
This identifies the $Q$-systems and hence their hyperfinite realizations, including shading.
The forward Longo--Rehren calculation gives \(\mathbf K^\vee(\mathcal E)=1\).

For an arbitrary unitary braiding on \(\mathcal C\), the functor
\(X\mapsto (X,c_{X,-})\) embeds it as a full fusion subcategory in
\(Z(\mathcal C)\), which is modular \cite{FBGIMuger}. Apply
Proposition~\ref{prop:fbgi-lr-sub} with \(\mathcal E=Z(\mathcal C)\).
The identity two-box gives the reverse bound one.
\end{proof}

\begin{proposition}\label{prop:fbgi-pointed}
Suppose that \(G\) is a finite group and \(\omega\) is a unitary three-cocycle on $G$.
Then $\mathbf K^\vee(\operatorname{Vec}_G^\omega)=1$ if and only if $G$ is abelian.
\end{proposition}
\begin{proof}
Normalize \(\omega\). Objects of the center supported in degree
\(e\) form the ordinary category \(\operatorname{Rep}(G)\): the
half-braiding on a homogeneous line gives the group action, and
all associators in this equation involving the neutral degree are
trivial.
For any fusion category \(\displaystyle F I({\bf1})=\bigoplus_i X_i\otimes\overline X_i\).
Here this is \(|G|{\bf1}\).
Hence \(L=I({\bf1})\) belongs to that neutral subcategory.
By adjunction the multiplicity of an irreducible
\(\pi\) in \(L\) equals \(\dim\pi\), so \(L\) is the regular representation \(\lambda\) on \(\ell^2(G)\).
For \(G\ne\{e\}\) the algebras in Lemma~\ref{lem:fbgi-lr-copies} are
\[
 A_n=\operatorname{End}_G(\lambda^{\otimes n}),\qquad
 B_n=\operatorname{End}(\lambda^{\otimes n}).
\]
Averaging over \(G\) at each stage shows that their closures give
\(\cQ^G\subset \cQ\), where \(\cQ\) is the tracial infinite tensor product of \(\operatorname{End}(\ell^2(G))\), with action \(\displaystyle \alpha_g=\bigotimes_{j\ge1}\operatorname{Ad}\lambda_g\).
This action is outer for \(g\ne e\): a unitary in a leg escaping all fixed finite stages is asymptotically fixed in \(L^2\) by every inner
automorphism, whereas \(\operatorname{Ad}\lambda_g\) moves a suitable fixed one-leg unitary a positive \(L^2\)-distance.
The case \(G=\{e\}\) is the identity inclusion.

The basic construction of \(\cQ^G\subset \cQ\) is \(\cQ\rtimes G\).
Irreducibility gives the two-box \(\bC[G]\), acting by the canonical
implementations of \(\alpha_g\). If \(G\) is abelian, it acts by
scalars on the character spaces. Each space has a unitary in the
first tensor factor, given by multiplication on \(\ell^2(G)\) by a
character (or its conjugate). Testing a maximal-modulus character
block gives the constant one.

For the converse that $G$ is nonabelian, choose an irreducible representation \(\pi\) of dimension \(d>1\).
Some \(g\) has two distinct eigenvalues with
orthogonal unit eigenvectors \(e_1,e_2\). Write \(\zeta\ne1\) for their
ratio. In their plane take unit vectors
\[
 \xi_1=c e_1+s e_2,\qquad \xi_2=c'e_1+i s'e_2,
 \qquad c,s,c',s'>0,\quad c^2\ne(c')^2 .
\]
In the \(\pi\)-block of \(\bC[G]\) let \(w=|\xi_2\rangle\langle \xi_1|\) and put it zero on the other blocks.
If \(\|w\|_{\infty\to 1}=1\), there are
unitaries \(u_j,v_j\in \cQ\), after adjustment by scalar phases, with \(\operatorname{Re}\tau(v_j^*w u_j)\to1\).
Writing \(p=|\xi_1\rangle\langle \xi_1|\), Hilbert-space equality in the limit implies \(\|(1-p)u_j\|_2+\|w u_j-v_j\|_2\to0\).
In the finite tracial ultrapower \(\cQ^{\mathcal U}\) the images \(u,v\) are unitaries satisfying \(pu=u,\ wu=v\), where ${\mathcal U}$ is a free ultrafilter on $\mathbb{N}$.
Here the finite group algebra acts by finite linear combinations of componentwise automorphisms, so its action preserves bounded sequences and the \(L^2\)-null ideal.
Define a complex linear map
\[
 \Psi:\bC^d\longrightarrow \cQ^{\mathcal U},\qquad
 \Psi(z)=(|z\rangle\langle \xi_1|)u .
\]
It satisfies \(\Psi(\xi_1)=u,\ \Psi(\xi_2)=v\) and \(\Psi(\pi(h)z)=\alpha_h(\Psi(z))\).
In particular \(\Psi\) maps the \(g\)-orbits of both \(\xi_1,\xi_2\) to unitaries.

Put \(X=\Psi(e_1),Y=\Psi(e_2)\).
Omitting scalar phases, the elements \(cX+s\zeta^kY\) and \(c'X+i s'\zeta^kY\) are unitary for all \(k\).
Average their squared moduli over powers of \(\zeta\).
The two equations have determinant \(c^2-(c')^2\ne0\), giving
\(X^*X=Y^*Y=1\). At \(k=0\) the real and imaginary cross terms
in the same two equations give \(X^*Y+Y^*X=0\) and
\(X^*Y-Y^*X=0\). Thus \(X^*Y=0\), impossible since an isometry
in a finite von Neumann algebra is unitary. Consequently
\(\|w\|_{\infty\to 1}<1=\|w\|\) and \(\mathbf K^\vee(\operatorname{Vec}_G^\omega)>1\).
\end{proof}

\begin{remark}
Consider the category $\operatorname{Vec}_{\bZ/n}^{\omega_k}$ of finite-dimensional $\bZ/n$-graded Hilbert spaces.
Its simple objects are the homogeneous lines, their tensor product is addition of degrees, and the associator $(a\otimes b)\otimes c\to a\otimes(b\otimes c)$ acts by
\[
 \omega_k(a,b,c)=\zeta^{k a\kappa(b,c)},\qquad
 \zeta=e^{2\pi i/n},\qquad
 \kappa(b,c)=\left\lfloor\frac{b+c}{n}\right\rfloor .
\]
Here $n\ge2$, $0\le k<n$, and the representatives of all degrees lie in $\{0,\ldots,n-1\}$.
Write $[a+b]$ for the representative of the sum.
The integer $\kappa$ records whether addition produces a carry.
The identity $\kappa(a,b)+\kappa([a+b],c)=\kappa(b,c)+\kappa(a,[b+c])$ gives the cocycle equation.
These cocycles represent all classes in $H^3(\bZ/n,\mathbb T)$, where $\mathbb T$ is the unit circle \cite[\S3]{FBGIHWY}.

For all $n,k$ one has $\mathbf K^\vee(\operatorname{Vec}_{\bZ/n}^{\omega_k})=1$ by Proposition~\ref{prop:fbgi-pointed}.
The category admits a unitary braiding precisely when $n\mid 2k$.

In fact, a braiding on homogeneous lines is specified by scalars $r(a,b)$.
With the displayed associator its two hexagon equations are
\begin{align*}
 r(a,[b+c])&=r(a,b)r(a,c)\,\zeta^{-ka\kappa(b,c)},\\
 r([a+b],c)&=r(a,c)r(b,c)\,\zeta^{kc\kappa(a,b)} .
\end{align*}
Put $q=r(1,1)$.
Adding $1$ successively without a carry gives
$r(1,j)=r(j,1)=q^j$ for $1\le j<n$.
In the final addition
$(n-1)+1$, the first hexagon gives $1=r(1,0)=q^n\zeta^{-k}$,
and the second gives $1=r(0,1)=q^n\zeta^k$.
Thus $\zeta^{2k}=1$.
Conversely, if $n\mid 2k$, take $q\in\mathbb T$ with $q^n=\zeta^k=\zeta^{-k}$ and set $r(a,b)=q^{ab}$ on the chosen representatives.
Reduction of $b+c$ modulo $n$ contributes the factor $q^{-na\kappa(b,c)}$, as required by the first hexagon.
Reduction of $a+b$ gives $q^{-nc\kappa(a,b)}=\zeta^{kc\kappa(a,b)}$, as required by the second.
This also proves unitarity.
The calculation is the cyclic case of \cite[Prop.~3.2]{FBGIHWY}.
\end{remark}

\begin{remark}
Suppose that $G$ is a finite group.
We have that $\mathbf K^\vee (\mathrm{Rep} (G))=1$.
\end{remark}

\begin{corollary}
\label{cor:dual-sharp}
We have that
\[
 \sup_{\mathcal C}\mathbf K^\vee(\mathcal C)
 =\sup_{n\ge2}\mathbf K^\vee(\operatorname{Vec}_{S_n})
 =\mathbf K^G<1.4<K_G^{\bC},
\]
where the first supremum runs over all unitary fusion categories.
\end{corollary}
\begin{proof}
The upper bound is Theorem~\ref{thm:fbgi-dual-upper}. For the
reverse bound the pointed model in Proposition~\ref{prop:fbgi-pointed}
realizes the dual for $\operatorname{Vec}_{S_n}$ as $\cQ^{S_n}\subset \cQ$, where $\cQ$ is a hyperfinite $\mathrm{II}_1$ factor.
We recall the permutation approximation to explain why these particular groups suffice.

Fix a finite coefficient matrix $A$ and maximizing unit vectors
$x_i,y_j\in\bC^r$ for $\mathscr V(A)$, with the inner product linear in the second variable.
Sample $n$ independent uniform vectors
$Z_h$ on the sphere of radius $\sqrt r$.
For each $x$ in the finite list form the vector $(\langle Z_h,x\rangle)_{h=1}^n$ with the normalized counting norm.
Its pairings converge to the given pairings because $\mathbb E Z_hZ_h^*=1$.
All these coordinate samples have the same law on the disk of radius $\sqrt r$.
Partition the disk into finitely many sets of diameter at most $\eta$.
In each set, its frequency in each sample converges to its probability. For each sample we may therefore match all but $o(n)$ of its coordinates to those of one reference sample in the same sets.
The permutation so obtained has mean squared error at most $\eta^2+4r\,o(1)$. Normalizing the reference gives a unit vector $f$.
Taking $n$ large and then $\eta$ small shows that, to arbitrary accuracy, the given Gram entries are $\displaystyle \langle\rho(g_i)f,\rho(h_j)f\rangle$ for permutations $g_i,h_j\in S_n$ in the permutation representation $\rho$.

Put $\displaystyle t=\sum_{ij}a_{ij}g_i^{-1}h_j$ in the finite group algebra. Its
two-box norm dominates $|\langle f,\rho(t)f\rangle|$ by faithfulness
of the group algebra representation in the basic construction.
This lower bound approaches $\mathscr V(A)$. For any unitary test $u,v\in \cQ$, invariance of the trace under the action gives
\[
 \tau(v^*t(u))
  =\sum_{ij}a_{ij}\tau\big(\alpha_{g_i}(v)^*\alpha_{h_j}(u)\big).
\]
This has absolute value at most $\mathscr U(A)$, since any finite
unitary list in $\cQ$ is approximable in $L^2$ by unitaries in a single matrix algebra \cite[Theorem 4.7]{WanWu}.
Indeed conditional expectations into the
increasing matrix stages give contractions, and polar decomposition
corrects them to unitaries with vanishing $L^2$ error.
Taking the supremum over $A$ proves the two equalities.
The rest follows from Theorem \ref{th:bound}.
\end{proof}

\begin{remark}\label{rem:fbgi-standard-model-transfer}
For an irreducible finite-depth tracial realization \(\cP\subset \cQ\)
with the same standard invariant as a hyperfinite standard model
\(\cP_{\rm st}\subset \cQ_{\rm st}\), there is a one-sided comparison
\[
 \KNM{\cP}{\cQ}\leq \KNM{\cP_{\rm st}}{\cQ_{\rm st}} .
\]
Indeed choose a Jones tunnel in each inclusion, using a generating tunnel for the standard model.
For a two-box \(T\), an element
\(x\in \cP_{-2n}'\cap \cQ\) has \(y=Tx\in \cP_{-2n}'\cap \cQ\), uniquely determined by \(ye_{\cP}=Txe_{\cP}\) in \(\cP_{-2n}'\cap \cQ_1\).
This identity follows by applying both sides to \(L^2(\cP)\) and using
right \(\cP\)-linearity, and \(y\mapsto ye_{\cP}\) is injective.
Thus the two-box action on the finite stage, the normalized pairings there and \(\|T\|\) are preserved by any isomorphism of standard invariants.
Finite-stage unitary tests from the model are therefore available in the given realization.
Their supremum gives the full model testing norm: conditional expectations of arbitrary contractions onto the generating finite stages converge in \(L^2\), and contraction and unitary suprema agree at every stage.
Dividing the common numerator by the two testing norms proves the comparison.
Consequently the canonical model upper bounds, and in particular any model value of one, extend to such tracial realizations.

Finally, we see that removing the hyperfiniteness in the definition of $\mathbf K^\vee (\mathcal{C})$ does not change the supremum $\displaystyle \sup_{\mathcal{C}}\mathbf K^\vee(\mathcal{C})$.
\end{remark}

For a pointed category $\mathcal C=\operatorname{Vec}_G^\omega$, the
fusion ring is $K_0(\mathcal C)=\bZ[G]$. Proposition~\ref{prop:fbgi-pointed}
therefore gives the equivalence when $\mathcal C$ is pointed:
\[
 \mathbf K^\vee(\mathcal C)=1
 \quad\Longleftrightarrow\quad K_0(\mathcal C)\text{ is commutative}.
\]
For a general unitary fusion category, commutativity has a precise
algebraic consequence. The dual two-box algebra
$\operatorname{End}_{Z(\mathcal C)}(I(\mathbf1))$ is isomorphic as an
algebra to $K_0(\mathcal C)\otimes_{\bZ}\bC$
\cite[Remark~4.5]{FBGIShimizu}. Thus commutativity is equivalent to
multiplicity-freeness of $I(\mathbf1)$. In this case one can state
exactly what the unitary test requires in addition.

\begin{proposition}\label{prop:fbgi-commutative-sector-test}
Suppose $K_0(\mathcal C)$ is commutative and let $\cP\subset \cQ$ be the canonical hyperfinite tracial dual inclusion.
Then $\mathbf K^\vee(\mathcal C)=1$ if and only if, for every minimal projection $p$ of the dual two-box, there are unitaries $u_n\in \cQ$ with $\|(1-p)u_n\|_2\to 0$.
\end{proposition}
\begin{proof}
For an orthogonal projection $p$, the Cauchy--Schwarz inequality gives
\[
 \|p\|_{\infty \to 1}=\sup_{u,v\in\U(\cQ)}|\langle pu,pv\rangle|
         =\sup_{u\in\U(\cQ)}\|pu\|_2^2 .
\]
If the constant is one, each nonzero $p$ has $\|p\|_{\infty \to 1}=1$, which gives the required sequence.
Conversely, write an arbitrary two-box as $\displaystyle T=\sum_j t_jp_j$ in its minimal projections.
Choose $j$ with $|t_j|=\|T\|$.
Along a sequence for $p_j$, $\displaystyle \langle Tu_n,u_n\rangle=\sum_i t_i\|p_i u_n\|_2^2\to t_j$.
Thus $\|T\|_{\infty\to1}=\|T\|$.
\end{proof}

In the following, we present an example of unitary fusion category with commutative Grothendieck ring and $\mathbf K^\vee(\mathcal C)>1$.
\begin{theorem}\label{thm:fbgi-commutative-gap}
Let $G=Q_8\rtimes H$, where $Q_8=\{\pm1,\pm i,\pm j,\pm k\}$ and a generator of $H=\bZ/3$ cyclically permutes $i,j,k$.
Let $\mathcal C$ be the unitary fusion category of $\bC[H]$-bimodules in $\operatorname{Vec}_G$, with the untwisted multiplication and associator.
Then
\[
 K_0(\mathcal C)\text{ is commutative},
 \qquad
\mathbf K^\vee(\mathcal C)\ \ge\ 18-12\sqrt2\ >1.
\]
\end{theorem}

\begin{proof}
\emph{The fusion ring.}
A graded $\bC[H]$-bimodule is determined by its fibers over $Q_8$.
Right multiplication identifies the fibers over $x$ and $xh$, while $v\mapsto hvh^{-1}$ gives the $H$-equivariance over $Q_8$.
In this description the relative tensor product is the usual graded tensor product with diagonal $H$-action.
Indeed the balancing relation moves every intervening $h\in H$ to the next factor.
Simples are therefore indexed by an $H$-orbit in $Q_8$ and an irreducible representation of its stabilizer.
The fixed points $1,-1$ give six invertibles, indexed by $\{\pm1\}\times\widehat H$.
Their classes are central since the degrees $\pm1$ are central and the action on each such line is scalar.
The two free orbits $\{i,j,k\}$ and $\{-i,-j,-k\}$ each give one simple of dimension three.
Tensoring with the trivial-character line of degree $-1$ interchanges them.
Thus the ring is generated by central invertibles and a single further class, and is commutative.

\smallskip
\emph{An intermediate inclusion of the canonical dual.}
Put $\Omega=G/H$. Under the Morita equivalence of centers
$Z(\mathcal C)\simeq Z(\operatorname{Vec}_G)$, the dual
Longo--Rehren algebra $L=I(\mathbf1)$ corresponds to the full center
of $\bC[H]$. Its degree-$e$ subalgebra is
$A=\operatorname{Fun}(\Omega)$, with pointwise multiplication and
the left translation action of $G$
\cite[Remarks~1.4 and~2.22, Theorem~3.2]{FBGIDavydovSimmons}.
It lies in the neutral subcategory $\operatorname{Rep}(G)$.
The subalgebra $A\subset L$ therefore gives an intermediate factor
$\cP\subset \cS\subset \cQ$ of the canonical dual, with $\cP\subset \cS$ realizing $A$ \cite{FBGIJonesPenneys}.
In the fixed-point realization of $\operatorname{Rep}(G)$ this inclusion is
\[
 \cR^G\ \subset\ (\cR\bar\otimes A)^G\ \cong\ \cR^H .
\]
The isomorphism on the right is evaluation at $H$.
The $Q$-system determines the standard invariant, so the hyperfinite realizations agree by \cite{FBGISchaflitzel,FBGIPopa}.
Every two-box $T$ for $\cP\subset \cS$ extends by zero on
$L^2(\cQ)\ominus L^2(\cS)$.
Its norm is preserved, and its pairing on
$u,v\in \cQ$ is $\langle T \bE_{\cS}(u),\bE_{\cS}(v)\rangle$. Conditional
expectation sends contractions to contractions, and the supremum over
contractions agrees with the unitary test by Russo--Dye. Hence
$\mathbf K^\vee(\mathcal C)\ge \KNM{\cP}{\cS}$.

\smallskip
\emph{A projection for the subgroup inclusion.}
View $G$ as unit quaternions in $SU(2)$, taking
$h=-(1+i+j+k)/2$ as generator of $H$. Choose a unit eigenvector $a$
of $h$ and twist the defining representation by a character of
$G/Q_8=H$ so that $ha=a$ in the twisted representation $\pi$.
The unit vectors
$z(x)=\pi(g)a$ for $x=gH\in\Omega$ are thus well defined.
Write their rank-one projections as
\[
 z(x)z(x)^*=\frac12\Bigl(I_2+\sum_{r=1}^3 n_r(x)\sigma_r\Bigr),
\]
where $\sigma_1,\sigma_2,\sigma_3$ are the Pauli matrices in the
three quaternion directions. Conjugation by $h$ cycles these directions,
so the vector for $a$ is $\pm(1,1,1)/\sqrt3$. Conjugation by $i,j,k$
changes two signs at a time. Consequently, under uniform measure on
the eight cosets, the four vertices of a regular tetrahedron each
occur twice. In particular
\begin{equation}\label{eq:fbgi-tetrahedron-moments}
 \bE n_r=0,\qquad \bE n_r n_s=\delta_{rs}/3,
 \qquad \bE\,zz^*=I_2/2.
\end{equation}

Let $p$ project $L^2(\Omega)$ onto the span of the coordinate functions $z_1,z_2$.
This span is $G$-invariant, so $p$ is a norm-one two-box for the fixed-point realization, as in Lemma \ref{lem:cb}.
By \eqref{eq:fbgi-tetrahedron-moments}, $\sqrt2 z_1,\sqrt2 z_2$ are orthonormal. The projection kernel, with respect to uniform probability, is $\displaystyle K(x,y)=2\sum_i z_i(x)\overline{z_i(y)}$.
Each row has $L^2$-norm $\sqrt2$.

For any matrix size $m$ and any $U\colon\Omega\to\U(M_m)$, write $w=(\id_m\otimes p)U=z_1 A_1+z_2 A_2$.
The Cauchy--Schwarz inequality on each kernel row gives $\|w(x)\|_\infty\le\sqrt2$.
Use normalized traces for all matrix $L^2$-norms. Since $U(x)$ is
unitary, subtracting $U^*U$ from $w^*w$ and applying the triangle
inequality gives
\begin{equation}\label{eq:fbgi-tetrahedron-upper}
 \bE\|w(x)^*w(x)-I_m\|_2^2
 \le (1+\sqrt2)^2\bE\|w(x)-U(x)\|_2^2
 = (1+\sqrt2)^2(1-\|w\|_2^2).
\end{equation}
Here the last equality is orthogonality of the projection in the product trace.
For the reverse estimate, put $B=(A_1\ A_2)$ and $D=B^*B-I_{2m}$.
The row $B$ has a kernel of dimension at least $m$, whence
$\|D\|_2^2\ge1/2$.
Expand $\displaystyle D=I_2\otimes D_0+\sum_{r=1}^3\sigma_r\otimes D_r$.
Compression by $z(x)\otimes I_m$ gives $\displaystyle w(x)^*w(x)-I_m=D_0+\sum_r n_r(x)D_r$.
The Pauli matrices together with $I_2$ are orthonormal for the normalized matrix trace.
Thus \eqref{eq:fbgi-tetrahedron-moments} gives
\[
 \bE\|w(x)^*w(x)-I_m\|_2^2
 =\|D_0\|_2^2+\frac13\sum_{r=1}^3\|D_r\|_2^2
 \ge\frac13\|D\|_2^2\ge\frac16 .
\]
Combining this with \eqref{eq:fbgi-tetrahedron-upper} bounds $\|w\|_2^2$ uniformly in $m$ and $U$.
Since $p$ is an orthogonal projection, Lemma \ref{lem:cb} now gives
\[
 \|p\|_{\infty \to 1}=\sup_{m,U}\|(\id_m\otimes p)U\|_2^2
 \le 1-\frac{1}{6(1+\sqrt2)^2}=\frac{3+2\sqrt2}{6}.
\]
Taking the reciprocal in the norm ratio for $p$ proves the theorem.
\end{proof}

\begin{remark}
The example disproves the implication from commutativity of the Grothendieck ring $K_0(\mathcal C)$ to $\mathbf K^\vee(\mathcal C)=1$.
\end{remark}

Use the canonical spherical structure of the unitary fusion category
$\mathcal C$. For a simple $X$, its second Frobenius--Schur indicator
$\nu_2(X)$ is the trace of the pivotal rotation on
$\operatorname{Hom}(\mathbf1,X\otimes X)$. This space is zero if
$X\not\simeq\overline{X}$.
If $X\simeq\overline{X}$, it is one-dimensional and
the rotation acts by $+1$ or $-1$ \cite{FBGINgSchauenburg}.
Thus nonvanishing detects self-duality and allows either sign.

\begin{theorem}\label{thm:fbgi-fs-dual}
Suppose that $\mathcal C$ is a unitary fusion category with $\dim(\mathcal C)>1$.
\begin{enumerate}
\item If $\nu_2(X)\ne0$ for every simple $X$, then $\mathbf K^\vee(\mathcal C)=1.$
\item If $g$ is invertible and $X$ is simple such that $ \nu_2(g)\ne0,\, \nu_2(X)\ne0,\, \nu_2(g\otimes X)=0$,  then $\displaystyle \mathbf K^\vee(\mathcal C)\ge \frac{75}{74}.$
The same lower bound holds whenever conjugation by an invertible
simple permutes the simple isomorphism classes nontrivially.
\end{enumerate}
\end{theorem}

\begin{proof}
\emph{A real basis of maps on the dual inclusion.}
Let $\cN \subset \cM$ be the forward Longo--Rehren inclusion and write
$H_X\subset L^2(\cM)$ for its simple $\cN$--$\cN$ summand indexed by $X$.
As in Proposition~\ref{prop:fbgi-lr-sub}, we may compute the dual constant on $\cP=\cM'\subset \cQ=\cN'$ on $L^2(\cM)$.
Put $\mathcal A=\operatorname{End}_{\cP-\cP}(L^2(\cQ))$, and let $J\xi=\xi^*$ be the tracial conjugation.
Write $p_X$ for the projection onto $H_X$ in $\cQ$ and $e_{\cN}=p_{\mathbf1}$.

Choose a finite right $\cN$-module frame $x_i\in \cM\cap H_X$ with $\displaystyle \sum_i x_i e_{\cN} x_i^*=p_X$. Such a frame is obtained by projecting
a finite right basis for $\cN \subset \cM$ onto $H_X$.
For $z\in \cQ$ define
\[
  \Phi_X(z)=\sum_i x_i z x_i^* .
\]
This expression is independent of the frame. Indeed, changes of Parseval frame use the coefficients $\bE_{\cN}(x_i^*y_j)\in \cN$, which
commute with $z$.
Left multiplication of the frame by a unitary of $\cN$ gives another frame, so $\Phi_X(z)\in \cQ$.
The map is normal,
completely positive and $P$-bimodular.
Both $\Phi_X(1)$ and the density of the positive functional $\tau_{\cQ}\circ\Phi_X$ are scalar
by $\cP'\cap \cQ=\bC1$. The Schwarz inequality after normalization thus
gives a bounded operator on $L^2(\cQ)$. In particular $\Phi_X\in\mathcal A$
and $J\Phi_XJ=\Phi_X$. Since $\Phi_X(e_{\cN})=p_X$, these operators
are linearly independent. They form a basis because adjunction gives
\[
 \dim\mathcal A=\dim\operatorname{End}_{Z(\mathcal C)}(I(\mathbf1))
 =\dim\operatorname{Hom}_{\mathcal C}
       \Bigl(\bigoplus_X X\otimes\overline{X},\mathbf1\Bigr)
 =|\operatorname{Irr}(\mathcal C)|.
\]

We also need the Hilbert space adjoint. If $Y\ne\overline{X}$, then
$e_{\cN} x_i p_Y=0$. Indeed $x_i^*\in H_{\overline{X}}$, so orthogonality of
the right $\cN$-modules gives $\bE_{\cN}(x_i y)=0$ for bounded $y\in H_Y$.
Consequently $\tau_{\cQ}(e_{\cN}\Phi_X(p_Y))=0$. Expanding $\Phi_X^*$ in
the basis just constructed and pairing $\Phi_X^*(e_{\cN})$ with $p_Y$
shows that $\Phi_X^*$ is a positive scalar multiple of $\Phi_{\overline{X}}$.
The surviving coefficient is positive since $\Phi_X$ is nonzero
and $\tau_{\cQ}(e_{\cN}\Phi_X(p_{\overline{X}}))\ge0$.
In particular, if $X\simeq\overline{X}$, taking adjoints twice gives
$\Phi_X^*=\Phi_X$.

\smallskip
\emph{Testing a self-dual sector.}
Assume every simple is self-dual. Duality fixes each element of the
distinguished basis of $K_0(\mathcal C)$ and reverses products, so
the ring is commutative. By the two-box identification preceding
Proposition~\ref{prop:fbgi-commutative-sector-test}, $\mathcal A$ is
commutative as well. Its minimal projections are joint spectral
projections of the commuting self-adjoint operators $\Phi_X$. Each
is a real polynomial in these operators and hence commutes with $J$.

Fix such a projection $p$. By Lemma~\ref{lem:fbgi-lr-copies}, the local algebras $\cB_n$ are dense and $p$ preserves each $\cB_n$.
Since $pJ=Jp$, taking the real or imaginary part of a nonzero vector in $p\cB_n$ gives $x=x^*\in p\cB_n$ with $\tau_{\cQ}(x^2)=1$ after rescaling.
Take $k$ commuting, trace-independent copies $x_1,\ldots,x_k$ in $p\cB_{kn}$.
The lower tunnel factor $\cP_{-2kn}\subset \cP$ commutes with $\cB_{kn}$ and contains a matrix algebra with $k$ anticommuting self-adjoint unitaries $c_1,\ldots,c_k$.
Hence
\[
 Y_k=\frac1{\sqrt{k}}\sum_{j=1}^k c_jx_j\in pL^2(\cQ),\qquad
 Y_k^2=\frac1k\sum_{j=1}^k x_j^2,\qquad
 \|Y_k^2-1\|_2^2=\frac{\tau_{\cQ}(x^4)-1}{k}.
\]
The first assertion uses $\cP$-bimodularity.
Take $u_k=\sgn(Y_k)$ with value $1$ at zero. Then $u_k$ is unitary and
$\|(1-p)u_k\|_2\le\|u_k-Y_k\|_2\le\|1-Y_k^2\|_2\to0$.
Proposition~\ref{prop:fbgi-commutative-sector-test} now gives
$\mathbf K^\vee(\mathcal C)=1$.

\smallskip
\emph{A unitary test for nontrivial conjugation.}
Suppose $gXg^{-1}\not\simeq X$ for some simple $X$, with tensor products abbreviated by juxtaposition.
By Theorem~\ref{thm:forward-lr-exact}, $H_g$ contains a unitary $v_g$.
The diagonal Longo--Rehren multiplication and invertibility of $g$
give $v_g\cN v_g^*=\cN$ and $v_gH_Xv_g^*=H_{gXg^{-1}}$.
Thus $\alpha=\operatorname{Ad}(v_g)|_{\cQ}$ fixes $\cP$ pointwise.
It has finite order since $v_g^{\operatorname{ord}(g)}\in N$.
Its unitary implementation on $L^2(\cQ)$ belongs to $\mathcal A$.
Conjugating the frame above gives
$\alpha\Phi_X\alpha^{-1}=\Phi_{gXg^{-1}}\ne\Phi_X$.
Hence the implementation is nonscalar in some matrix block of $\mathcal A$.

Choose orthonormal eigenvectors $e_1,e_2$ in this block with distinct
eigenvalues $\lambda_1,\lambda_2$. Write $\zeta=\lambda_2/\lambda_1$,
$c=2/\sqrt5$, $s=1/\sqrt5$ and put
\[
 \xi_1=ce_1+se_2,\qquad \xi_2 =se_1+ic e_2,\qquad
 p=|\xi_1\rangle\langle \xi_1|,\qquad w=|\xi_2\rangle\langle \xi_1|.
\]
Extend $p,w$ by zero on the other blocks.
Then $\|w\|=1$.
For testing unitaries $u,v\in \cQ$, adjust a scalar phase so that $t=\langle wu,v\rangle\ge0$, and set
\[
 q=\|pu\|_2,\qquad \epsilon_1=\|pu-u\|_2,\qquad
 \epsilon_2=\|wu-v\|_2 .
\]
In particular $t\le q\le1$ and $\epsilon_1^2+\epsilon_2^2=2(1-t)$.
Define $A=(|e_1\rangle\langle \xi_1|)u$ and
$B=(|e_2\rangle\langle \xi_1|)u$ in $L^2(\cQ)$.
Both have norm $q$.
The two vectors
\[
 C_k=cA+s\zeta^kB,\qquad D_k=sA+ic\zeta^kB
\]
are $\lambda_1^{-k}\alpha^k(pu)$ and $\lambda_1^{-k}\alpha^k(wu)$, respectively.
Thus $C_k,D_k$ have norm $q$ and are within $\epsilon_1,\epsilon_2$ of unitaries.
If $\|Z\|_2=q\le1$ and $Z$ is within $\delta$ of a unitary, tracial H\"older inequality gives $\|ZZ^*-1\|_1,\|Z^*Z-1\|_1\le(1+q)\delta\le2\delta$.

Average $C_k C_k^*-1$ and $D_k D_k^*-1$ over the powers of $\zeta$.
The mixed terms average to zero. Subtracting the two averages gives
\[
 (c^2-s^2)\|AA^*-BB^*\|_1\le2(\epsilon_1+\epsilon_2).
\]
For the right products, average $\bar\zeta^k(C_k^*C_k-1)$ and $\bar\zeta^k(D_k^*D_k-1)$.
If $\zeta^2\ne1$, the resulting coefficients are $cs A^*B$ and $ics A^*B$, respectively.
If $\zeta=-1$, they are $cs(A^*B+B^*A)$ and $ics(A^*B-B^*A)$.
Taking the smaller bound in the first case and adding the two bounds after division by two in the second gives, in both cases,
\[
 cs\|A^*B\|_1\le\epsilon_1+\epsilon_2.
\]

Finally, apply the Powers--St{\o}rmer inequality to $\rho=AA^*$
and $\sigma=BB^*$. Since $\tau_{\cQ}(\rho)=\tau_{\cQ}(\sigma)=q^2$ and polar
decomposition gives $\|\rho^{1/2}\sigma^{1/2}\|_1=\|A^*B\|_1$, we obtain
\[
 q^2\le\|A^*B\|_1+\tfrac12\|AA^*-BB^*\|_1 .
\]
Combining the three estimates yields
\[
 t^2\le q^2\le
 \left(\frac1{cs}+\frac1{c^2-s^2}\right)(\epsilon_1+\epsilon_2)
 \le\frac{25}{3}\sqrt{1-t}.
\]
At $\displaystyle t=\frac{74}{75}$ the left side is $\displaystyle \frac{5476}{5625}$, strictly greater than
the right side $\displaystyle \frac{5}{3\sqrt3}$.
The left side increases with $t$ and the right side decreases. Therefore $\displaystyle \|w\|_{\infty \to 1}\le \frac{74}{75}$ and
$\displaystyle \mathbf K^\vee(\mathcal C)\ge \frac{75}{74}$.

If $\nu_2(g)$ and $\nu_2(X)$ are nonzero, then $g^{-1}\simeq g$
and $\overline{X}\simeq X$. Thus $\overline{gX}\simeq Xg$.
Since $gX$ is simple, $\nu_2(gX)=0$ gives $gX\not\simeq Xg$, or
equivalently $gXg^{-1}\not\simeq X$. The conjugation estimate applies.
\end{proof}


\section{Grothendieck constants for \texorpdfstring{$Q$}{Q}-systems}

Changing the $Q$-system in a fixed representation category can raise
the Grothendieck constant above the classical complex constant.
We first give an explicit example with two eigenvalues. We then use
the full approximation in \cite[Section~3.8]{WanWu} to reach the
sharp supremum $\pi/2$.

\begin{proposition}\label{prop:model}
There are finite groups \(G_j\), connected \(G_j\)-algebras \(A_j\), and nonzero equivariant orthogonal projections \(P_j\) on \(L^2(A_j)\) with \(P_j(1)=0\) such that
\[
 \limsup_j  \left\|\frac{P_j-d_0\id}{1-d_0}\right\|_{\infty\to 1}<0.701400374,\qquad d_0=0.1291.
\]
\end{proposition}
\begin{proof}
Fix a word-length cutoff \(l\) and tolerance \(\varepsilon\). Take the exchangeable matrix seeds from \cite[Proposition~3.22]{WanWu}.
They consist of an irreducible \(d\)-dimensional unitary representation \(\rho\) of a finite group \(K\) and selfadjoint \(B_i\in M_d\), indexed by the \(m=|K|L\) colors in \(K\times[L]\), with \(B_{ki}=\rho(k)B_i\rho(k)^*\). For any word of length \(p\le l\), the \(S_m\)-average of \(\tr_d(B_{\sigma i_1}\cdots B_{\sigma i_p})\) differs by at most \(\varepsilon\) from the corresponding free variance-one semicircular moment. To recall existence, choose \(d\) large and use independent truncated GUE seeds \(D_b\), putting \(B_{(k,b)}=\rho(k)D_b\rho(k)^*\). Independent GUE moments converge to free moments \cite{MS}, and a sufficiently high cutoff preserves each of the finitely many moments. Two distinct sampled colors share a seed orbit with probability \(O_l(1/L)\); the same bound holds for overlap between two independent lists. At fixed cutoff this bounds the covariance of the permutation average, since disjoint seed lists are independent. Unitary invariance and simultaneous approximation of the finitely many patterns give the assertion. The standard representation of \(S_{d+1}\) supplies \(\rho\).

Let \(W=\{\pm1\}^m\rtimes S_m\) act on signed coordinate vectors. Embed \(K\) by its permutation of the colors and set \(B(\pm e_i)=\pm B_i\). Define
\[
 A=\mathrm{Fun}(W,M_d),\quad G=W\times K,\quad
 ((g,k)a)(t)=\rho(k)a(g^{-1}tk)\rho(k)^*.
\]
The action on the blocks is transitive. The stabilizer of \(1\) is the diagonal \(K\) acting irreducibly on its matrix block, so \(A^G=\mathbb C1\). Put \(E_i(t)=B(t^{-1}e_i)\). The action sends \(E_i\) to \(E(ge_i)\), extending \(E\) by signs. These elements are centered and trace-orthogonal, with a common variance arbitrarily close to one. Normalize by the common standard deviation and let \(P\) project onto their span. Sign averaging annihilates a word when any color occurs oddly. Otherwise its trace is the permutation average above up to normalization. Thus the trace error is constant on equality patterns and arbitrarily small on each.

Let \((B,\tau)\) be a finite tracial algebra. Assume that both square sums \(\displaystyle \sum_i a_i^*a_i\) and \(\displaystyle \sum_i a_i a_i^*\) are contractions in \(B\).
Write \(\displaystyle X=\sum_i a_i\otimes E_i\), \(\displaystyle Y=\sum_i a_i\otimes s_i\) for free semicirculars \(s_i\).
On each pattern \(\pi\) with even block sizes and length \(p\) the coefficient sum
\[
 \sum_{\ker(i_1,\ldots,i_p)=\pi}\tau(a_{i_1}^{(1)}\cdots a_{i_p}^{(p)}),
 \qquad a_i^{(h)}=a_i\ \text{or }a_i^*\quad\text{as prescribed per slot},
\]
is bounded in modulus solely in terms of \(p\).
Insert a common independent Rademacher family \(\epsilon_i\) in all slots: its product is one on this pattern. Expand the inequalities between distinct blocks by inclusion--exclusion.
Enforce every required equality by inserting an independent unit-phase family conjugately in the two relevant slots and integrating.
For fixed phases each slot is now \(\displaystyle \sum_i\epsilon_i z_i a_i^{(h)}\) with \(|z_i|=1\).
Its \(L^p\) norm over signs and \(B\) is bounded by the tracial noncommutative Khintchine inequality and the square-sum assumptions \cite{LP}.
H\"older's inequality bounds the product uniformly in \(m,B\) and the phases.
Both scalar and free moments vanish on patterns with odd blocks.
Thus all even moments of \(|X|\) approach those of \(|Y|\) uniformly as \(l\) grows and the tolerances decrease sufficiently rapidly.
Since \(\|Y\|\le2\) by its free creation-operator realization, tightness, determinacy and uniform integrability give the same uniform comparison for continuous tests of polynomial growth.

For a contraction \(U\in B\bar\otimes A\), \(X=(\id\otimes P)U\) has coefficients \(a_i=(\id\otimes\tau_A)((1\otimes E_i)U)\).
Positivity of the partial trace of \((U-X)^*(U-X)\), and the adjoint identity, imply both square-sum bounds.
Orthonormality gives \(\|X\|_2^2=\|Y\|_2^2=\operatorname{Re}\langle U,X\rangle\).

Fix a stage $j$.
By Lemma~\ref{lem:cb} it suffices to take $B=M_k$, with its normalized
trace, and to estimate the unitary tests uniformly in $k$.
Write $\tau$ for the normalized product trace in each of the two models.
For unitaries $U,V\in B\bar \otimes A$, rotate $V$ by a scalar so that
$\langle(\mathrm{id}\otimes P)U-d_0U,V\rangle$ is real and nonnegative.
Put $U_+=(U+V)/2$ and $U_-=(U-V)/2$. Apply the preceding paragraph
to the contraction $U_+$, so that
\[
 a_i=(\mathrm{id}\otimes\tau_A)((1\otimes E_i)U_+),\qquad
 X=(\mathrm{id}\otimes P)U_+=\sum_i a_i\otimes E_i,\qquad
 Y=\sum_i a_i\otimes s_i .
\]
In particular, both square sums of the $a_i$ are contractions and
$\|X\|_2^2=\|Y\|_2^2=\operatorname{Re}\langle U_+,X\rangle$.
Self-adjointness of $\mathrm{id}\otimes P$ and
$\|U_+\|_2^2+\|U_-\|_2^2=1$ give
\begin{align*}
 \big|\langle(\mathrm{id}\otimes P)U-d_0U,V\rangle\big|
 &=d_0+\|X\|_2^2-2d_0\|U_+\|_2^2
      -\|(\mathrm{id}\otimes P)U_-\|_2^2\\
 &\le d_0-\|X\|_2^2+2\tau\bigl(H_{d_0}(|X|)\bigr),
\end{align*}
where $\displaystyle H_{d_0}(r)=\max_{-1\le t\le1}(rt-d_0t^2)$ for $r\ge0$.
Indeed, the singular-value trace inequality on each matrix block, applied to $X$ and the contraction $U_+$, gives $\operatorname{Re}\langle U_+,X\rangle-d_0\|U_+\|_2^2 \le\tau(H_{d_0}(|X|))$.

Apply the uniform moment transfer above to the fixed function $H_{d_0}$.
Since $\|X\|_2=\|Y\|_2$, this gives
\[
 \frac{\big|\langle(\mathrm{id}\otimes P)U-d_0U,V\rangle\big|}{1-d_0}
 \le
 \frac{d_0-\|Y\|_2^2+2\tau(H_{d_0}(|Y|))}{1-d_0}+o_j(1),
\]
uniformly in $k,U,V$. To check the variance range used in the numerical
estimate, apply the same transfer to $r\mapsto r$.
By \cite[Lemma~3.12]{WanWu},
\[
 \|Y\|_2^2
 =\operatorname{Re}\langle U_+,X\rangle
 \le \tau(|X|)
 =\tau(|Y|)+o_j(1)
 \le \frac{8}{3\pi}\|Y\|_2+o_j(1).
\]
Consequently $\displaystyle \|Y\|_2^2\le \frac{64}{9\pi^2}+o_j(1)<0.721$ for all
sufficiently large $j$, uniformly in the tests.
For $d_0=0.1291$, the calculation in the proof of \cite[Proposition~3.26]{WanWu} bounds the displayed semicircular quotient by a fixed constant strictly below $0.701400374$ on this range.
Taking the supremum over $k,U,V$ and then the upper limit in $j$ proves
\[
 \limsup_{j\to\infty}
 \left\|\frac{P_j-d_0\,\mathrm{id}}{1-d_0}\right\|_{\infty\to1}
 <0.701400374 .
\]
The range remains nonzero on invariant vectors by the regular diagonal construction of Lemma~\ref{lem:cb}, and \(1\) is in its kernel.
\end{proof}

\begin{theorem}\label{thm:signed}
For every $\varepsilon>0$ and every sufficiently large $n$ there
are connected $Q$-systems $A_-,A_+$ generating $\mathrm{Rep}(S_n)$
such that
\[
 \mathbf K^{\mathcal I_{S_n}(A_-)}=1,\qquad
 \frac{\pi}{2}-\varepsilon
 <\mathbf K^{\mathcal I_{S_n}(A_+)}<\frac{\pi}{2}.
\]
One may take $A_-=\mathrm{Fun}([n])$, of index $n$. In particular,
the supremum over generating connected $Q$-systems in
$\mathrm{Rep}(S_n)$ tends to $\pi/2$ as $n\to\infty$.
\end{theorem}

\begin{proof}
We first explain how to pass from a finite group $G$ with a connected
$G$-algebra $A$ to every sufficiently large symmetric group.
Embed $G$ by its left regular action on $|G|$ letters, fixing the
remaining letters of $[n]$, where $n\ge |G|+2$.
Let $A_+=\operatorname{Ind}_{G}^{S_n}A$ be the pointwise algebra of
functions $f:S_n\to A$ satisfying $f(xg)=g^{-1}f(x)$, with left
translation. Its fixed algebra is scalar. Its center contains
$\mathrm{Fun}(S_n/G)$. The action on the cosets is faithful because
the normal core of $G$ fixes every letter. A faithful representation
of a finite group generates its representation category. Indeed its
matrix coefficients and their conjugates separate points and generate
all functions on the group. Thus $A_+$ generates $\mathrm{Rep}(S_n)$.

Take an outer $S_n$-action $\alpha$ on the hyperfinite
$\mathrm{II}_1$ factor $\cQ$. Evaluation at the identity gives a
trace-preserving isomorphism
\[
 (\cQ\bar\otimes A_+)^{S_n}\cong (\cQ\bar\otimes A)^G=\cM.
\]
Its inverse sends $x$ to the function
$s\mapsto(\alpha_s\otimes\id)x$. Induction replaces the lower factor
$\cQ^G$ by $\cQ^{S_n}\subset\cQ^G$. Every original bimodule operator
remains bimodular on the same $L^2(\cM)$, with the same norm and
the same unitary test. By Lemma~\ref{lem:cb}, the test for the
restricted action of $G$ agrees with the matrix supremum.
Already Proposition~\ref{prop:model} therefore gives a two-eigenvalue
example with
\[
 \mathbf K^{\mathcal I_{S_n}(A_+)}
 >\frac{500000000}{350700187}>1.42571922 .
\]
Indeed, $(P_j-d_0\id)/(1-d_0)$ has eigenvalues $1$ and
$-d_0/(1-d_0)$ and norm one.

To approach the sharp bound we use the finite-dimensional operators
constructed in \cite[Lemma~3.35 and the proof of Theorem~3.27,
Steps~1 and~2]{WanWu}. We recall why these belong to the class
needed here. Fix $\eta>0$. There are a finite group $K$ and an
irreducible representation $\rho:K\to\U(M_d)$ such that, for
$m=|K|L$ and $L\to\infty$, one can take
\[
 G_L=S_m\times K,\quad A_L=\mathrm{Fun}(S_m,M_d),\quad
 ((p,k)f)(\sigma)=\rho(k)f(p^{-1}\sigma k)\rho(k)^*.
\]
Here $K$ permutes $K\times[L]$ by left translation.
The stabilizer of the identity is the diagonal copy of $K$, acting
irreducibly on the matrix block, so $A_L^{G_L}=\bC1$.
The cited construction gives self-adjoint equivariant contractions
$T_L$ on $L^2(A_L)$ satisfying
\begin{equation}\label{eq:ww-uniform}
 \|T_L\|_{2\to2}\longrightarrow 1,\qquad
 \sup_{q\ge1}\|\id_{M_q}\otimes T_L\|_{\infty\to1}
       \le 2/\pi+\eta.
\end{equation}
More explicitly, the independent coordinate matrices $X_i$ of
\cite[Lemma~3.35]{WanWu} are fixed by a Hilbert space contraction
$T$ with this uniform bound. The matching in \cite[(31)]{WanWu}
gives matrices $Y_i$ on $S_m$ permuted by $G_L$ and a conditional
average $C$ from the finite model to the coordinate model with
\[
 \frac1m\sum_i\|CY_i-X_i\|_2^2\longrightarrow0,\qquad
 \frac1m\sum_i\|Y_i\|_2^2\longrightarrow1 .
\]
The group average of $C^*TC$ is $T_L$. Conditional averaging and
its adjoint contract the operator norm at every matrix level, so
the bound on the unitary tests passes to $T_L$ by duality.
Averaging preserves the mean of the pairings on the $Y_i$. This mean
tends to one by Cauchy--Schwarz and $TX_i=X_i$, proving the norm
limit in \eqref{eq:ww-uniform}.

Choose $\eta$ small and then $L$ large so that
$\|T_L\|_{2\to2}/(2/\pi+\eta)>\pi/2-\varepsilon$.
Lemma~\ref{lem:cb} and induction with $G=G_L$ and $A=A_L$ give
the lower bound for every $n\ge |G_L|+2$. The strict upper bound is
\eqref{eq:fixed-index-cap} since the index is finite.

Finally, $A_-=\mathrm{Fun}([n])$ is connected and faithful.
Its inclusion is $\cQ^{S_n}\subset\cQ^{S_{n-1}}$, of index $n$.
The permutation representation splits into the constants and
the irreducible mean-zero representation. The constant function
$1$ and a listing of all $n$th roots of unity are unitaries in the
two respective summands. Lemma~\ref{lem:cb} gives constant one.
\end{proof}

\section{The GNS test for type III inclusions}\label{sec:gns}

For $x\in\cM$ let $\jp^0(x)=x\Omega_\varphi$. For a bounded
bimodule operator $T$ put
\[
 \|T\|_{\GNS:\infty\to1}
 =\sup_{u,v\in\U(\cM)}
   |\langle T\jp^0(u),\jp^0(v)\rangle|,
 \qquad \|T\|_{\GNS:2\to2}=\|T\|_{B(L^2(\cM))}.
\]
The second norm can be tested on $\jp^0(x)$ by density. In the
first, contractions give the same supremum as unitaries by applying
the Russo--Dye theorem in each variable \cite{RD}.

\begin{theorem}\label{thm:GNS}
Let $\cN\subset\cM$ be an irreducible expected inclusion of type III
factors. For every compatible faithful normal state and every bounded
$\cN$--$\cN$ bimodule operator $T$,
\[
 \|T\|_{\GNS:\infty\to1}=\|T\|_{\GNS:2\to2}.
\]
\end{theorem}

\begin{proof}
Write $F(x,y)=\langle T x\Omega_\varphi,y\Omega_\varphi\rangle$.
Every unitary gives a unit vector, hence the unitary test is at most
$\|T\|$. Suppose $T\ne0$ and fix $0<\alpha_0<\alpha_1<\|T\|$.
We construct two contractions whose pairing approaches $\alpha_0$
from below.

\smallskip\noindent\emph{Finding an expectation-bounded pair.}
Write $T=V|T|$, let $Q=\mathbf1_{(\alpha_1,\infty)}(|T|)$.
The algebra $\cM_1$ is a type III factor
because it is the commutant of the standard right $\cN$-action, and its corner at $e_{\cN}$ is $\cN e_{\cN}$.
Choose a nonzero
$\sigma$-finite subprojection of $Q$.
It is equivalent to $e_{\cN}$ in
$\cM_1$, so there is $W\in\cM_1$ with $W^*W=e_{\cN}$ and
$WW^*\le Q$.
As $e_{\cN}\Omega_\varphi=\Omega_\varphi$,
\[
 \langle TW\Omega_\varphi,VW\Omega_\varphi\rangle
 =\langle |T|W\Omega_\varphi,W\Omega_\varphi\rangle
 \ge\alpha_1 .
\]
Contractions of the form $a e_{\cN}$ approximate $W$ strongly.
Indeed, the Kaplansky density theorem gives contractions in $C^*(\cM,e_{\cN})$ tending strongly to $W$.
Approximate these in norm by words and multiply on the right by $e_{\cN}$.
The relation $e_{\cN}xe_{\cN}=\bE_{\cN}(x)e_{\cN}$ reduces each resulting polynomial to $a e_{\cN}$, and division by $1+o(1)$ restores contractivity.
Apply the same argument to $VW$.
Since $\|ae_{\cN}\|^2=\|\bE_{\cN}(a^*a)\|$,
we obtain $a,b\in\cM$ with
\[
 \bE_{\cN}(a^*a),\bE_{\cN}(b^*b)\le1,\qquad \operatorname{Re}F(a,b)>\alpha_0 .
\]

\smallskip\noindent\emph{Making the lower bound survive right multiplication.}
There is $w\in\cN$ with $e_{\cN} b^*Ta e_{\cN}=w e_{\cN}$.
For $v\in\cN$, the
identity $ve_{\cN}=e_{\cN}v$ gives
\[
 F(av,bv)=\psi(v^*w v).
\]
In particular $\operatorname{Re}\psi(w)>\alpha_0$, so
$p=\mathbf1_{(\alpha_0,\infty)}(\operatorname{Re}w)$ is nonzero.
Choose an isometry $v\in\cN$ with $vv^*=p$.
Replacing $a,b$ by
$av,bv$ preserves the two expectation bounds and replaces $w$ by $v^*wv$, whose real part is at least $\alpha_0 1$.
Thus
\begin{equation}\label{eq:right-translate}
 \operatorname{Re}F(au,bu)\ge\alpha_0\qquad(u\in\U(\cN)).
\end{equation}

\smallskip\noindent\emph{Turning the pair into contractions.}
Apply the weak relative Dixmier theorem \cite{Marrakchi} to $a^*a+i b^*b$.
Its $\cN$-unitary convex orbit has an ultraweak
limit in $\cN'\cap\cM=\bC1$.
Taking real and imaginary parts, the same finite convex averages of $a^*a$ and $b^*b$ approach
$\beta_a 1$ and $\beta_b1$.
Positivity, normality of $\bE_{\cN}$, and
$\bE_{\cN}(a^*a),\bE_{\cN}(b^*b)\le1$ give $0\le\beta_a,\beta_b\le1$.
Acting on $\Omega_\varphi$ gives joint weak convergence in the direct sum of two Hilbert spaces.
The weak and norm closures of a convex set coincide there. We may therefore choose finite averages
\[
 K_a=\sum_j\gamma_j u_j^*a^*a u_j,\qquad
 K_b=\sum_j\gamma_j u_j^*b^*b u_j,\qquad
 \gamma_j\ge0,\quad\sum_j\gamma_j=1,
\]
such that both $\|(K_a-\beta_a)\Omega_\varphi\|_2$ and
$\|(K_b-\beta_b)\Omega_\varphi\|_2$ tend to zero.

For each finite average choose isometries $v_j\in\cN$ with
$v_j^*v_l=\delta_{jl}1$. Form
\[
 A=\sum_j\sqrt{\gamma_j}\,v_j a u_j,\qquad
 B=\sum_j\sqrt{\gamma_j}\,v_j b u_j .
\]
Orthogonality gives $A^*A=K_a$ and $B^*B=K_b$. Because $T$ commutes
with every left $v_j$, the cross terms also vanish in $F(A,B)$,
giving $\operatorname{Re}F(A,B)\ge\alpha_0$ by
\eqref{eq:right-translate}. The contraction
$A'=A(1\vee K_a)^{-1/2}$ satisfies
\[
 \|(A'-A)\Omega_\varphi\|_2^2
 =\varphi\big((\sqrt{K_a}-1)_+^2\big)
 \le\|(K_a-\beta_a)\Omega_\varphi\|_2^2.
\]
This follows from $(\sqrt t-1)_+\le |t-\beta_a|$ for $t\ge0$.
The same calculation applies to $B'=B(1\vee K_b)^{-1/2}$.
The
vectors $A\Omega_\varphi,B\Omega_\varphi$ are uniformly bounded,
since $\|K_a\|\le\|a\|^2$ and $\|K_b\|\le\|b\|^2$. Hence
$F(A',B')-F(A,B)\to0$. The contraction test is at least
$\alpha_0$.
Letting $\alpha_0$ increase to $\|T\|$ proves the claim.
\end{proof}

\begin{proposition}
Under the hypotheses of Theorem~\ref{thm:GNS}, both GNS norms equal
the supremum of $\displaystyle \left|\sum_j\langle T\jp^0(x_j),\jp^0(y_j)\rangle\right|$
over finite lists in $\cM$ satisfying the four row and column bounds
\begin{equation}\label{eq:constraints}
 \sum_jx_j^*x_j,\qquad\sum_jx_jx_j^*,\qquad
 \sum_jy_j^*y_j,\qquad\sum_jy_jy_j^*\ \le1.
\end{equation}
\end{proposition}
\begin{proof}
For every admissible list,
$\displaystyle \sum_j\|x_j\Omega_\varphi\|_2^2 =\varphi(\sum_j x_j^*x_j)\le1$, and the same holds for the $y_j$.
The Cauchy--Schwarz inequality in the Hilbert direct sum bounds the list pairing by $\|T\|$.
Every pair of unitaries is an admissible one-term list.
Theorem~\ref{thm:GNS} supplies the reverse bound.
\end{proof}

\begin{remark}
For positive $T$, the Cauchy--Schwarz inequality for the form of $T$ permits a single test unitary on the diagonal.
Modular conjugation transfers the GNS result to the right embedding $x\mapsto\Omega_\varphi x$.
At finite index, Popa's norm relative Dixmier theorem \cite{PopaDixmier} gives simultaneous averages with
$K_a,K_b\le(1+\varepsilon)1$.
Dividing $A,B$ by $\sqrt{1+\varepsilon}$ then works in every compatible state.
\end{remark}

\begin{remark}
Irreducibility is essential. In
$\cN_0\otimes1\subset\cN_0\bar\otimes M_n(\bC)$ take the
product state $\psi\otimes\tr_n$ and $p=1\otimes e_{11}$.
The bimodule projection $T\xi=p\xi p$ has norm one. Every unitary
$u$ satisfies $\|Tu\Omega_\varphi\|_2^2\le
\|u\Omega_\varphi p\|_2^2=1/n$, with equality at $u=1$.
Thus its unitary test is $1/n$. For the class of irreducible expected
type III inclusions, the supremum of the ratios
$\|T\|/\|T\|_{\GNS:\infty\to1}$ is exactly one.
\end{remark}

\section{The symmetric KMS test for type III inclusions}

The symmetric embedding is
\[
 \jp^{1/2}(x)=h_\varphi^{1/4}x h_\varphi^{1/4}
             =\Delta_\varphi^{1/4}x\Omega_\varphi\in L^2(\cM).
\]
We have that  $\|\jp^{1/2}(x)\|_2\le\|x\|$ by H\"{o}lder's inequality.
We write $\|T\|_{\infty\to1}$ for the supremum of
$|\langle T\jp^{1/2}(u),\jp^{1/2}(v)\rangle|$ over
$u,v\in\U(\cM)$, and $\|T\|_{\KMS,RC}$ for the supremum of
\[
 \left|\sum_j\langle T\jp^{1/2}(x_j),\jp^{1/2}(y_j)\rangle\right|
\]
over the finite lists in \eqref{eq:constraints}. Both tests depend on
$\varphi$. The range of the symmetric embedding is dense in
$L^2(\cM)$, so $\|T\|_{\KMS:2\to2}=\|T\|$. For an individual
inclusion we use the fixed-state constant
\begin{equation}\label{eq:kms-constant}
 \mathbf K_{\KMS}^{\cN\subset\cM}(\varphi)
   =\sup_{0\ne T\in\operatorname{End}_{\cN-\cN}(L^2(\cM))}
           \frac{\|T\|}{\|T\|_{\infty\to1}} .
\end{equation}
The positive constant $\mathbf K_{\KMS,+}^{\cN \subset \cM}$ restricts the same supremum to $T\ge0$.
The denominator is positive for $T\ne0$ by density, linearity and the Russo--Dye theorem.
When the bound holds uniformly we say so explicitly.

\begin{proposition}\label{prop:generalSym}
For every faithful normal state and bounded $T$ on $L^2(\cM)$,
put $W_\varphi=2\Delta_\varphi^{1/2}(1+\Delta_\varphi)^{-1}$.
Then
\[
 \|T\|_{\infty\to1}\le\|T\|_{\KMS,RC}
 \le\min\{2\|T\|_{\infty\to1},\,
       \|W_\varphi^{1/2}T W_\varphi^{1/2}\|\}\le\|T\|.
\]
\end{proposition}
\begin{proof}
The first inequality follows from one-term unitary lists. To prove
the modular estimate, observe that $x\Omega_\varphi$ belongs to
the domain of $\Delta_\varphi^{1/2}$. Tomita's identity and
functional calculus give
\begin{align*}
 \|W_\varphi^{-1/2}\jp^{1/2}(x)\|_2^2
 &=\tfrac12\bigl(\|x\Omega_\varphi\|_2^2+
               \|\Delta_\varphi^{1/2}x\Omega_\varphi\|_2^2\bigr)\\
 &=\tfrac12\bigl(\varphi(x^*x)+\varphi(xx^*)\bigr).
\end{align*}
After summation the right side is at most one for either admissible list.
Insert the two half powers of $W_\varphi$ and apply
the Cauchy--Schwarz inequality in the direct sum.
The scalar inequality $2\sqrt t\le1+t$ gives $0\le W_\varphi\le1$.

For the factor two, use the bounded bilinear form
$B(x,z)=\langle T\jp^{1/2}(x),\jp^{1/2}(z^*)\rangle$. Its norm on
the product of the two operator unit balls equals
$\|T\|_{\infty\to1}$. Haagerup's four-state inequality
\cite[Theorem~1.1]{HaagerupG} gives states $f_1,f_2,g_1,g_2$ with
\[
 |B(x,z)|\le\|B\|
  \big(f_1(x^*x)+f_2(xx^*)\big)^{1/2}
  \big(g_1(z^*z)+g_2(zz^*)\big)^{1/2}.
\]
Set $z=y_j^*$ and sum over $j$. Each sum of squared factors is at most two by \eqref{eq:constraints}.
The Cauchy--Schwarz inequality gives $\|T\|_{\KMS,RC}\le2\|B\|$.
\end{proof}

\begin{theorem}\label{thm:same_lambda}
Let $\cN\subset\cM$ be irreducible and of finite index, with separable
preduals, and suppose both factors have type $\mathrm{III}_\lambda$ for
the same $0<\lambda\leq1$. Put $\delta^2=[\cM:\cN]$ and take
$C(\delta)$ from \eqref{eq:fixed-index-cap}. For every faithful compatible state
$\varphi=\psi\circ\bE_{\cN}$ and every bounded $\cN$--$\cN$ bimodule
operator $T$ on $L^2(\cM)$,
\[
 \|T\|_{\infty\to1}\leq\|T\|=\|T\|_{\KMS,RC}
 \leq C_T\|T\|_{\infty\to1},\qquad
 C_T=\begin{cases}9\pi^2/64&T\geq0,\\ C(\delta)&\text{otherwise}.\end{cases}
\]
\end{theorem}

\begin{proof}
Write $\displaystyle \beta_\rho= \sup_{u,v \in\mathcal U(\cM)}|\langle Tj_\rho(u),j_\rho(v)\rangle|$ and $\displaystyle R_\rho=\sup  \left|\sum_j\langle Tj_\rho(x_j),j_\rho(y_j)\rangle\right|$ for the symmetric unitary and list tests
at a normal state $\rho$, allowing a nonfaithful state by using
$j_\rho(x)=h_\rho^{1/4}xh_\rho^{1/4}$. We use two state-transfer facts.
Conjugating a compatible state by $u\in\U(\cN)$ preserves both tests,
since $j_{\rho\circ\mathrm{Ad}(u^*)}(uxu^*)=uj_\rho(x)u^*$ and
$T$ is bimodular. Also, $\rho_n\to\rho$ in predual norm implies
$j_{\rho_n}(x)\to j_\rho(x)$ in $L^2$ for each fixed $x$: the quarter
powers converge in $L^4$ by the noncommutative Mazur map
\cite{Ricard}, and one applies H\"older's inequality to the difference
of the two products. Thus both suprema are lower semicontinuous.
If a model state belongs to the closed unitary orbit of $\psi$ on $\cN$,
the lower estimates at its lift through $\bE_{\cN}$ hold at $\varphi$.

\smallskip
\noindent\emph{The semifinite model.}
The common continuous decomposition for $\lambda=1$, respectively
the common discrete decomposition for $0<\lambda<1$, gives
\[
 \cN=\cP\rtimes_\theta G\ \subset\ \cQ\rtimes_\theta G=\cM,
 \qquad G=\bR\ \text{or}\ \bZ .
\]
Here $\cP\subset \cQ$ are semifinite $\mathrm{II}_\infty$ factors,
$\tau$ is a trace on $\cQ$ restricting semifinitely to $\cP$, and
the expectation $E_0:\cQ\to \cP$ preserves $\tau$.
The action scales $\tau$ by $e^{-s}$ or $\lambda^n$ with a choice of orientation.
For the discrete case the existence of the common decomposition uses irreducibility and equality of the periodic subtypes \cite[\S4, Cases 1 and 2]{Hiai}.
For the continuous case the centralizer relative commutant theorem gives $\cP'\cap\cM=\bC1$
\cite[Theorem~6.7]{AHHM}.
The two-box identity for these decompositions,
\[
 \cN'\cap\cM_1=(\cP'\cap \cQ_1)^\theta,\qquad \cQ_1=\langle \cQ,e_{\cP}\rangle,
\]
is \cite[Proposition~2.13]{Masuda}.
It identifies $T$ with a norm- and
positivity-preserving copy $S$ on $L^2(\cQ,\tau)$, bimodular over $\cP$ and equivariant for the trace-scaled implementation of $\theta$.
In the regular realization $L^2(G,L^2(\cQ,\tau))$ it acts fiberwise by this fixed $S$.
Indeed $\cQ$ acts on the left in fiber $s$ by
$\theta_{-s}$, $\cQ$ acts on the right by ordinary multiplication,
and $e_{\cN}$ acts in each fiber by $e_{\cP}$.
The resulting representation
of $\cQ_1$ is twisted by $\theta_{-s}$ in that fiber.

For a nonzero finite projection $p\in \cP$, use $\tau_p=\tau/\tau(p)$ on $p\cQ p$.
The corner restriction $S_p$ has $\|S_p\|=\|S\|$.
Indeed every nonzero upper spectral projection of $|S|$ commutes with both actions of $\cP$ and remains nonzero on the corner.
Otherwise the independent left and right translates of $p$, each with join $1$, would annihilate that spectral subspace.
The same argument works inside a reducing $\cP$--$\cP$ subcorrespondence.

We prove that each such corner has the tracial estimates
\begin{equation}\label{eq:FBGIbalancedCorner}
 R_{\tau_p}(S_p)=\|S\|,\qquad
 \beta_{\tau_p}(S_p)\geq C_T^{-1}\|S\|.
\end{equation}
The embeddings at $\tau_p$ are the ordinary tracial ones.

We first record a bound on the operator norm of the corner map,
valid in both decompositions. The case $S=0$ is immediate, so we
normalize $\|S\|=1$. Since the
expectation restricts to $E_0$ on $\cQ$, the finite-index
Pimsner--Popa inequality gives $E_0(b)\ge\delta^{-2} b$ for
$b\in\cQ_+$. For $x\in p\cQ p$, set $y=S_px\in L^2(p\cQ p)$.
For $z\in p\cP p$ bimodularity gives
\[
 \|yz\|_2=\|S_p(xz)\|_2\le\|xz\|_2.
\]
Testing by all such $z$ gives $E_0(y^*y)\le E_0(x^*x)$ in
$L^1(p\cP p)$. Applying the Pimsner--Popa inequality to the bounded
truncations of $y^*y$ yields
$y^*y\le\delta^2 E_0(x^*x)\le\delta^2\|x\|^2 p$.
Thus $\|S_p\|_{\infty\to\infty}\le\delta$.
For $\lambda=1$ the corner inclusion is irreducible, so
\cite[Lemma~2.1 and Theorems~3.1 and 3.15]{WanWu} give
\eqref{eq:FBGIbalancedCorner} directly.

For $0<\lambda<1$ a separate argument is required because
$\cA=\cP'\cap \cQ$ can be nontrivial.
Finite index makes $\cA$ finite dimensional.
Its $\theta$-fixed points are scalar by irreducibility of the crossed product inclusion.
Thus $\theta$ permutes the simple summands transitively.
An automorphism returning to a matrix summand fixes a nonscalar matrix if its size exceeds one, since it is inner.
Propagating that matrix around the cycle would give a nonscalar fixed point.
Hence $\cA=\bC^d$, cyclically permuted by $\theta$.
Its trace in every corner is uniform: for $a\in \cA_+$, $x\mapsto\tau(xa)$ is a trace on $\cP$ dominated by $\|a\|\tau|_{\cP}$.
It is a multiple of $\tau|_{\cP}$, and the resulting
state on $\cA$ is $\theta$-invariant.

Put $p\cA=(p\cP p)'\cap p\cQ p$, using fullness of $p$ in $\cP$.
Choose a
nonzero $r\le p$ in $\cP$ so small that $\displaystyle \tau(r)\sum_{j=0}^{d-1}
\lambda^j\le\tau(p)$.
Choose $v_j\in \cP$ with initial projections $\theta^j(r)$ and mutually orthogonal final projections below $p$.
The map
\[
 Bx=\frac1{\sqrt d}\sum_{j=0}^{d-1}
 \left(\frac{\tau(p)}{\lambda^j\tau(r)}\right)^{1/2}
 v_j\theta^j(x)v_j^*
\]
is an isometry of the normalized Hilbert corners and intertwines $S_r$
with $S_p$, as well as their adjoints. If $\|x\|_{2,\tau_r}=1$, then
\[
 E_{p\cA}((Bx)^*Bx)=E_{p\cA}(Bx(Bx)^*)=p .
\]
To see this, pair with $pa$, $a\in \cA$. Orthogonality of the blocks and trace scaling reduce the first expression to the pairing of $x^*x$
with $\displaystyle d^{-1}\sum_jr\theta^{-j}(a)=r\tau_p(pa)$, and the second to
the analogous pairing with $xx^*$. The same block computation shows
$E_{p\cA}(Bx)=0$ whenever $E_{r\cA}(x)=0$.

Apply $B$ to a near-norming bounded unit Hilbert pair in the $r$-corner.
Its four squares now have expectation
$p$ onto $p\cA$.
Simultaneous convex averaging of the two left squares
over $\U(p\cP p)$ and, independently, of the two right squares makes the four averages arbitrarily close to $p$ in $L^2(p\cQ p)$.
Indeed the projection onto invariant vectors of conjugation is $E_{p\cA}$ and lies
in the closed convex hull of each orbit, also for a direct sum of two actions.
If $\mu,\nu$ are the finite averaging measures, replace
each vector $z$ of the pair by the list
$(\sqrt{\mu(u)\nu(v)}\,uzv)_{u,v}$.
Its total pairing is preserved.
To impose the exact constraints, for each list $(b_i)$ set
$\displaystyle H=\sum_i b_ib_i^*$, $\displaystyle K=\sum_i b_i^*b_i$ and use
$(p\vee H)^{-1/2}b_i(p\vee K)^{-1/2}$ in $p\cQ p$.
Both sums are then bounded by $p$ and the change in the Hilbert direct-sum norm is at most
$\|(\sqrt H-p)_+\|_2+\|(\sqrt K-p)_+\|_2$, which tends to zero.
This proves the list equality in \eqref{eq:FBGIbalancedCorner}.

For the unitary estimate, the trivial $\cP$--$\cP$ summands form
$L^2(\cP\cA)=L^2(\cP)\otimes L^2(\cA)$ and reduce $S$: in each finite corner
the central vectors are precisely $p\cA$, and both $S_p,S_p^*$ preserve
them.
On this space $S=1\otimes s$, by bimodularity and trace
factorization for some $s$ on $L^2(\cA)$.
Equivariance makes $s$ commute with the cycle
permutation on $\cA$.
Its Fourier basis consists of unitaries in $\cA$.
If this summand gives the norm, a corner Fourier unitary gives
$\beta_{\tau_p}(S_p)=1$.
Otherwise choose bounded normalized $x,y$ in the $r$-corner orthogonal to $r\cP\cA r$, with
$\|S_rx-y\|_2,\|S_r^*y-x\|_2<\varepsilon$. For $S\geq0$ take $y=x$.
These choices follow by bounded approximation of near-maximal singular
pairs in the reducing subspace, followed by projection away from $L^2(r\cP\cA r)$.
Apply $B$ and keep the names $x,y$.
They are $p\cA$-centered and have
both $p\cA$-valued squares equal to $p$.
Their residuals are also
$p\cA$-centered since $S_p$ preserves the orthogonal complement of $p\cA$.

Here are the rounding details for this possibly reducible corner.
Put $\cP_p=p\cP p$, $\cQ_p=p\cQ p$.
In the ultrapower $\cQ_p^\omega$ with a free ultrafilter $\omega$ on $\mathbb N$, the commutant
$(\cP_p^\omega)'\cap \cQ_p^\omega=p\cA$, since
$\displaystyle \|z-E_{p\cA} z\|_2\le\sup_{u\in\U(\cP_p)}\|[z,u]\|_2$ and $p\cA$ is finite
dimensional.
The diffuse factor $\cP_p$ has no corner intertwining into $p\cA$.
Popa's relative freeness theorem \cite[Theorem~0.1(a)]{PopaFree14} supplies a Haar unitary $w\in \cP_p^\omega$
whose generated algebra, together with $p\cA$, is free over $p\cA$ from the separable algebra generated by $p\cA,x,y$ and bounded $p\cA$-centered approximants of their residuals.
In particular, its distinct conjugate copies $w^j(\,\cdot\,)w^{-j}$ are free over $p\cA$.
For each even $n$ set
\[
 X_n=n^{-1/2}\sum_{j=1}^n \epsilon_j w^jxw^{-j},\qquad
 Y_n=n^{-1/2}\sum_{j=1}^n \epsilon_j w^jyw^{-j},
 \quad \epsilon_j=1\ (j\ {\rm odd}),\quad \epsilon_j=i\ (j\ {\rm even}).
\]
The scalar marginals converge in moments to normalized circular laws.
In the amalgamated cumulant formula \cite{SpeicherAmalg}, cumulants of order $k>2$ are $O(n^{1-k/2})$, like-starred second cumulants vanish by $\displaystyle \sum_j\epsilon_j^2=0$, and both opposite-starred covariance maps send $p$ to $p$.
Evaluating nested noncrossing pairings therefore gives exactly the scalar circular moments.
Freeness makes the
centered conjugate residuals orthogonal, so the two singular-pair
errors remain at most $\varepsilon$.
Here $S_p$ extends by compression
of its Hilbert ultrapower to $L^2(\cQ_p^\omega)$.
This preserves bimodularity
and positivity and cannot increase the unitary test, since unitaries lift to unitary sequences.
Clipping singular values at $2$ costs
$o(1)$ in $L^2$ by moment convergence and the bounded fourth
moments.
A second tracial ultrapower consequently gives $X,Y$ with
quarter-circle singular-value law
$d\nu(t)=\pi^{-1}\sqrt{4-t^2}\,dt$ on $[0,2]$ and the same two errors.
Denote the resulting compression by $\widetilde S$.

Write $X=U|X|$, $F_X=X/2$, $G_X=U(1-|X|^2/4)^{1/2}$, and define
$F_Y,G_Y$ in the same way. The polar factors are unitaries since
$\nu$ has no atom at zero.
Thus $F_X\pm iG_X,F_Y\pm iG_Y$ are unitaries.
Subtracting the opposite-sign pairings isolates twice $i$ times
$\langle\widetilde S G_X,F_Y\rangle+
\langle\widetilde S F_X,G_Y\rangle$. The latter equals
$\displaystyle \int t\sqrt{1-t^2/4}\,d\nu(t)+O(\varepsilon)=2/\pi+O(\varepsilon)$.
For $S\geq0$ take $X=Y$ and apply the Cauchy--Schwarz inequality for the positive
form to $U,X$.
It gives $\displaystyle \langle\widetilde S U,U\rangle\geq
|\langle\widetilde S X,U\rangle|^2/\langle\widetilde SX,X\rangle
\geq(\int t\,d\nu(t))^2-O(\varepsilon) =64/(9\pi^2)-O(\varepsilon)$.

To obtain the strict bound in \eqref{eq:fixed-index-cap}, we detail
the last step of \cite[Theorem~3.15]{WanWu} for this possibly
reducible corner. The bound $\|S_p\|_{\infty\to\infty}\le\delta$
passes to both tracial ultrapowers by bounded representatives.
Let $\tau_\omega$ denote the final trace and put
\[
 h_X=|X|/2,\quad k_X=(1-h_X^2)^{1/2},\quad
 U_\pm=U(h_X\pm i k_X).
\]
Define $h_Y,k_Y,V_\pm$ analogously, with $Y=V|Y|$. Write
\[
 Z_\pm=\mp i V_\mp^*\widetilde S(U_\pm),\qquad
 d_\pm=\|Z_\pm\|_1-\operatorname{Re}\tau_\omega(Z_\pm).
\]
The preceding mixed pairings give
$\operatorname{Re}\tau_\omega(Z_++Z_-)=4/\pi+O(\varepsilon)$.
Since $\|Z_\pm\|\le\delta$ and $\|Z_\pm\|_1\le\beta_{\tau_p}(S_p)$,
polar decomposition gives
\[
 \|Z_\pm-|Z_\pm|\|_2^2\le2\delta d_\pm,\qquad
 d_++d_-\le 2\beta_{\tau_p}(S_p)-4/\pi+O(\varepsilon).
\]
Indeed, for $Z=W|Z|$ with unitary polar extension, use
$|Z|^2\le\delta |Z|$ in
$\tau_\omega((W-1)^*(W-1)|Z|^2)$.
The identity
\[
 V^*\widetilde S(F_X)=
 \tfrac12\big((k_Y+i h_Y)Z_++(k_Y-i h_Y)Z_-\big)
\]
has left side within $\varepsilon/2$ of $h_Y$ in $L^2$.
Replacing each $Z_\pm$ on the right by its modulus costs at most
$\sqrt{\delta(d_++d_-)}$ in $L^2$. After taking the conditional
expectation onto $W^*(h_Y)$ and the real part, the modified right
side lies between $0$ and $\delta k_Y$. Hence
\[
 \|(h_Y-\delta k_Y)_+\|_2\le
 \varepsilon/2+\sqrt{\delta(d_++d_-)} .
\]
Letting $\varepsilon\downarrow0$ and using the quarter-circle law gives
\[
 \beta_{\tau_p}(S_p)\ge\frac2\pi+
 \frac{1}{2\delta}\int_0^2
 \left(\frac{r}{2}-\delta\sqrt{1-\frac{r^2}{4}}\right)_+^2\,d\nu(r)
 \ge C(\delta)^{-1}.
\]
The last scalar estimate is \cite[(14)--(15)]{WanWu}. Together with
the positive estimate this proves \eqref{eq:FBGIbalancedCorner}.

\smallskip
\noindent\emph{Transfer from corners in the discrete case.}
Let $F_N,F_M$ be the degree-zero expectations onto $\cP,\cQ$.
The closed inner orbit of any normal state on $\cN$ contains a state
$\psi_a=\tau(aF_N(\,\cdot\,))$ with $a\in \cP_+$, $\tau(a)=1$.
We give the construction to account for arbitrary faithful states.
For the periodic weight $\mu=\tau|_{\cP} F_N$ form the compact modular
crossed product $C_{\rm d}=\cN\rtimes_{\sigma^\mu}
(\bR/t_0\bZ)$, $t_0=-2\pi/\log\lambda$.
If $k_\psi$ denotes the density
of the dual weight for the canonical trace, its tail distribution
$f_\psi(t)$ determines the closed orbit and satisfies
$f_\psi(\lambda t)=\lambda^{-1}f_\psi(t)$
\cite[Lemma~5.1 and Theorem~5.5]{HS}. For the dual density $h$ of
$\mu$, $h^{it}$ is the implementing representation of the compact
group, so its spectral projections for $\lambda^\bZ$ sum to $1$.
The projection $q=1_{\{1\}}(h)$ has $qC_{\rm d}q=\cP q$: compression
averages a coefficient to its $\sigma^\mu$-fixed part. The core trace
on $\cP q$ is $\tau|_{\cP}$, as follows by evaluating the dual weight of
$\mu$ there.
Choose $a$ in a diffuse abelian subalgebra of a finite
corner of $\cP$ with its nonzero spectral distribution equal to that of
$k_\psi$ on $(\lambda,1]$. Such a finite corner exists by semifiniteness
and the finiteness of this band measure. Its trace is chosen to be the total band mass. The dual density of $\psi_a$ is $ah$ because
$a$ belongs to the centralizer of $\mu$.
Its band $(\lambda,1]$ is $aq$ on its support.
By scaling, all band distributions agree, and
hence so do the closed orbits and norms of the two functionals.
In particular $\tau(a)=1$.

For a finite step density $\displaystyle a=\sum_i c_i p_i$, its lift is the weighted sum, with weights $c_i\tau(p_i)$, of the states
$\rho_i(z)=\tau(p_iF_M(z)p_i)/\tau(p_i)$.
The degree-zero vector $p_i/\sqrt{\tau(p_i)}$ represents this state in the standard form.
For $x\in p_i\cQ p_i$ it commutes with $x$.
Hence the corresponding symmetric test for $T$ is the corner tracial test for $S_{p_i}$.
The densities of these states have orthogonal supports and $T$ preserves their two-sided Hilbert corners.
Thus block diagonal entries give the weighted sum of the corner pairings.
Rotate phases to align the pairings, combine the corner lists after zero padding, and extend a sum of corner unitaries by $\displaystyle 1-\sum_i p_i$.
This transfers both lower bounds from \eqref{eq:FBGIbalancedCorner} to the step state.
Approximate $a$ in $L^1(\cP,\tau)$ by normalized finite step densities.
Uniform continuity of both tests, proved next, transfers the bounds to $\psi_a\circ\bE_{\cN}$.
The state-transfer fact at the beginning of the proof then gives them at $\varphi$.

For clarity, the uniform estimate holds for any two normal states $\rho,\sigma$ and any list $(x_i)$ with both square sums at most $1$.
Put $a_0=h_\rho^{1/4}-h_\sigma^{1/4}$.
H\"older's inequality and the fact that $Y\mapsto\sum x_iYx_i^*$ is contractive on $L^2$ when both square sums are contractions give
\[
 \sum_i\|a_0x_i h_\rho^{1/4}\|_2^2
 \leq\|a_0\|_4^2\|h_\rho^{1/4}\|_4^2 .
\]
Indeed, apply H\"older inequality to
$\operatorname{Tr}(a_0^*a_0\sum x_i h_\rho^{1/2}x_i^*)$.
On Haagerup $L^2$-space the asserted contraction also follows by writing the map as $\displaystyle \sum L(x_i)R(x_i^*)$ and applying row--column Cauchy--Schwarz inequality to the two commuting actions.
The analogous estimate for $(h_\sigma^{1/4}x_i a_0)$ follows by taking adjoints.
Thus the list-vector difference is at most $2\|a_0\|_4\to0$ in predual-norm approximation \cite{Ricard}.
Both test suprema are in fact continuous, uniformly for fixed $\|T\|$.

\smallskip
\noindent\emph{Transfer from corners in the continuous case.}
Fix $p$ as above. Take unit vectors $f_n\in L^2(\bR)$ supported in
shrinking intervals around zero, and let
$\xi_n(s)=f_n(s)p/\sqrt{\tau(p)}$ in the standard copy of $L^2(\cN)$.
Its left vector state $\rho_n$ is compatible, since the Jones
projection compresses $z\in\cM$ to $\bE_{\cN}(z)$ there.
For
$x,y\in p\cQ p$ the fiber action and continuity give
\[
 \|x\xi_n-\xi_nx\|_2\longrightarrow0,\qquad
 \langle T(x\xi_n),y\xi_n\rangle
  \longrightarrow \langle S_px,y\rangle_{\tau_p}.
\]
Indeed $\theta_{-s}(x)p\to xp$ in $L^2(\cQ,\tau)$.
The same
calculation extends corner unitaries by $1-p$.
Writing $\xi_n=\rho_n^{1/2}w_n$ in its left polar decomposition
gives $w_n\in\cN$ a partial isometry and does not change the displayed
pairing when $\xi_n$ is replaced by $\rho_n^{1/2}$, by right
$\cN$-modularity and the support identity. For a fixed extended
unitary $v$, the vector states of $v\xi_n$ and $\xi_nv$ have
distance at most $2\|v\xi_n-\xi_nv\|_2$, so the
Powers--St{\o}rmer standard-form inequality gives
$\|v\rho_n^{1/2}-\rho_n^{1/2}v\|_2\to0$.
The statement extends to all fixed corner entries by linear
combinations of corner unitaries, using also $2p-1$.
Connes--St{\o}rmer transitivity on $\cN$ \cite{CS} gives states $\widetilde\varphi_n$ obtained from $\varphi$ by $\cN$-unitary
conjugations with $\|\widetilde\varphi_n-\rho_n\|\to0$ on $\cM$.
Use compatibility and density of faithful states. Their standard
vectors are close in $L^2$. For any fixed test entry $x$,
\[
 \|j_{\widetilde\varphi_n}(x)-x h_{\widetilde\varphi_n}^{1/2}\|_2
 \leq\|h_{\widetilde\varphi_n}^{1/2}x-    xh_{\widetilde\varphi_n}^{1/2}\|_2\to0,
\]
by $|t^{1/4}-1|\leq|t^{1/2}-1|$ and Tomita's identity.
The corner pairings therefore are limits of symmetric pairings for states conjugate to $\varphi$. This proves the required lower bounds.
Proposition~\ref{prop:generalSym} gives the upper bounds.
\end{proof}

\begin{theorem}\label{thm:III1-infinite-index}
There is a fixed irreducible expected inclusion $\cN \subset \cM$ of
$\mathrm{III}_1$ factors with separable predual and infinite index
with the following property. For every $\varepsilon>0$ there is a
positive $\cN$--$\cN$ bimodule projection $T$ on $L^2(\cM)$ such that, for
every faithful compatible state $\varphi$,
\[
 \|T\|=1,\qquad
 \|T\|_{\infty\to 1}\leq \|T\|_{\KMS, RC}<\varepsilon.
\]
\end{theorem}

\begin{proof}
We first construct the inclusion and fix a reference state.
For $0<t<1$ let $(\cP_t,\psi_t)$ be the infinite tensor product of copies of $M_2(\mathbb C)$ with density $(1+t)^{-1}\operatorname{diag}(1,t)$.
Fix $t_1,t_2$ with $\log t_1/\log t_2$ irrational, choose a diffuse tracial $\mathrm{II}_1$ factor $(\cQ,\tau)$ with separable predual, and set
\[
 (\cN,\psi)=(\cP_{t_1},\psi_{t_1})\bar\otimes
          (\cP_{t_2},\psi_{t_2})\bar\otimes(\cQ, \tau).
\]
The centralizer $(\cP_t)_{\psi_t}$ has trivial relative commutant in $\cP_t$.
Indeed, it contains the product diagonal algebra, which is maximal abelian by taking the finite-stage conditional expectations.
It also contains the unitaries permuting finitely many tensor coordinates.
A diagonal function commuting with these unitaries is constant by the Hewitt--Savage zero--one law for independent identically distributed coordinates.
Taking tensor products gives $(\cN_\psi)'\cap \cN=\mathbb C$.
The spectrum of $\Delta_\psi$ contains $t_1^{\mathbb Z}t_2^{\mathbb Z}$, as seen on finite products of matrix units.
This group is dense in $\mathbb R_{>0}$.
Connes's formula for a state with factorial centralizer
therefore gives $S(\cN)=[0,\infty)$, so $\cN$ is type $\mathrm{III}_1$ \cite[Corollary~3.2.7(a)]{ConnesType}.

On $\cA=B(\ell^2(\mathbb N_0))$ let $\omega$ have diagonal density $d_j=(1-e^{-1})e^{-j}$, $j\ge0$ where $e$ is the Euler number.
Form the reduced free product $(\cM,\varphi_0)=(\cN,\psi)*(\cA,\omega)$.
Its faithful normal expectation $\bE_{\cN}:\cM\to \cN$ satisfies $\varphi_0=\psi \bE_{\cN}$.
The reduced-word decomposition is
\[
 L^2(\cM)\ominus L^2(\cN)
   \simeq L^2(\cN)\otimes\mathcal K\otimes L^2(\cN),
\]
where $\mathcal K$ consists of reduced words beginning and ending in $L^2(A)\ominus\mathbb C\Omega_\omega$.
The two outer factors record the optional first and last $\cN$-letters.
The standard left and right $\cN$-actions are on these outer factors. On each reduced-word space the modular operator is the tensor product of the modular operators of its letters.
These identifications follow by applying the Tomita operator to centered analytic words and reversing their order
\cite[\S1]{DykemaFP}.

If $u\in \cQ$ is a Haar unitary, conjugation by $u^n$ tends weakly to zero on this complement: on elementary tensors the matrix coefficient on the first leg tends to zero and that on the last leg stays bounded.
Thus the complement has no $\cQ$-central vector.
For $x\in \cQ'\cap \cM$, the vector $x\Omega_{\varphi_0}$ is $\cQ$-central because $\cQ\subset \cM_{\varphi_0}$.
It follows that $x\Omega_{\varphi_0}$ belongs to $L^2(\cN)$, so $x=\bE_{\cN}(x)$.
This proves $(\cN_\psi)'\cap \cM\subset (\cN_\psi)'\cap \cN=\mathbb C$ and hence $\cN'\cap \cM=\mathbb C$.
It also shows that $\cM$ and $\cM_{\varphi_0}$ are factors.
Since $\Delta_{\varphi_0}$ restricts to $\Delta_\psi$ on $L^2(\cN)$, the same modular-spectrum criterion gives type
$\mathrm{III}_1$ for $\cM$.
The constructions preserve separability of the predual.

Consider the reducing subspace with exactly one $\cA$-letter,
\[
 \mathcal H_1=L^2(\cN)\otimes
       (L^2(\cA)\ominus\mathbb C\Omega_\omega)\otimes L^2(\cN).
\]
Any middle-leg projection, tensored with the outer identities and extended by zero on $\mathcal H_1^\perp$, is $\cN$--$\cN$ bimodular.
Infinitely many such mutually orthogonal nonzero projections give an infinite-dimensional $\cN'\cap \cM_1$.
This is impossible at finite index.
Indeed, at finite index the expectation $\cM_1\to \cN$ has a
Pimsner--Popa lower bound, while it takes every relative-commutant projection to a scalar.
The lower bound forces the scalar for each nonzero projection to exceed a common positive constant, precluding
an infinite orthogonal family.

For positive integers $k,m$ the middle-leg vectors
$\eta_j=d_{jm}^{-1/2}e_{0,jm}\Omega_\omega$,
$1\le j\le k$, are orthonormal modular eigenvectors with eigenvalues $e^{jm}$.
Take $T$ to be the middle-leg projection onto
$\displaystyle \mathbb C k^{-1/2}\sum_j\eta_j$, extended as above.
This positive projection has norm one.
On its range let $B$ denote the sum of the two operators $\log\Delta_\psi$ on the outer factors.
They strongly commute.
Since $\displaystyle W_{\varphi_0}=\operatorname{sech}
(\frac12\log\Delta_{\varphi_0})$, the compression $TW_{\varphi_0}T$ on this range is
\[
 \frac1k\sum_{j=1}^k\operatorname{sech}\!\left(\frac{B+jm}{2}\right).
\]
For each real $b$, at most one $|b+jm|$ is strictly less than $m/2$.
Since $T$ is a projection,
$\|W_{\varphi_0}^{1/2}T W_{\varphi_0}^{1/2}\|=\|TW_{\varphi_0}T\|$.
Proposition~\ref{prop:generalSym} consequently bounds the list norm by
\[
 \frac1k+\left(1-\frac1k\right)\operatorname{sech}\left(\frac{m}{4}\right).
\]
Choose $k$ and then $m$ to make this number strictly less than
$\varepsilon$.

Finally, the same $T$ works for every compatible state. Conjugating
a state on $\cN$ by a unitary of $\cN$ conjugates its extension by the
same unitary, by bimodularity of $\bE_{\cN}$.
The symmetric embedding is covariant for this conjugation, and $T$ commutes with both $\cN$-actions.
Thus the two test norms are constant on each such orbit. For fixed
finite lists their pairings are norm-continuous in the state: if
$h_i\to h$ in $L^1_+$, then $h_i^{1/4}\to h^{1/4}$ in $L^4$
\cite{Ricard}, and H\"older inequality gives convergence of the sandwiched vectors in $L^2$.
Supremizing gives lower semicontinuity.
By Connes--St\o rmer transitivity \cite{CS}, each faithful state on $\cN$ is in the norm closure of the unitary orbit of $\psi$.
Composition
with $\bE_{\cN}$ is norm-continuous. Lower semicontinuity carries the displayed
upper bound to its extension, and the singleton test is bounded by the
list test.
\end{proof}

\begin{remark}
For finite factors, \cite[Theorem~3.27]{WanWu} proves
$\KIf=\KI=\pi/2$. For inclusions of type $\mathrm{III}_1$
factors, Theorem~\ref{thm:same_lambda} bounds the finite-index
KMS supremum by $\pi/2$, whereas Theorem~\ref{thm:III1-infinite-index}
makes the unrestricted supremum infinite, even for positive operators.
The finite values above $\pi/2$ are treated in
Subsection~\ref{sec:tree-realization}.
\end{remark}

\begin{theorem}\label{thm:counter}
For each \(0<\lambda<1\), there is an irreducible index-two inclusion \(\cN\subset \cM\) of types \(\mathrm{III}_{\lambda^2}\) and \(\mathrm{III}_{\lambda}\), respectively, with a faithful compatible state \(\varphi\) and a positive bimodule projection \(T\) such that
\[
 \|T\|=1,\qquad
 \|T\|_{\infty \to 1}=\|T\|_{\KMS, RC} =\frac{2\sqrt{\lambda}}{1+\lambda}.
\]
\end{theorem}

\begin{proof}
Take the hyperfinite $\mathrm{II}_\infty$ factor $\cQ$ with semifinite trace $\tau$ and an automorphism $\theta$ satisfying $\tau\circ\theta=\lambda\tau$.
Such a trace scaling is provided by the discrete decomposition \cite[Chapter XII]{Takesaki}.
In $\cM_\infty=\cQ\rtimes_\theta\mathbb Z$, denote the implementing unitary by $w$ and put $\cN_\infty=W^*(\cQ,w^2)$.
These factors have types $\mathrm{III}_\lambda$ and $\mathrm{III}_{\lambda^2}$, respectively,
by the same decomposition.
Choose a projection $e\in \cQ$ of trace one and let
$\cN=e\cN_\infty e\subset \cM=e \cM_\infty e$.
The corners have the same types.

In $\cM_\infty$, an operator commuting with $\cQ$ has Fourier coefficients
$z_n\in \cQ$ satisfying $x z_n=z_n\theta^n(x)$ for every $x\in \cQ$.
A nonzero $z_n$ would implement $\theta^n$ by a unitary after taking
its polar part, because both support projections are central in $\cQ$.
For $n\ne0$ the change of trace rules this out.
The zeroth coefficient is scalar.
Thus $\cN_\infty'\cap \cM_\infty=\mathbb C$, and the corner
is irreducible since $e$ is equivalent to $1$ in $\cN_\infty$.
The average over the dual sign action, $w \mapsto -w$, gives
the even-degree expectation $\bE_{\cN}$.
The dual trace weight $\tau E_\cQ^{\cM_\infty}$ restricts to a faithful normal state $\varphi$ on the corner, compatible with $\bE_{\cN}$.
Its modular group sends a homogeneous element of degree $n$ to $\lambda^{int}$ times
that element.
This action restricts to the corner because $e$ lies in its centralizer.

The odd-degree projection $T=1-e_{\cN}$ commutes with the two $\cN$-actions and the modular operator.
Its range therefore sees only modular eigenvalues $\lambda^n$ with $n$ odd.
Proposition~\ref{prop:generalSym} bounds both test norms by
\[
 \sup_{n\in 2\bZ+1}\frac{2\lambda^{n/2}}{1+\lambda^n}
       =\frac{2\sqrt\lambda}{1+\lambda}.
\]
To attain this value, decompose $e=p_0+p_1$ in $\cQ$ with $\tau(p_1)=\lambda\tau(p_0)$.
Let $z\in \cQ$ have initial projection $\theta(p_0)$ and final projection $p_1$, which have equal trace.
Then $v=zwp_0$ satisfies $v^*v=p_0$ and $vv^*=p_1$.
The odd symmetry $u=v+v^*$ is a unitary in $\cM$.
This gives the index assertion since each odd element is in $u\cN$ and in $\cN u$,
so $\{e,u\}$ is a quasi-basis for $\bE_{\cN}$ and its index is $2e$.
The two modular components of $u$ are orthogonal, and
\[
 \big\langle T\jp^{1/2}(u),\jp^{1/2}(u)\big\rangle
  =\lambda^{1/2}\varphi(p_0)+\lambda^{-1/2}\varphi(p_1)
  =\frac{2\sqrt\lambda}{1+\lambda}.
\]
In particular $T$ is nonzero and has operator norm one.
\end{proof}

\begin{theorem}\label{thm:tensor-stabilization}
Let $\cN_0\subset\cM_0$ be an irreducible finite-index inclusion of
$\mathrm{II}_1$ factors, and let $\cB$ be a type III factor, all with
separable predual. Put $\delta^2=[\cM_0:\cN_0]$ and take
$C(\delta)$ from \eqref{eq:fixed-index-cap}. For the inclusion and expectation
\[
 \cN=\cN_0\bar\otimes\cB\subset\cM=\cM_0\bar\otimes\cB,\qquad
 E=E_{\cN_0}\otimes\id_{\cB},
\]
at every faithful compatible state and for every bounded
$\cN$--$\cN$ bimodule operator $T$ on $L^2(\cM)$ one has
\[
 \|T\|_{\infty\to1}\leq\|T\|=\|T\|_{\KMS,RC}
 \leq C_T\|T\|_{\infty\to1},\qquad
 C_T=\begin{cases}9\pi^2/64&T\geq0,\\ C(\delta)&\text{otherwise}.\end{cases}
\]
Both factors have the type III subtype of $\cB$.
\end{theorem}

\begin{proof}
Let $\tau$ be the normalized trace of $\cM_0$, also denoting its
restriction to $\cN_0$. On $L^2(\cM_0)\otimes L^2(\cB)$ the left
and right actions of $\cB$ on the second leg have scalar joint
commutant by factoriality. Thus $T=T_0\otimes 1$ for a unique
$\cN_0$--$\cN_0$ bimodule operator, preserving norm and positivity.
For every normal state $\omega$ of $\cB$, including states with
proper support, the symmetric embedding for $\rho=\tau\otimes\omega$
satisfies $j_{\rho}(x\otimes1)=x\Omega_\tau\otimes h_\omega^{1/2}$.
Hence $x\mapsto x\otimes1$ transports each tracial unitary pairing
and every admissible list pairing without changing its value. The
tracial inequalities \cite[Lemma~2.1, Theorem~3.1 and Corollary~3.16]{WanWu} give the lower
estimates at these product states.

It remains to find a product state in the closed orbit of an
arbitrary normal state $\psi$ on $\cN$. The continuous core and its
dual flow, formed with a product weight with trace on the first leg,
are
\[
 c(\cN)=\cN_0\bar\otimes c(\cB),\qquad
 \theta^{\cN}=\id\otimes\theta^{\cB},\qquad
 \operatorname{Tr}_{c(\cN)}=\tau\otimes\operatorname{Tr}_{c(\cB)} .
\]
The same computation holds for $\cM$, so the flow-of-weights
classification gives the asserted equality of subtypes
\cite{CT}. The Haagerup--St{\o}rmer invariant of a normal state
$\gamma$ on a type III factor $\cQ$ is the state
$\widehat\gamma(z)=\operatorname{Tr}_{c(\cQ)}
 (z\,1_{(1,\infty)}(h_\gamma))$ on $Z(c(\cQ))$.
It classifies norm-closed inner orbits and ranges over precisely the
normal states $\chi$ satisfying $\chi\circ\theta_s\ge e^{-s}\chi$
for $s>0$ \cite[Main Theorem and Proposition~10.1]{HS}. Since the
flow centers of $\cN$ and $\cB$ agree, choose $\omega$ on $\cB$ with
$\widehat\omega=\widehat\psi$ under this identification. The density
of $\tau\otimes\omega$ on $\cN$ is $1\otimes h_\omega$, hence its
invariant is $\widehat\omega$. There are consequently $\cN$-unitary
conjugates of $\psi$ converging in norm to $\tau|_{\cN_0}\otimes\omega$.
Composition with $E$ gives conjugates of the prescribed compatible
state converging to $\rho$ on $\cM$. The orbit invariance and fixed-test
continuity proved in Theorem~\ref{thm:same_lambda} transfer the product-state
lower estimates. Proposition~\ref{prop:generalSym} gives the opposite
inequalities.
\end{proof}

\begin{theorem}\label{thm:IIIzero-index-two}
For every \(0<a<1\), there is an irreducible index-two inclusion of
type \(\mathrm{III}_0\) factors with separable predual and a faithful
compatible state \(\varphi\) for which the positive projection
\(T=1-e_{\cN}\) on \(L^2(\cM)\) satisfies
\[
 \|T\|=1,\qquad
 \|T\|_{\infty\to 1}=\|T\|_{\KMS, RC}
   =\frac{2\sqrt a}{1+a}.
\]
Thus a symmetric comparison coefficient depending only on the index
is impossible even when the subtype of both factors is fixed to
\(\mathrm{III}_0\).
\end{theorem}

\begin{proof}
Let $(Y,\nu)$ be the fair bilateral Bernoulli probability space and
let $s$ be its shift.
Both $s$ and $s^2$ are essentially free and ergodic.
Take the hyperfinite $\mathrm{II}_\infty$ factor $\cQ$ with
semifinite trace $\tau_{\cQ}$ and choose $\gamma$ with
$\tau_{\cQ}\gamma=a\tau_{\cQ}$.
Put
\[
 \cP=L^\infty(Y,\nu)\bar\otimes \cQ,\qquad
 \tau_{\cP}=\nu\otimes\tau_{\cQ},\qquad
 \theta(f\otimes x)=(f\circ s^{-1})\otimes\gamma(x).
\]
Thus $\tau_{\cP}\theta=a\tau_{\cP}$.
In $\cM_\infty=\cP\rtimes_\theta\mathbb Z$, with implementing unitary $w$, put $\cN_\infty=W^*(\cP,w^2)$.
For any $z\in \cP'\cap \cM_\infty$ its $n$th Fourier coefficient intertwines multiplication by $f$ and by $f\circ s^{-n}$ for all
$f\in L^\infty(Y)$.
Using a countable separating family of cylinder
sets, its central support must lie in $\{y:s^ny=y\}$, which is null
for $n\ne0$.
Thus $\cP'\cap \cM_\infty=Z(\cP)$.
Commuting also with $w^2$ now forces $s^2$-invariance, so $\cN_\infty'\cap \cM_\infty$ is scalar and both algebras are factors.
The flow of weights of $\cP\rtimes_{\theta^j}\mathbb Z$ is the suspension of $s^j$ with constant roof $-j\log a$, $j=1,2$ \cite{CT,CW}.
In each case the flow is ergodic and every orbit is null because its intersection with the diffuse base is countable.
The flow is therefore properly ergodic, giving type $\mathrm{III}_0$ for both factors.

Choose a projection $r\in \cQ$ of trace one and $e=1\otimes r\in \cP$.
Set $\cN=e\cN_\infty e\subset \cM=e\cM_\infty e$.
An isometry from $1$ onto $e$ in the type III factor $\cN_\infty$ identifies this corner with the uncut inclusion.
The even-degree expectation is the average over $w\mapsto -w$.
It has index two already before compression,
with quasi-basis $\{1,w\}$ (and duals $1,w^*$).
The corner state $\varphi=(\tau_{\cP} E_{\cP}^{\cM_\infty})|_{\cM}$ is faithful, normal and compatible with the compressed expectation.
Since $e$ is in the centralizer, the modular group on degree $n$ in the corner still acts by the character $a^{int}$. Thus $T=1-e_{\cN}$ projects onto odd degrees and commutes with $\Delta_\varphi$.
Proposition~\ref{prop:generalSym} gives
\[
 \|T\|_{\KMS,RC}
 \leq\sup_{n\in 2\bZ+1}\frac{2a^{n/2}}{1+a^n} =\frac{2\sqrt a}{1+a}.
\]

For the reverse bound split $r=r_0+r_1$ with $\tau_{\cQ}(r_1)=a\tau_{\cQ}(r_0)$, and choose $z\in \cQ$ with $z^*z=\gamma(r_0)$ and $zz^*=r_1$.
Put $p_i=1\otimes r_i$ and $v=(1\otimes z)wp_0$.
It lies in the degree-one part of $\cM$ and has initial projection $p_0$ and final projection $p_1$.
Hence $u=v+v^*$ is an odd self-adjoint unitary of $\cM$.
Its two orthogonal modular components give
\[
 \big\langle T\jp^{1/2}(u),\jp^{1/2}(u)\big\rangle
 =\sqrt a\,\varphi(p_0)+a^{-1/2}\varphi(p_1)
 =\frac{2\sqrt a}{1+a}.
\]
This proves both equalities and shows that the projection has norm one.
The test norm tends to zero as $a\downarrow0$ while the index and the two subtypes stay fixed.
\end{proof}

\begin{proposition}[Exact constants at index two]\label{prop:index-two-exact}
Consider either Theorem~\ref{thm:counter}, with $a=\lambda$, or
Theorem~\ref{thm:IIIzero-index-two}. Use the compatible corner state
$\varphi_a$ constructed in the corresponding proof. Set
\[
 P=e_{\cN},\qquad Q=1-e_{\cN},\qquad c_a=\frac{2\sqrt a}{1+a}.
\]
Every bounded $\cN$--$\cN$ bimodule operator is of the form
$S=zP+wQ$ for unique $z,w\in\bC$. Its three norms are
\[
 \|S\|=\max\{|z|,|w|\},\qquad
 \|S\|_{\infty\to1}=\|S\|_{\KMS,RC}
       =\max\{|z|,c_a|w|\}.
\]
In particular,
\begin{equation}\label{eq:index-two-exact}
 \mathbf K_{\KMS}^{\cN\subset\cM}(\varphi_a)
 =\mathbf K_{\KMS,+}^{\cN\subset\cM}(\varphi_a)
 =\frac{1+a}{2\sqrt a}.
\end{equation}
For a prescribed $r>1$, take $a=(r-\sqrt{r^2-1})^2$.
\end{proposition}

\begin{proof}
In either construction the odd self-adjoint unitary $u$ normalizes
$\cN$ and the odd part is $u\cN$. The automorphism
$\alpha=\operatorname{Ad}u|_{\cN}$ is outer. Otherwise an implementing
unitary $v\in\cN$ would give an odd unitary $v^*u\in\cN'\cap\cM$,
contrary to irreducibility. Compatibility identifies the even
subspace with the standard bimodule $L^2(\cN)$. Left multiplication
by $u$ identifies the odd subspace with the same right module with
left action twisted by $\alpha^{-1}$. Both are irreducible.
An equivalence between them would be a right-module unitary on
$L^2(\cN)$, hence left multiplication by a unitary in $\cN$
implementing the twist. Thus the summands are inequivalent, giving
the stated form and operator norm of $S$.

Both projections commute with $\Delta_{\varphi_a}$.
The even part contains $\Omega_{\varphi_a}$ and the odd part has
modular eigenvalues among $a^{2k+1}$, $k\in\bZ$.
In particular, $\|W_{\varphi_a}P\|=1$ and
$\|W_{\varphi_a}Q\|=c_a$, since the degree-one part is nonzero.
Proposition~\ref{prop:generalSym} gives
\[
 \|S\|_{\infty\to1}\le \|S\|_{\KMS,RC}
 \le\|W_{\varphi_a}^{1/2}S W_{\varphi_a}^{1/2}\|
 =\max\{|z|,c_a|w|\}.
\]
The pairs $(1,1)$ and $(u,u)$ have respective pairings $z$ and
$c_aw$ by the preceding computations. This proves equality.
The ratio is bounded by $c_a^{-1}$ and the positive projection $Q$
attains it. Solving $2r\sqrt a=1+a$ with $0<a<1$ gives the formula
for $a$.
\end{proof}

\begin{remark*}
The common type $\mathrm{III}_0$ inclusions in
Theorem~\ref{thm:IIIzero-index-two} are pairwise nonisomorphic even
after the state is forgotten. Indeed, the ambient flow of weights
is the suspension of the Bernoulli shift with roof $L=-\log a$.
Its eigenfrequencies are $(2\pi/L)\bZ$. An eigenfunction of frequency
$\xi$ has the form $e^{i\xi u}g(y)$ in suspension coordinates.
The boundary condition forces $g(sy)=e^{i\xi L}g(y)$, and mixing
of the shift forces $e^{i\xi L}=1$. Conversely these frequencies
are realized by taking $g=1$. Thus the flow recovers $a$.
\end{remark*}

\begin{theorem}\label{thm:umtc:group}
For an outer finite-group action with \(\cQ^G\subset \cQ\) of type
\(\mathrm{III}_1\), the symmetric Grothendieck constant equals
one if and only if \(G\) is abelian.
The strict gap for
nonabelian \(G\) holds for type III fixed-point inclusions
of every subtype and every faithful compatible state.
\end{theorem}

\begin{proof}
Write \(\displaystyle E=|G|^{-1}\sum_g\alpha_g\).
The basic construction is \(\cQ\rtimes G\).
Since the action is outer,
the two-box \((\cQ^G)'\cap(\cQ\rtimes G)\) is the group algebra
\(\mathbb C[G]\), acting on \(L^2(\cQ)\) by the canonical implementations of \(\alpha_g\).
The state \(\varphi=\psi E\) is invariant.

Suppose first that \(G\) is abelian and \(\cQ^G\) is type
\(\mathrm{III}_1\).
Each character space contains a unitary \(u\).
Indeed, take the polar part of a nonzero homogeneous element.
Its initial and final projections belong to \(\cQ^G\), and both are
equivalent to \(1\) in this type III factor.
Multiplying the polar
part on the left and right by the corresponding partial isometries
gives \(u\).
The character space is nonzero since the above representation of \(\mathbb C[G]\) is faithful.
Conjugation by \(u\) preserves \(\cQ^G\) and commutes with \(E\).
Connes--St{\o}rmer transitivity on \(\cQ^G\) provides unitaries
\(v_n\in \cQ^G\) for which
\(\|\varphi\circ\operatorname{Ad}(v_nu)-\varphi\|\to 0\).
The Powers--St{\o}rmer inequality then gives
\(\|(v_nu)h_\varphi^{1/2}-h_\varphi^{1/2}(v_nu)\|_2\to0\).
The vectors \(\jp^{1/2}(v_nu)\) stay in the chosen character space and have
norm tending to one.
A two-box is scalar on each such space, so testing in a space where its eigenvalue has largest modulus gives
\(\|T\|_{\infty \to 1}=\|T\|\).

For the converse, let \(w\) be a rank-one partial isometry in a
matrix block of \(\mathbb C[G]\), with \(p=w^*w\). If the constant
were one, there would be unitary pairs \(u_n,v_n\) with
\(\operatorname{Re}\langle w\jp^{1/2}(u_n),\jp^{1/2}(v_n)\rangle\to1\), after adjusting
phases. Both vector norms tend to one, and Hilbert-space equality
in Cauchy--Schwarz gives
\(\|(1-p)\jp^{1/2}(u_n)\|_2+\|w\jp^{1/2}(u_n)-\jp^{1/2}(v_n)\|_2\to0\).
For a unitary \(u\),
\[
 \|uh_\varphi^{1/2}-h_\varphi^{1/2} u\|_2^2=2(1-\|\jp^{1/2}(u)\|_2^2),\qquad
 \|\jp^{1/2}(u)-uh_\varphi^{1/2}\|_2\le\|uh_\varphi^{1/2}-h_\varphi^{1/2} u\|_2 .
\]
The second inequality follows by functional calculus of
\(\Delta_\varphi\).
The bounded sequences asymptotically commuting with \(h_\varphi^{1/2}\) form a unital \(C^*\)-algebra, and those satisfying
\(\|x_nh_\varphi^{1/2}\|_2\to0\) form a closed two-sided ideal in it.
Indeed, to check multiplication on the right, move the right factor past \(h_\varphi^{1/2}\) up to an error tending to zero.
Adjoint invariance follows from \(\|x_n^*h_\varphi^{1/2}\|_2=\|h_\varphi^{1/2} x_n\|_2\).
The quotient carries the \(G\)-action.
In it the two sequences give unitaries \(U,V\) with \(pU=U\), \(wU=V\).
Elements of the group algebra act here by linear combinations of automorphisms.

For nonabelian \(G\) choose an irreducible unitary representation
\(\pi\) of dimension at least two.
If some \(\pi(g)\) has an
eigenvalue ratio \(\zeta\) of order \(m\ge3\), choose corresponding eigenvectors \(e_1,e_2\).
Take \(p=e_{11}\) and \(w\) carrying
\(e_1\) to \((e_1+e_2)/\sqrt2\).
With \(X=U\) and
\(Y=e_{21}U\), the orbit of \(V\) gives the unitaries \((X+\zeta^kY)/\sqrt2\), up to scalar phases.
The constant and first Fourier coefficients of their squared moduli give
\(Y^*Y=1\) and \(X^*Y=0\), impossible for a unitary \(X\).

Otherwise every \(\pi(g)^2\) is scalar.
The projective image has
exponent two, so it is abelian.
Two lifts rescaled to involutions commute or anticommute, and some pair must anticommute by
irreducibility.
On the plane spanned by a positive eigenvector of the first and its image under the second, the two lifts act by sign
change and swap. Now take \(w\) carrying \(e_1\) to
\((e_1+\eta e_2)/\sqrt2\), with \(\eta=e^{i\pi/4}\).
The orbit gives unitaries \((X\pm\eta Y)/\sqrt2\) and
\((X\pm\overline\eta Y)/\sqrt2\), up to phases.
Adding and
subtracting their squared moduli gives \(Y^*Y=1\) and two independent
real equations forcing \(X^*Y=0\).
This contradiction uses only
invariance of \(\varphi\), so the nonabelian conclusion holds in every type III subtype.
\end{proof}

\subsection{Pairwise nonisomorphic type \texorpdfstring{$\mathrm{III}_1$}{III1} inclusions with prescribed KMS constants}\label{sec:tree-realization}

Theorem~\ref{thm:same_lambda} gives a strict bound below $\pi/2$ at
each finite index, whereas Theorem~\ref{thm:III1-infinite-index}
gives an infinite constant. We now construct inclusions realizing
every finite value above $\pi/2$. We use a measured
equivalence relation in which only four pairs of path spaces can
be mixed by a bimodule operator. The ratio of the modular eigenvalues
within each pair will determine the parameter of the inclusion.

In this subsection abbreviate
$j_\rho(x)=h_\rho^{1/4}x h_\rho^{1/4}$ and
$b_\varphi(T)=\|T\|_{\infty\to1}$ for the symmetric test in
\eqref{eq:kms-constant}. Matrix algebras are written $M_k$.

\begin{theorem}\label{thm:tree-main}
There is a family \(\cN_t\subset\cM_t\), \(0\le t<\infty\), of pairwise nonisomorphic
irreducible expected inclusions of type \(\mathrm{III}_1\) factors with separable preduals and
infinite index. Each \(\cN_t\) is isomorphic to the hyperfinite factor
\(R_\infty\). Write \(K(t)=\mathbf K_{\KMS}^{\cN_t\subset\cM_t}\). Then
\begin{equation}\label{eq:tree-bounds}
 e^t\le K(t)\le \frac{\pi}{2}e^t,\qquad
 F(t)=\max\{\pi/2,K(t)\},\qquad
 |\log F(t)-\log F(s)|\le |t-s|.
\end{equation}
In particular, for every \(\beta>\pi/2\) there exists \(t_\beta\) such that
\[
  K(t_\beta)=\beta,\qquad
        \log(2\beta/\pi)\le t_\beta\le\log\beta. 
\]
\end{theorem}
\noindent
The two estimates serve different purposes. A single matrix unit between
opposite modular eigenvalues gives the lower bound. The upper bound
and continuity must also control cancellations with operators on
arbitrarily long paths. A compression of kernels to a subtree will
preserve the whole pairing with explicit weights on the path spaces.

\subsubsection{From a group action to an inclusion}
Let
\((A,\omega)\) have separable predual and a faithful normal state. Let
a countably infinite locally finite group \(G\) act by state-preserving
automorphisms \(\alpha_g\) with \(A^G=\bC 1\).
Write \(U_g\) for its standard unitary action on \(L^2(A)\).

Take \(\displaystyle P=\overline{\bigotimes}_{G\times\bN}(M_2,\tr_2)\) with
trace \(\tau\) and Bernoulli action \(\gamma\) by left translation of the
first coordinate. Each \(\gamma_g\), \(g\ne1\), is outer. Indeed, a unitary
implementer could be approximated in the tracial \(L^2\)-norm on finitely many
coordinates, whereas a traceless self-adjoint unitary on a fresh coordinate
is moved to an independent one at \(L^2\)-distance \(\sqrt2\).

Let \((D,\rho)\) be an infinite tensor product of matrix algebras with
faithful diagonal states. Include infinitely many copies of every
rational probability vector with strictly positive entries in every
finite dimension, and infinitely many copies of any extra vectors specified
later. Form
\begin{equation}\label{eq:tree-inclusion}
 \cN=(P\rtimes_\gamma G)\bar\otimes D
 \quad\subset\quad
 \cM=\big((P\bar\otimes A)\rtimes_{\gamma\otimes\alpha}G\big)\bar\otimes D .
\end{equation}
Use the expectation obtained by applying \(\omega\) to \(A\) coefficientwise.
It is faithful and normal by equivariance and the faithful zeroth-coefficient
expectations. Use the product of the crossed-product state induced by
\(\tau\otimes\omega\) and \(\rho\), denoted by \(\varphi\). Put \(\psi=\varphi|_\cN\).

\begin{lemma}\label{lem:tree-factor}
The inclusion \eqref{eq:tree-inclusion} is irreducible and both factors are
type \(\mathrm{III}_1\). Moreover \(\cN_\psi\subset \cM_\varphi\) is an irreducible
inclusion of finite factors.
\end{lemma}
\begin{proof}
The centralizer \(D_\rho\) has trivial relative commutant in \(D\).
Indeed, its commutant in \(D\) lies in the tensor diagonal by the
finite-coordinate expectations. It is invariant under finite permutations
among identical tensor factors. The zero--one law for exchangeable events,
applied to each infinite family of identical sites, gives only constants.
Equivalently, conditional expectations onto any finite collection of
these families are constant and converge in \(L^2\).

An element of \(\cN_\psi'\cap \cM\) commutes with \(P\). Its Fourier coefficients
at \(g\ne 1\) vanish by outerness, as is seen by slicing the other legs.
The zeroth coefficient belongs to \(A\bar\otimes D\). Commuting with \(D_\rho\)
and the group unitaries reduces it to \(A^G=\bC 1\). Thus
\(\cN_\psi'\cap \cM=\bC 1\). This proves the assertions about factoriality,
irreducibility and the finite centralizers. For both states the modular
spectrum contains every positive rational number from \(D\), so it
is \([0,\infty)\). Connes's factorial-centralizer formula
\cite[Cor.~3.2.7]{ConnesType} proves the type assertion.
\end{proof}

\smallskip
\noindent\emph{Independence of the state.}
As in the proof of Theorem~\ref{thm:same_lambda}, the test is
invariant under conjugation of $\psi$ by unitaries in $\cN$ and
is lower semicontinuous in the state. Connes--St{\o}rmer
transitivity \cite{CS} in both directions makes it independent
of the faithful normal compatible state. This argument does not
use the index.

\begin{lemma}[Matrix tests]\label{lem:tree-matrix}
The algebra \(\operatorname{End}_{\cN\text{-}\cN}L^2(\cM)\) is isometrically identified with
\(\{U_g:g\in G\}'\) on \(L^2(A)\). If \(S\) corresponds to \(T\), then
\begin{equation}\label{eq:tree-matrix}
 b_\varphi(T)=b_A(S):=\sup_{k,\sigma}\
 \sup_{x,y\in (A\bar\otimes M_k)_1}
 |\treepair{(S\otimes 1)j_{\omega\otimes\sigma}(x)}
            {j_{\omega\otimes\sigma}(y)}|,
\end{equation}
where \(\sigma\) runs over faithful matrix states and the subscript \(1\)
denotes the operator unit ball.
\end{lemma}
\begin{proof}
The Fourier decomposition has a copy of
\(L^2(P)\otimes L^2(A)\otimes L^2(D)\) at each \(g\). Its right \(P\)-action
is twisted by \(\gamma_g\). The \(P\)-bimodules in the first leg are
irreducible and pairwise inequivalent, since any nonzero intertwiner
would implement an inner equivalence. Commuting also with both \(D\)-actions
leaves an operator \(S_g\) only on the middle leg. Right translation
makes \(S_g\) independent of \(g\), and left translation requires exactly
\(SU_g=U_gS\). Conversely these conditions suffice. The Fourier vectors
of \(j_\varphi(\sum_g x_g u_g)\) are \(j_{\tau\otimes\omega\otimes\rho}(x_g)\),
with \(D\) included in the coefficients, since the \(u_g\) centralize
the state.

The left side of \eqref{eq:tree-matrix} dominates the right by using \(A\) and one matrix site of \(D\), diagonalizing \(\sigma\)
and approximating its eigenvalues by rationals. For the converse, take
an increasing exhaustion by finite subgroups \(H\) and use the
state-preserving Fourier expectations. They approximate both test vectors
in \(L^2\). For \(H\) finite, the regular matrix representation sends
\(x=\sum_{g\in H}x_gu_g\) to the contraction, when \(\treenorm{x}\le 1\),
\[
 \big[\alpha'_{h^{-1}}(x_{hk^{-1}})\big]_{h,k\in H},
 \qquad \alpha'_h=\gamma_h\otimes\alpha_h\otimes\id_D .
\]
Use the normalized trace on the new matrix leg. Each coefficient
occurs \(|H|\) times, and \(S\) commutes with its changes by the group.
Hence the matrix pairing is exactly the original pairing.
In particular, no factor of $|H|$ remains in the comparison.
Finally take state-preserving expectations on finitely many sites
of \(P,D\), which converge on the symmetric vectors. These are precisely
finite matrix tests of the form on the right.
\end{proof}

\subsubsection{The four rates and the path decomposition}
Fix \(t\ge0\), and set
\[
 \lambda_1(t)=\lambda_2(t)=e^t,\qquad
 \lambda_3(t)=\lambda_4(t)=e^{-t}.
\]
We suppress the argument when it is fixed. The random object is a
bipartite tree with two sorts of nodes, called vertices and stars.
Each star \(c\) has a mark \(r(c)\in(0,\infty)\) and four distinct
incident vertices, labeled \(v_1(c),\ldots,v_4(c)\). The labels are
local to the star.

Start with a root vertex. At every newly reached vertex \(v\), independently
for each \(i\), take a Poisson process on \((0,\infty)\) of intensity
\(\lambda_i\,dr\). For every point \(r\) make a new star \(c\) with mark
\(r\) and \(v_i(c)=v\), and create three fresh vertices in its other
positions. Continue independently at the new vertices. The arriving
star, if any, is retained in addition to the new Poisson processes.

\begin{center}
\begin{tikzpicture}[scale=.93,vertex/.style={circle,draw=ink,fill=white,inner sep=2.3pt},
starpt/.style={rectangle,draw=teal,fill=pale,minimum size=5mm}]
\foreach \s/\r in {0/c,1/d}{
\begin{scope}[xshift=\s*4cm]
\node[starpt] (\r) at (0,0) {\(\r\)};
\foreach \a/\b/\i in {-2/0/1,0/1.03/2,2/0/3,0/-1.03/4}{
\draw[ink!65] (\r) -- (\a,\b) node[vertex] {};
}
\end{scope}}
\draw[very thick,teal,->] (-1.9,0)--(-.32,0);
\draw[very thick,teal,->] (.32,0)--(1.9,0);
\draw[very thick,teal,->] (2.1,0)--(3.68,0);
\draw[very thick,teal,->] (4,-.32)--(4,-.94);
\foreach \x/\y/\w in {-1/.27/1,1/.27/3,3/.27/1,4.27/-.64/4,0.25/.68/2,0.25/-.68/4,4.25/.68/2,5/.27/3}
\node[ink] at (\x,\y) {\scriptsize \(\w\)};
\node[below,ink] at (-2,-.13) {\small row};
\node[right,ink] at (4.13,-1.05) {\small column};
\end{tikzpicture}\\[-1pt]
{\small A path of type \(((1,3),(1,4))\). The middle vertex has two local labels.}
\end{center}

Let \((X_t,\mu_t)\) be the law of the vertex-rooted marked tree.
All marks in a tree are almost surely distinct. The spaces here are
standard Borel, as one can list the stars of each label in increasing
mark order at every generation, using a separate symbol for the
arriving star. This gives coordinates by countably many sequences,
and rerooting is Borel. Distinct marks and the four labels eliminate
automorphisms. Let \(\cR_t\) be the countable equivalence relation
of changing the root to another vertex. We verify nonsingularity next.

\smallskip
\noindent\emph{Counting paths.}
An ordered pair in \(\cR_t\) is written with the row first and the
column second. Its unique simple path has a word
\(w=((i_1,j_1),\ldots,(i_n,j_n))\), where \(i_k\ne j_k\) are the
entry and exit labels at the \(k\)-th star. The diagonal has the empty
word. For \(n\ge1\), let \(\nu_{t,w}\) be the following measure.
Integrate the \(n\) ordered marks against \(dr_1\cdots dr_n\).
Build that path, including all four vertices at every star, identifying
only the prescribed consecutive vertices. Attach independent fresh
processes of all four rates at every vertex of this finite tree and
continue as above. For \(n=1\) this gives the same measure \(\nu_{t,*}\)
on trees with one distinguished star for every ordered pair of labels.

Let \(L_w=\prod_k\lambda_{i_k}\), \(R_w=\prod_k\lambda_{j_k}\).
On word \(w\), counting columns at a random row gives \(L_w\nu_{t,w}\),
and counting rows at a random column gives \(R_w\nu_{t,w}\). Indeed,
the Poisson insertion formula
\[
 \mathbb E\sum_{r\in\Pi} f(r,\Pi)
   =\lambda\int_0^\infty\mathbb E f(r,\Pi+\delta_r)\,dr
\]
selects one prescribed star at a time, leaving independent ordinary
processes on the other branches \cite[Thms.~4.1 and 5.6]{LastPenrose}.
Starting at the other end reverses the roles of the indices. Both
densities are strictly positive, which proves nonsingularity.

\smallskip
\noindent\emph{The relation algebra.}
Take \(A_t=L(\cR_t)\) with the state
\(\omega_t(x)=\int x(v,v)\,d\mu_t(v)\) on kernels.
Here and below a vertex denotes the tree rooted at that vertex.
We recall the untwisted matrix model \cite{FeldmanMooreII}. An operator is a measurable
kernel defining an essentially bounded matrix on \(\ell^2\) of each class.
Conversely any such coherent field gives an operator, with norm the
essential supremum of the class matrix norms. The description holds
also with finite matrix entries. Multiplication is class matrix
multiplication, and the squared GNS norm is the integral of the squared
column norm at the random root. Taking adjoints exchanges row and
column. Consequently on \(w\) the modular operator is multiplication by
\(L_w/R_w\). In the coordinates
\[
 L^2(A_t)= L^2(X_t,\mu_t)\oplus
         \bigoplus_{w\ne\varnothing}L^2(\nu_{t,w})
\]
the symmetric embedding is
\begin{equation}\label{eq:tree-fourth}
  j_{\omega_t}(x)_w=d_t(w)x_w,\qquad d_t(w)=(L_wR_w)^{1/4}.
\end{equation}
For a matrix test at state \(\sigma\), replace \(x_w\) on the right
by \(j_\sigma(x_w)\). Indeed the GNS coordinate starts with
\(R_w^{1/2}x_w\), and the fourth root of the modular operator supplies
the other factor in \eqref{eq:tree-fourth}.

\subsubsection{The action and its commutant}
Let \(\mathcal D\) be the countable group of permutations by translations of
finitely many half-open dyadic intervals of a common length \(2^{-m}\)
in the positive half-line, allowing all \(m\ge0\). Endpoints may be
discarded. This group is locally finite by common refinement.
It acts on every mark of the tree simultaneously, preserving the root
law and acting by state-preserving automorphisms of \(A_t\).

Let \(Y\) be the Borel space of trees with a distinguished star \(c\), encoded by rooting at \(v_1(c)\) and recording \(r(c)\). Take
a countable separating algebra of Borel sets in \(Y\), closed under
\(\mathcal D\) and containing \(Y\). For each such set \(B\), each root of
unity \(\zeta\), and each \(q\in\bZ^4\) with \(q_1+q_2=q_3+q_4\), set
\[
 z_i(c)=\zeta^{q_i\mathbf 1_B(\mathcal T,c)},\qquad
 \chi(v,v')=\prod_{k=1}^n z_{i_k}(c_k)\overline{z_{j_k}(c_k)} .
\]
Here \(\mathcal T\) denotes the whole unrooted marked tree. Concatenating
paths cancels retraced edges and multiplies successive ratios at a
common star. Hence \(\chi\) is a cocycle. Multiplication of kernels by
\(\chi\) is a state-preserving automorphism, since on each class it is
diagonal unitary conjugation. These automorphisms generate a countable
locally finite abelian group \(H\), normalized by \(\mathcal D\). Use
\(G=H\rtimes\mathcal D\). It is locally finite since finitely many generators
in \(\mathcal D\) have only finitely many translates of a given phase.

\begin{lemma}\label{lem:tree-erg}
The action of \(\mathcal D\) is ergodic on \(X_t\) and on each
\((\nu_{t,w},w\ne\varnothing)\) in the sense that invariant bounded
functions are constant almost everywhere.
\end{lemma}
\begin{proof}
First fix distinct marks \(r_1,\ldots,r_n\) of the distinguished path,
allowing also an empty path. As the group is countable, for almost
every tuple an invariant function is invariant in the conditional
probability space under every group element fixing this tuple.
Approximate it in \(L^2\) there by observing fresh branches to finite
depth using only marks in a bounded finite union \(J\) of dyadic
intervals avoiding the fixed marks. Such observations generate the
conditional space, since every other mark avoids the distinguished
marks almost surely, and the allowed sets can exhaust their complement.
One can move \(J\) to a disjoint union of the same size by an element
fixing the tuple. The two observations are independent by the Poisson
construction, already at the first fresh branches on the finite
distinguished tree. Applying the move to an approximation of an
invariant function and taking errors to zero shows its conditional
variance is zero. This proves the assertion on \(X_t\) and reduces
the rest to a function of \(r_1,\ldots,r_n\).

On each cube \([0,L)^n\) with positive integer \(L\), the averages
of this function over products of \(n\) distinct dyadic cells of
equal length are equal at each fixed resolution, by permutation
invariance. The proportion of tuples with repeated cells tends to zero.
Dyadic differentiation therefore gives a constant almost everywhere
on the cube. Nested cubes give the assertion.
\end{proof}

\begin{proposition}\label{prop:tree-blocks}
The action on \(A_t\) is ergodic. On \(L^2(A_t)\) its commutant splits
as follows.
\begin{itemize}
\item On \(L^2(X_t)\) it is the commutant of \(\mathcal D\) on that space.
\item Each word of length at least two, and each of \(12,21,34,43\)
at length one, carries a scalar multiplier, independently of all others.
\item There are four independent \(2\times2\) matrices, each tensored
with the identity on \(L^2(\nu_{t,*})\). Their respective pairs of words are
\begin{equation}\label{eq:tree-pairs}
 (13,42),\qquad (14,32),\qquad (23,41),\qquad (24,31).
\end{equation}
\end{itemize}
Here \(ij\) abbreviates the single step \((i,j)\). The only restriction
on the family of operators is uniform boundedness.
\end{proposition}
\begin{proof}
Write \(e_i\) for the coordinate vectors and let
\(\Lambda=\bZ^4/\bZ(1,1,-1,-1)\). The joint phase character records
precisely the finite atomic measure
\[
  \sum_{k=1}^n [e_{i_k}-e_{j_k}]\,\delta_{(\mathcal T,c_k)}
   \quad\text{with values in }\Lambda .
\]
Indeed the test sets separate any finite set of atoms. All roots of
unity detect the integer pairings with \(q\), and these pairings
separate \(\Lambda\). Each atom is nonzero and the stars are distinct.
Thus the trivial character occurs only on the diagonal. Fixed elements
of \(A_t\) must be diagonal and hence constant by Lemma~\ref{lem:tree-erg}.

At one star the only repeated differences in \(\Lambda\) are the four
pairs in \eqref{eq:tree-pairs}, as follows by subtracting the two coordinate
differences. Each coincidence uses four distinct labels.
For a longer word the atoms identify the underlying tree and the
distinguished subset of stars, since each atom contains the entire
tree and marks are unique. Among the selected stars, adjacency by
sharing a vertex determines a simple chain. At an end star its neighbor
fixes the label of the shared vertex. Of the possible ordered pairs for
that atom exactly one uses this label. This determines the direction
of the chain and both end choices, hence the original ordered roots.

For clarity, collapse the entire diagonal to a point and identify
the two copies of each pair in \eqref{eq:tree-pairs} by the common marked star. This gives a countable disjoint union of standard Borel spaces
on which the joint character map is Borel and injective. By the
Borel isomorphism theorem its coordinates generate the entire Borel
structure. The phase multiplication algebra therefore contains all
bounded scalar multipliers on this quotient. Its commutant acts
fiberwise, with only the indicated two-dimensional multiplicities
away from the diagonal. The action of \(\mathcal D\) on paired copies is
identical in the coordinates \eqref{eq:tree-fourth}. Lemma~\ref{lem:tree-erg}
makes every matrix entry constant. Conversely these operators all
commute with the action.
\end{proof}

\subsubsection{The inclusion and its modular invariant}
Apply \eqref{eq:tree-inclusion} to \(A_t,\omega_t,G\) above. In \(D=D_t\)
add infinitely many copies of the two-point state with weights
\((1,e^{2t})/(1+e^{2t})\). This specifies \(\cN_t\subset\cM_t\).
Lemma~\ref{lem:tree-factor} gives the factor assertions.
The smaller factor is hyperfinite. Indeed, exhaust \(G\) by finite groups
and \(G\times\bN\) by increasing finite coordinate sets invariant under
the corresponding finite groups. At each stage the coordinate algebra
and the subgroup unitaries generate a finite-dimensional algebra.
Including successively more sites of \(D_t\) gives weakly dense union
in \(\cN_t\). The uniqueness theorem for the hyperfinite type \(\mathrm{III}_1\)
factor \cite{HaagerupUnique} identifies all the \(\cN_t\) with \(R_\infty\).

The index is
infinite already because a diagonal projection of arbitrarily small
positive root probability has expectation that probability times the
identity. This violates any positive Pimsner--Popa lower bound, which
a finite-index irreducible inclusion would satisfy. One can also see
infinite index from the infinitely many orthogonal word projections
in the two-box algebra.

\begin{proposition}[An intrinsic modular invariant]\label{prop:tree-modular}
For any irreducible expected inclusion $\cN\subset\cM$ the action
\[
 \Theta_u(T)=\Delta_\varphi^{iu}T\Delta_\varphi^{-iu}
 \quad (u\in\bR,\ T\in\cN'\cap\cM_1)
\]
is independent of the faithful normal compatible state and is
preserved up to conjugacy by an isomorphism of inclusions. For
$\cN_t\subset\cM_t$ the set of eigenfrequencies is exactly
\[
 \{\xi\in\bR:\ \Theta_u(T)=e^{i\xi u}T\text{ for every }u
            \text{ and some fixed }T\ne0\}=\{0,4t,-4t\}.
\]
Consequently $\cN_s\subset\cM_s$ and $\cN_t\subset\cM_t$ are
isomorphic if and only if $s=t$.
\end{proposition}

\begin{proof}
Takesaki's theorem gives $\sigma_u^\varphi(\cN)=\cN$ and
$\sigma_u^\varphi|_{\cN}=\sigma_u^\psi$ for
$\psi=\varphi|_{\cN}$ \cite{TakesakiCE}. Hence $\Theta$ preserves
the joint commutant of the two $\cN$-actions. Given two compatible
states $\varphi_i$ with restrictions $\psi_i$, even allowing
different expectations, put
\[
 w_u=[D\varphi_2:D\varphi_1]_u,\qquad
 v_u=[D\psi_2:D\psi_1]_u.
\]
The cocycle identities \cite{ConnesType} give
$w_u\sigma_u^{\psi_1}(x)w_u^*=v_u\sigma_u^{\psi_1}(x)v_u^*$
for $x\in\cN$. Thus $v_u^*w_u\in\cN'\cap\cM=\bC1$ and $w_u\in\cN$.
On the standard form, with its fixed conjugation $J$, uniqueness
of the standard implementation gives
\[
 \Delta_{\varphi_2}^{iu}
   =w_uJw_uJ\,\Delta_{\varphi_1}^{iu}.
\]
The product $w_uJw_uJ$ commutes with every bimodule operator. This proves
independence. Transporting a state and its expectation across an
isomorphism of inclusions intertwines the standard implementations,
so it also intertwines the two actions.

For the tree construction the Fourier decomposition in
Lemma~\ref{lem:tree-matrix} identifies this action on $S$ with
conjugation by $\Delta_{\omega_t}^{iu}$. The modular operators on
the other legs cancel. The empty word has eigenvalue $1$ and
each unpaired word has a scalar modular operator. On each paired
summand in \eqref{eq:tree-pairs}, the two values $L_w/R_w$ are
$e^{2t}$ and $e^{-2t}$, in that order. Thus the action on its matrix
algebra is conjugation by
$\operatorname{diag}(e^{2itu},e^{-2itu})$. Both off-diagonal
matrix units occur by Proposition~\ref{prop:tree-blocks}.
This accounts for all frequencies, including the trivial action
at $t=0$. The largest absolute frequency is $4t$.
\end{proof}

The parameter is thus determined by the inclusion itself. To show
that its KMS constant takes every value above $\pi/2$, we now have
to control the unitary test on sums of bimodule operators.

\subsubsection{Compression to the centralizer}
Write \(b_t(S)=b_{A_t}(S)\) as in Lemma~\ref{lem:tree-matrix}. For an
operator in Proposition~\ref{prop:tree-blocks}, let \(m(S)\) be the maximum
of the four matrix norms in \eqref{eq:tree-pairs}, and let \(a(S)\) be the
norm on the remaining orthogonal summands. Define
\begin{equation}\label{eq:tree-B}
 B(t)=\sup_{S\ne0}\frac{m(S)}{b_t(S)}.
\end{equation}
In this supremum the other summands are unrestricted. Removing
them could increase the denominator by destroying cancellation.

\begin{lemma}\label{lem:tree-good}
For every \(t\ge0\),
\[
 a(S)\le(\pi/2)b_t(S),\qquad
 B(t)\le K(t)\le\max\{\pi/2,B(t)\},\qquad K(0)\le\pi/2 .
\]
\end{lemma}
\begin{proof}
Compress the corresponding \(T\) to \(L^2((\cM_t)_\varphi)\), the fixed
subspace of \(\Delta_\varphi^{iu}\), \(u\in\bR\). This compression
is bimodular for \((\cN_t)_\psi\), since both centralizer actions
preserve the subspace and its orthogonal complement. Its tracial
unitary test is at most \(b_t(S)\), as \(j_\varphi(x)=x\Omega_\varphi\)
on the centralizer. Lemma~\ref{lem:tree-factor} and the tracial theorem
\cite[Thm.~3.1]{WanWu} bound its norm by \((\pi/2)b_t(S)\).

The compression has norm at least \(a(S)\). In the identity Fourier
summand the modular operator acts on the two relevant legs as
\(\Delta_{\omega_t}\otimes\Delta_\rho\). On any word the first eigenvalue
belongs to \(e^{2t\bZ}\). The added sites in \(D_t\) supply a unit
eigenvector for its reciprocal. Tensoring by this vector and by the
trace vector in \(P\) places that word in the fixed subspace. Scalar
word operators preserve it, as does the full operator on the empty
word, using \(\Omega_\rho\). At \(t=0\) this argument sees all of
\(S\) including the paired words. The conclusions follow from
\(\treenorm{S}=\max\{a(S),m(S)\}\) and Lemma~\ref{lem:tree-matrix}.
\end{proof}

\begin{lemma}\label{lem:tree-bad}
For every \(t\ge0\), \(B(t)\ge e^t\).
\end{lemma}
\begin{proof}
Let \(S\) be the matrix unit taking word \(13\) to word \(42\)
by the identity in their common coordinates, zero elsewhere.
It has norm one. The source modular eigenvalue is \(e^{2t}\)
and the target eigenvalue is \(e^{-2t}\). Thus on the full Hilbert
space its lift \(T\) satisfies
\[
 \Delta_\varphi^{iu}T\Delta_\varphi^{-iu}=e^{-4itu}T .
\]
Functional calculus gives
\(\Delta_\varphi^{1/4}T=e^{-t}T\Delta_\varphi^{1/4}\)
on the domain of \(\Delta_\varphi^{1/4}\). Hence for contractions
\(x,y\) we have
\begin{align*}
 |\treepair{Tj_\varphi(x)}{j_\varphi(y)}|
 &= e^{-t}|\treepair{T\Delta_\varphi^{1/2}x\Omega_\varphi}{y\Omega_\varphi}|\\
 &\le e^{-t}\treenorm{x^*\Omega_\varphi}\treenorm{y\Omega_\varphi}\le e^{-t}.
\end{align*}
We used Tomita's formula in the last line. This proves the claim.
Proposition~\ref{prop:tree-witness} gives equality for this test.
\end{proof}

\subsubsection{Comparing rates by compression}
The key issue is that the two tree laws at different rates need
not be equivalent. We couple them by embedding one tree in a larger
one and use principal submatrices on each class.

\begin{lemma}[Transfer of kernels]\label{lem:tree-transfer}
Fix \(s,t\ge0\), put \(p=e^{-|s-t|}\), and let \(S\) be a commutant
operator for the parameter \(s\) which vanishes on the empty word.
Define \(\widetilde S\) at \(t\) by the following rules.
\begin{itemize}
\item Keep zero on the empty word.
\item On each unpaired nonempty word \(w\) of length \(n\), multiply
the scalar of \(S\) by
\[
 c_w=p^n\,\frac{d_s(w)^2}{d_t(w)^2}
    =\prod_{k=1}^n
      \sqrt{\frac{p\lambda_{i_k}(s)}{\lambda_{i_k}(t)}
            \frac{p\lambda_{j_k}(s)}{\lambda_{j_k}(t)}} .
\]
\item On every paired summand use \(p\) times the matrix of \(S\).
\end{itemize}
Then \(\widetilde S\) is in the commutant at \(t\), and
\[
 m(\widetilde S)=p\,m(S),\qquad b_t(\widetilde S)\le b_s(S).
\]
\end{lemma}
\begin{proof}
Since \(p\lambda_i(s)\le\lambda_i(t)\), the scalar factors are at
most one. On each of the paired words \(d_s(w)=d_t(w)=1\). The
algebra and norm assertions follow from Proposition~\ref{prop:tree-blocks}.
We prove the assertion about \(b\) by transferring arbitrary matrix tests.

\smallskip
\noindent\emph{Completing the tree simultaneously at all roots.}
Start with a tree of parameter \(s\). Use a measure-space isomorphism
modulo null sets
\[
 ((0,\infty),dr)\ \longrightarrow\
 ((0,\infty)\times(0,1),\,p\,du\,dz)
\]
on each mark. For example split the binary digits of the fractional
part into two streams to get a uniform fractional part and an independent
uniform number, retain the integer part in the first coordinate,
and divide that coordinate by \(p\). Write \((u,z)\) for the result.
The new marks \(u\) have intensities \(p\lambda_i(s)\,du\), and
conditional on this relabeled tree the \(z\)'s are independent uniform
variables. This follows from the marking theorem at each generation.

Each old vertex uses the \(z\) of its incident star of least \(u\)
at which it has label \(1\). Such a star exists almost surely,
simultaneously at every vertex. Different vertices use different
stars, because a star has only one position \(1\).
The resulting independent seeds allow the following operations
measurably, using independent streams of digits. At each old vertex
attach fresh Poisson processes of stars of intensities
\[
       \big(\lambda_i(t)-p\lambda_i(s)\big)\,du,\qquad i=1,\ldots,4.
\]
From their new vertices grow independent ordinary trees of parameter
\(t\). Forget the distinction between old and new. All choices depended
on the marked tree with its local labels and were made independently
of the choice of root. In particular rerooting at any old vertex produces
the very same completed tree with that vertex as root.

The completed rooted tree has law \(\mu_t\). To see this, truncate at
any finite generation. The superposition rule gives the correct
intensities and the new and old descendants have the same truncated
laws by induction, independently at the different fresh vertices.
The same reasoning holds if a finite path of old stars is inserted
first, as in the definition of \(\nu_{s,w}\). Conditional on its new
marks, the other branches have exactly the law in \(\nu_{t,w}\).
In this assertion the inserted marks are integrated against Lebesgue
measure, so their split-off \(z\)'s are independent uniforms as well.
In particular, a seed chosen at an inserted star has the required conditional law.

Denote the completion by \(C\). For every nonnegative measurable
function \(f\) of the completed tree with the distinguished path,
the preceding argument gives the identity of measures
\begin{equation}\label{eq:tree-push}
 \int f(C\mathcal T,\text{same path})\,d\nu_{s,w}(\mathcal T)
     =p^n\int f(\mathcal T,\text{path})\,d\nu_{t,w}(\mathcal T).
\end{equation}
The factor comes from the \(n\) integrations \(dr_k\mapsto p\,du_k\,dz_k\).
For a single star the map is the same for every choice of the two
distinguished labels. Thus \eqref{eq:tree-push} applies to products of
entries with \emph{different} label pairs on the same star.

\smallskip
\noindent\emph{Compression of contractions.}
For \(x\in A_t\bar\otimes M_k\) evaluate its kernel on the completed tree
and restrict both indices to old vertices. Denote this by \(Vx\).
In symbols, for old vertices \(v,v'\),
\[
 (Vx)(\mathcal T;v,v')=x(C\mathcal T;v,v').
\]
The map from old vertices to completed vertices is injective since
distinct marks eliminate identifications. Coherence under rerooting
makes \(Vx\) a measurable kernel on \(\cR_s\). The completed root
law and nonsingularity ensure that null sets of bad representatives
can be discarded simultaneously on each class. On each old class
the resulting matrix is a principal submatrix of the completed one.
In particular \(\treenorm{Vx}\le\treenorm{x}\) at every matrix size.

\smallskip
\noindent\emph{Equality of the pairings.}
For contractions \(x,y\) at parameter \(t\) and a matrix state
\(\sigma\), write \(j_{t,\sigma}=j_{\omega_t\otimes\sigma}\).
We claim
\begin{equation}\label{eq:tree-pairing}
 \treepair{(S\otimes 1)j_{s,\sigma}(Vx)}{j_{s,\sigma}(Vy)}
  =\treepair{(\widetilde S\otimes 1)j_{t,\sigma}(x)}{j_{t,\sigma}(y)} .
\end{equation}
For an unpaired word with scalar \(z_w\), its contribution on the left
by \eqref{eq:tree-fourth} and \eqref{eq:tree-push} equals
\[
 z_w d_s(w)^2p^n\int
 \treepair{j_\sigma(x_w)}{j_\sigma(y_w)}\,d\nu_{t,w}.
\]
This is exactly the term on the right. For a paired summand, say
\((13,42)\), every matrix entry \(S_{ab}\) contributes
\[
 p S_{ab}\int\treepair{j_\sigma(x_b)}{j_\sigma(y_a)}\,d\nu_{t,*},
 \qquad a,b\in\{13,42\},
\]
because both symmetric weights are one and both entries see the
same completion. There is no empty-word term. Cauchy--Schwarz on
the orthogonal direct sum justifies summing all terms. This proves
\eqref{eq:tree-pairing} and then the test inequality by \eqref{eq:tree-matrix}.
\end{proof}

\begin{proposition}\label{prop:tree-cont}
For \(s,t\ge0\) one has
\[
 e^{-|s-t|}B(s)\le B(t)\le e^{|s-t|}B(s).
\]
\end{proposition}
\begin{proof}
Take \(S\) at \(s\) with \(m(S)>0\) and select a pair attaining
\(m(S)\). We can remove the empty-word component without increasing
the test. In detail, take \(q=(1,0,0,1)\) for the pairs
\((13,42),(24,31)\) and \(q=(1,0,1,0)\) for the other two.
Give a word degree \(\sum_k(q_{i_k}-q_{j_k})\).
Both members of the selected pair have the same degree \(l=1\)
or \(l=-1\). Multiplication by \(z^{\mathrm{degree}}\), \(z\in\mathbb T\),
defines state-preserving automorphisms of \(A_s\) by the
path cocycle identity. Their \(l\)-th Fourier
projection is contractive at every matrix size, being an integral
of automorphisms with coefficients of modulus one.
It intertwines the symmetric embedding with the corresponding
orthogonal projection \(P_l\) on \(L^2(A_s)\).
This projection belongs to the commutant by the word description.

Thus \(S'=P_lSP_l\) vanishes on the empty word,
\(m(S')=m(S)\), and \(b_s(S')\le b_s(S)\). Lemma~\ref{lem:tree-transfer}
gives \(B(t)\ge e^{-|s-t|}m(S)/b_s(S)\). Take the supremum and
interchange \(s,t\). Finiteness follows by comparison to \(B(0)\le\pi/2\).
\end{proof}

\begin{proof}[Proof of Theorem~\ref{thm:tree-main}]
The construction and Lemma~\ref{lem:tree-factor} give the inclusion
and its factoriality. Proposition~\ref{prop:tree-modular} proves
pairwise nonisomorphism. By Lemmas~\ref{lem:tree-good} and \ref{lem:tree-bad} and
Proposition~\ref{prop:tree-cont},
\[
 e^t\le B(t)\le e^t B(0)\le(\pi/2)e^t,\qquad
 F(t)=\max\{\pi/2,B(t)\}.
\]
This proves \eqref{eq:tree-bounds}, since taking the maximum with a constant
preserves the Lipschitz bound on the logarithm.
For a given \(\beta>\pi/2\), a parameter specified entirely by the
tree and matrix tests is
\[
 t_\beta=\min\{t\in[0,\log\beta]:B(t)\ge\beta\}.
\]
The set contains \(\log\beta\), is closed, and omits \(0\).
Continuity implies \(B(t_\beta)=\beta\). The upper estimate on \(B\)
forces \(t_\beta\ge\log(2\beta/\pi)\). Since \(\beta>\pi/2\),
Lemma~\ref{lem:tree-good} now forces \(K(t_\beta)=\beta\).
No monotonicity or uniqueness of the parameter is needed.
\end{proof}

\smallskip
\noindent\emph{An example.}
Choosing \(t=\log 2\) gives rates \(2,2,1/2,1/2\) and
\(2\le K(t)\le\pi\). To obtain exactly \(2\), the prescription above
chooses a parameter in \([\log(4/\pi),\log 2]\). The inverse is
variational. In particular, the value of one matrix-unit test does
not by itself determine \(K(t)\).

\smallskip
\subsubsection{An exact calculation for the matrix unit}
The estimate of Lemma~\ref{lem:tree-bad} is sharp for the specific operator
used there. We include the calculation separately since the realization
argument requires only the upper bound on its test.

\begin{proposition}\label{prop:tree-witness}
For the matrix unit \(S:13\longrightarrow42\) of Lemma~\ref{lem:tree-bad},
\(\ b_t(S)=e^{-t}\).
\end{proposition}
\begin{proof}
Regard each pair \((v,i)\) as a separate slot. A star uses the four
slots \((v_i(c),i)\), \(1\le i\le4\). Select a star if no
smaller-mark selected star has used any of its four slots.
This recursive rule is well defined. Given a distinguished star of
mark \(r\), an infinite dependency path would yield arbitrarily long
strictly decreasing chains of adjacent stars sharing slots.
A shortest decreasing chain to a given predecessor never visits a
slot twice, since a repeated slot gives a shortcut. Along paths with
no such repetition the expected number of chains of length \(n\)
is bounded by \((r\sum_i\lambda_i)^n/n!\), by successive Poisson
insertion over decreasing marks. Each star has only finitely many
smaller neighbors. Hence the dependency set is almost surely finite.
The rule is measurable and independent of the root. The insertion
formula and countability extend this conclusion to all stars almost
surely.

Let \(h(r)\) be the probability of selecting a star inserted at mark
\(r\) under the distinguished-star law, and \(a(R)=\int_0^R h(r)\,dr\).
At an ordinary vertex, slot \(i\) has been used before \(R\) with
probability \(\lambda_i a(R)\), by the insertion formula and the
fact that it is used at most once. Before processing an inserted star,
the four incident branches are independent ordinary rooted trees.
Their earlier choices cannot depend on this later star. Therefore
\[
 a'(r)=\prod_{i=1}^4(1-\lambda_i a(r))
 \quad\text{a.e.},\qquad a(0)=0.
\]
The nondecreasing function \(a\) is bounded by
\(1/\max_i\lambda_i=e^{-t}\). A smaller limit would keep its derivative
bounded away from zero, so \(a(\infty)=e^{-t}\).

On the selected stars put an entry \(1\) in position \(13\) of
a kernel \(x\), and in position \(42\) of a kernel \(y\), with all
remaining entries zero. Each is a partial permutation matrix on every
class by the slot condition. These are contractions, and both symmetric
weights in \eqref{eq:tree-fourth} are one. Their pairing is the
\(\nu_{t,*}\)-measure of selected stars, exactly \(a(\infty)\).
Together with Lemma~\ref{lem:tree-bad} this proves equality.
\end{proof}

\begin{corollary}[Large parameters]
For all \(t\ge0\),
\[
 e^t\le K(t)\le \min\big\{(\pi/2)e^t,\ e^t+\pi/2\big\}.
\]
In particular \(e^{-t}K(t)\to1\), and the parameter interval can be
shortened to
\[
 \log\!\big(\max\{2\beta/\pi,\beta-\pi/2\}\big)
 \le t_\beta\le\log\beta .
\]
\end{corollary}
\begin{proof}
For arbitrary \(S\), use the two partial permutations just constructed
in either order and with the labels of any pair in \eqref{eq:tree-pairs}.
Each such pairing isolates one off-diagonal coefficient times \(e^{-t}\).
Thus the norm of the off-diagonal part of each matrix is at most
\(e^t b_t(S)\). For \(t>0\) the two eigenvalues in each pair differ.
The centralizer compression of Lemma~\ref{lem:tree-good} sees each diagonal
coefficient by using the compensating eigenvector for its word. The
other component is then orthogonal to the fixed space. Consequently
the diagonal part has norm at most \((\pi/2)b_t(S)\). The triangle
inequality and Theorem~\ref{thm:tree-main} give the claims, with \(t=0\)
already covered by Lemma~\ref{lem:tree-good}.
\end{proof}

\section{Symmetric testing for fusion-category inclusions in type III}
\label{sec:fbgi-fusion-III}

Let \(\mathcal I_0=(\cN_0\subset \cM_0)\) be the tracial inclusion of a connected
$Q$-system, \(\tau\) its normalized trace, \(E_0\) its expectation, and
\(\cP_0=\operatorname{End}_{\cN_0\text{-}\cN_0}L^2(\cM_0)\) its two-box.
Write \(\beta_0(T)\) for its tracial unitary test of $T\in \cP_0$.
The following transfer applies also to the dual inclusion
\(\mathcal I_0^\vee=(\cM_0\subset (\cM_0)_1)\), with its own trace, expectation and two-box.
All factors in this section have separable predual.

\begin{proposition}[Transfer of tracial unitary tests]
\label{prop:fbgi-fusion-transfer}
Let \(\cB\) be a type III factor.
Form the inclusion
\(\mathcal I=\mathcal I_0\,\overline\otimes\, \cB\) by tensoring both factors with \(\cB\)
and using \(E=E_0\otimes\mathrm{id}\).
For every faithful compatible state \(\varphi=\psi E\) and every \(T\in \cP_0\),
\[
 \|T\|_{\infty\to 1}\leq \|T\otimes1\|_{\infty\to 1}\leq\|T\|,\qquad
 1\leq\mathbf K_{\KMS}^{\mathcal I}\leq\mathbf K^{\mathcal I_0}.
\]
The same inequalities hold with both constants restricted to positive two-boxes.
For a hyperfinite finite-depth inclusion of type
\(\mathrm{III}_1\), one may take \(\mathcal I_0\) to be its hyperfinite tracial standard model and \(\cB\) is hyperfinite of type $\mathrm{III}_1$.
\end{proposition}
\begin{proof}
The left and right actions of \(\cB\) on \(L^2(\cB)\) have scalar joint
commutant, so all two-boxes of \(\mathcal I\) are \(T\otimes1\).
For \(\varphi_0=\tau\otimes\omega\),
\[
 j_{\varphi_0}(x\otimes1)=x\Omega_\tau\otimes h_\omega^{1/2},
 \qquad
 \langle(T\otimes 1)j_{\varphi_0}(u\otimes1),
                j_{\varphi_0}(v\otimes1)\rangle
       =\langle T(u\Omega_\tau),v\Omega_\tau\rangle .
\]
Here \(j\) denotes the symmetric embedding.
For general \(\psi\), the state-transfer argument of Theorem~\ref{thm:tensor-stabilization} chooses a normal state \(\omega\) on \(\cB\) such that \(\tau|_{\cN_0}\otimes \omega\) is a predual-norm limit of conjugates of \(\psi\) by unitaries in \(\cN_0\overline\otimes \cB\).
This uses the Haagerup--St{\o}rmer classification of state orbits by their invariant on the flow of
weights.
In type \(\mathrm{III}_1\), Connes--St{\o}rmer transitivity
suffices.
Conjugation preserves the test, and the symmetric embedding is continuous on each fixed test pair under predual-norm convergence.
This transfers every displayed pairing.
The reverse bound uses \(\|j_\varphi(u)\|_2\le1\). The classification of strongly
amenable hyperfinite type \(\mathrm{III}_1\) inclusions with identical
type II and type III principal graphs gives the last statement. Finite
depth ensures the graph condition \cite[Introduction and Theorem 2.2]{Masuda}.
\end{proof}

\subsection{The two Longo--Rehren orientations}

Recall that \(\mathcal I_{\mathcal C}\) is the tracial diagonal extension, with dual canonical object \(\displaystyle \bigoplus_{X\in \mathrm{Irr}(\mathcal C)} X\boxtimes\overline X\);
\(\mathcal I_{\mathcal C}^\vee\) denotes its Jones dual.
Let \(\mathcal I_{\cB}(\mathcal C)\) and \(\mathcal I_{\cB}(\mathcal C)^\vee\) denote their
stabilizations from Proposition~\ref{prop:fbgi-fusion-transfer}.
The basic construction commutes with this tensor product because its
Jones projection is \(e_{\cN_0}\otimes1\).
The tracial diagonal constant-one result yields
\[
 \mathbf K_{\KMS}^{\mathcal I_{\cB}(\mathcal C)}
 =\mathbf K_{\KMS,+}^{\mathcal I_{\cB}(\mathcal C)}=1 .
\]
On the other orientation the transfer gives
\[
 1\le\mathbf K_{\KMS}^{\mathcal I_{\cB}(\mathcal C)^\vee}
   \le \mathbf K^\vee(\mathcal C) .
\]
Thus any established upper bound for the tracial dual passes to its
stabilization, including the \(\mathbf K^G\) estimate of the tracial
section under its hypotheses. In particular, the two dual KMS constants
equal one whenever the tracial braided constant-one result applies.
These statements use an explicit tensor-product inclusion for an
arbitrary type III subtype. The hyperfinite finite-depth
\(\mathrm{III}_1\) case follows without choosing such a presentation
in advance. At \(0<\lambda<1\), strong amenability together with
identical type II and III principal graphs is another sufficient
condition for the product presentation
\cite[Theorem 2.16]{Masuda}.

\begin{proposition}[Direct transport in a type \(\mathrm{III}_1\) realization]
\label{prop:fbgi-direct-III}
Suppose the diagonal Longo--Rehren Q-system is realized by a fully
faithful finite-index endomorphism system
\(\mathcal C\boxtimes\mathcal C^{\mathrm{op}}\to\operatorname{End}(\cN)\)
on a type \(\mathrm{III}_1\) factor.
Then its extension \(\cN\subset \cM\) has full and positive KMS constants one for every faithful compatible state.
\end{proposition}
\begin{proof}
Fix a diagonal summand with projection \(p_X\) and let \(a,b\) be
the mixed endomorphisms, labeled here with \(b\) on the first
leg and \(a\) on the second, so the transporter from \(b\) to
\(a\) has charge \(X\). As in the tracial mixed-intertwiner computation, \(\iota a,\iota b:\cN\to \cM\) are equivalent irreducible morphisms. Their nonzero intertwiner only uses
the \(X\)-summand of the diagonal algebra. Normalize it to a unitary \(u\in \cM\).
In the basic construction these two assertions read
\[
 u b(x)u^*=a(x)\quad(x\in \cN),\qquad p_Xu e_{\cN}=u e_{\cN} .
\]
Here finite-index endomorphisms of the properly infinite factor are
represented unitally, so no finite matrix corners are required.

The irreducible finite-index inclusions \(a(\cN),b(\cN)\subset \cM\) have unique expectations \(F_a,F_b\).
Each factors through \(E:\cM\to \cN\)
by uniqueness, and \(F_a\circ\operatorname{Ad}u=\operatorname{Ad}u\circ F_b\).
For any faithful normal state \(\psi_0\) of \(\cN\), put
\(\varphi_a=\psi_0\circ a^{-1}\circ F_a\) and
\(\varphi_b=\psi_0\circ b^{-1}\circ F_b\).
Both are compatible and \(\varphi_b\circ\operatorname{Ad}u^*=\varphi_a\).
Connes--St{\o}rmer transitivity on \(\cN\), then composition with \(E\), gives unitaries \(v_i\in \cN\) such that
\(\varphi_a\circ\operatorname{Ad}v_i^*\to\varphi_b\) in norm.
Consequently \(v_i u\) asymptotically commutes with
\(h_{\varphi_b}^{1/2}\) in \(L^2\).
Its symmetric vector approaches \((v_i u)h_{\varphi_b}^{1/2}\), a unit vector in the range of
\(p_X\), since \(e_{\cN} h_{\varphi_b}^{1/2}=h_{\varphi_b}^{1/2}\).
Every such sector is therefore normed at \(\varphi_b\).
Connes--St{\o}rmer transitivity and continuity of the symmetric
embedding give the same test value for every faithful compatible
state. The multiplicity-free two-box acts by scalar eigenvalues on
the sectors. Testing in a sector with extremal eigenvalue proves
the result.
\end{proof}

\subsection{When a strict tracial gap persists}
For the hyperfinite finite-depth type \(\mathrm{III}_1\) standard model one can test strictness in both directions.
We include the estimate because upper bounds on the two testing norms have different meanings.
For \(\|T\|=1\) put \(\beta_{\mathrm {III}}=\|T\otimes 1\|_{\infty\to 1}\) with respect to the KMS-inner product and
\(\beta_{\mathrm{II}}=\|T\|_{\infty\to 1}\) with respect to the tracial inclusion.
Then
\begin{equation}\label{eq:fbgi-one-comparison}
 \beta_{\mathrm{III}}-\sqrt{2(1-\beta_{\mathrm{III}})}\le \beta_{\mathrm{II}}\le \beta_{\mathrm{III}} .
\end{equation}
In particular, the full constant equals one in the type III standard model if and only if it equals one in the tracial standard model.
The same equivalence holds for the positive constants.

Here are the details of the first inequality.
For the case that Jones index is one, \eqref{eq:fbgi-one-comparison} holds.
Assume that the Jones index is greater than one.
Choose a generating Jones tunnel for \(\mathcal I_0\) and write \(\cA_m=\cN_{-m}'\cap \cM_0\), so that
\(\displaystyle \bigcup_m \cA_m\) is strongly dense in \(\cM_0\).
Realize the passive \(\cR_\infty\) as an infinite tensor product of matrix algebras with a faithful product state.
State independence in type \(\mathrm{III}_1\) permits this choice.
Strong density and the inequality
\(\displaystyle \|\jp^{1/2}(x)\|_2^2\le \frac{1}{2}(\varphi(x^*x)+\varphi(xx^*))\) allow us to use finite-stage unitary tests in \(\cA_m\otimes \cM_l\).
Diagonalize the matrix density as \(\operatorname{diag}(a_i^2)\), \(a_i\ge0\),
\(\displaystyle \sum_i a_i^2=1\).
The symmetric test with unitary matrices
\(U=(U_{ij}),V=(V_{ij})\) is
\[
 s=\sum_{ij}a_i a_j\operatorname{Re}B_{ij},\quad
 B_{ij}
 =\tau(V_{ij}^*T(U_{ij})),\quad
 C_{ij}=\frac12(\|U_{ij}\|_2^2+\|V_{ij}\|_2^2).
\]
A phase makes \(s\ge0\). The two-box acts on bounded elements of
\(\cA_m\) by Jones pull-down.
The matrix \(C\) is doubly stochastic and dominates \(|B|\) entrywise.
In particular, \(\displaystyle \sum C_{ij}(a_i-a_j)^2\le 2(1-s)\).
For each level set \(J=\{i:a_i^2\ge v\}\), the simultaneous
compressions of \(U,V\) to \(J\) are contractions.
Their normalized tracial pairing is at most \(\beta_{\mathrm{II}}\): embed the testing matrix algebra
unitally in \(\cN_{-m}\), which commutes with \(\cA_m\), and use
\(\cN_{-m}\)-bimodularity and the product trace on these two algebras.
Integrating the corresponding unnormalized estimates over \(v\) yields
\(\displaystyle \sum\min(a_i^2,a_j^2)\operatorname{Re}B_{ij}\le \beta_{\mathrm{II}}\).
The difference from \(s\) is at most
\begin{align*}
\sum C_{ij}\min(a_i,a_j)|a_i-a_j|\le\sqrt{2(1-s)}.
\end{align*}
Taking the supremum proves \eqref{eq:fbgi-one-comparison}.

For the generating $Q$-systems in Theorem~\ref{thm:signed} one
can choose norm-one witnesses with $\beta_{\mathrm{II}}\to 2/\pi$
as $n\to\infty$. Indeed, take decreasing tolerances tending to zero
and use the corresponding construction for all $n$ between successive
thresholds. Solving \eqref{eq:fbgi-one-comparison} for
$\beta_{\mathrm{III}}$ gives
\[
 \beta_{\mathrm{III}}\le
 \beta_{\mathrm{II}}-1+\sqrt{3-2\beta_{\mathrm{II}}}.
\]
Writing $\mathcal I_\pm(n)=\mathcal I_{S_n}(A_\pm)$, we obtain
\[
 \mathbf K_{\KMS}^{\mathcal I_-(n)\,\bar\otimes\,\cR_\infty}=1,
 \qquad
 \liminf_{n\to\infty}
 \mathbf K_{\KMS}^{\mathcal I_+(n)\,\bar\otimes\,\cR_\infty}
 \ge \frac{1}{2/\pi-1+\sqrt{3-4/\pi}}>1.05187.
\]
Thus the two generating $Q$-systems in the same representation
category still have distinct constants after stabilization for all
sufficiently large $n$. The estimate requires only the comparison
of the two testing norms.

\begin{proposition}
\label{prop:fbgi-III-mono}
For the canonical hyperfinite type \(\mathrm{III}_1\) realizations,
a full unitary fusion subcategory \(\mathcal D\subset\mathcal C\)
satisfies
\[
 \mathbf K_{\KMS}^{\vee}(\mathcal D)
      \le \mathbf K_{\KMS}^{\vee}(\mathcal C).
\]
The same assertion holds for the positive constants. In particular,
if \(\mathcal C\) admits a unitary braiding, both of its dual
symmetric constants equal one.
\end{proposition}
\begin{proof}
Take a common tracial realization of the diagonal Q-systems and tensor it throughout with \(\cR_\infty\).
The summands indexed by
\(\mathcal D\) form the diagonal sub-Q-system for \(\mathcal D\):
closure under products and duals restricts the multiplication to
the same fusion intertwiners. Its intermediate factor realizes
\[
  \cN\subset \cQ\subset \cM,\qquad
  (\cN\subset \cQ)=I(\mathcal D),\quad (\cN\subset \cM)=I(\mathcal C).
\]
All three factors are hyperfinite of type \(\mathrm{III}_1\). On
\(L^2(\cM)\) this gives \(\cM'\subset \cQ'\subset \cN'\).
Modular conjugation identifies \(\cM'\subset \cN'\) conjugate-linearly
with \(\cM\subset\langle \cM,e_{\cN}\rangle\), the dual inclusion for
\(\mathcal C\).
The left representation of \(\cQ\) on \(L^2(\cM)\) is
unitarily equivalent to its standard representation.
Indeed any faithful normal representation on a separable Hilbert space is a corner of a countable amplification of the standard representation.
In the amplified type III commutant all nonzero projections are equivalent.
The implementing unitary intertwines \(\cN\subset \cQ\)
as well, so \(\cQ'\subset \cN'\) is conjugate-linearly isomorphic to
the dual inclusion for \(\mathcal D\).
Such isomorphisms preserve absolute symmetric pairings, with the transported states, and preserve Hilbert operator norms.

Choose a faithful normal state on \(\cM'\) and lift it to a state
\(\varphi\) on \(\cN'\) by the expectation. The expectation factors
through \(\cQ'\) by irreducibility and uniqueness, so this one state is
compatible with both inclusions.
On \(L^2(\cN')\), each \(\cQ'\)--\(\cQ'\)
bimodule operator is \(\cM'\)--\(\cM'\) bimodular.
Its Hilbert norm and its two test suprema, evaluated with the same state and unitaries of
\(\cN'\), agree in the two descriptions.
Taking the respective suprema over two-boxes gives the inequality.
State independence on the lower type \(\mathrm{III}_1\) factors makes this an inequality of the stated intrinsic constants.
On other subtypes this intermediate argument still compares the two inclusions at a common compatible state.

Finally a unitary braiding defines a fully faithful tensor embedding
\(\mathcal C\hookrightarrow Z(\mathcal C)\) by equipping each object with its given half-braiding.
The center is a unitary modular category.
For a modular category the dual canonical algebra is carried
to the diagonal $Q$-system by the modular equivalence.
Its symmetric constant is therefore one by the diagonal result.
Applying the inequality to this embedding gives the assertion for \(\mathcal C\).
\end{proof}

\section*{Declaration of generative AI use}

During the preparation of this work, the authors used generative AI
tools to improve the language and readability of the manuscript and
to assist with developing and checking mathematical arguments.
The authors reviewed and revised the AI-assisted content and verified
the mathematical statements and proofs.
The authors take full responsibility for the accuracy and integrity
of the manuscript.

\bibliographystyle{plain}
\bibliography{fusion}
\end{document}